\documentclass[10pt,a4paper]{article}
\usepackage[utf8]{inputenc}
\usepackage{amssymb,amsmath,dsfont}
\usepackage{graphicx}
\usepackage{wrapfig}
\usepackage[margin=3cm]{geometry}
\usepackage[dvipsnames,usenames]{color}
\usepackage{epstopdf}
\usepackage[font=small,labelfont=bf]{caption}
\usepackage{hyperref}
\usepackage{comment}
\usepackage[pagewise]{lineno}

\usepackage{amsthm}
\usepackage{placeins}

\newtheorem{Theorem}{Theorem}[section]
\newtheorem{Definition}{Definition}[section]
\newtheorem{Proposition}{Proposition}[section]
\newtheorem{Lemma}{Lemma}[section]

\newtheorem{Corollary}{Corollary}[section]

\newtheorem{Remark}{Remark}[section]

\newtheorem{problem}{Inverse Problem}
\theoremstyle{definition}
\newtheorem{test}{Test}

\title{Reconstruction of the degeneracy power and initial data for multidimensional parabolic equations}
\author{Piermarco Cannarsa\thanks{Department of Mathematics, University of Rome Tor Vergata, Italy (e-mail: {\tt cannarsa@mat.uniroma2.it}).}\, , Veronica Danesi\thanks{Department of Mathematics, University of Rome Tor Vergata, Italy (Corresponding author, e-mail: {\tt danesi@mat.uniroma2.it}).}\, , Anna Doubova\thanks{Dpto. EDAN and IMUS, Universidad de Sevilla, Spain (e-mail: {\tt doubova@us.es}).} }
\date{\today}

\begin{document}

\maketitle

\begin{abstract}
We address the inverse problem of recovering the degeneracy power within the diﬀusion
coefficient of a multidimensional parabolic equation in a radially symmetric domain, together with the initial datum. The strongly degenerate case is analyzed. In particular, we
derive sufficient conditions on the initial data that guarantee the uniqueness of the degeneracy power and initial data, using suitable additional measurements at the external boundary, taken over time. Our method is based on the spectral analysis of the associated self-adjoint operator and exploits the variational characterization of the first eigenvalue. Theoretical
results are also supported by numerical simulations.
\end{abstract}

\begingroup
\renewcommand{\thefootnote}{}
{\renewcommand{\thefootnote}{}\footnotetext{}}
\endgroup


\section{Introduction}

The aim of this paper is to address inverse problems of reconstructing the degeneracy power and the initial datum for the strongly degenerate parabolic equation
\begin{equation}\label{eq.deg}
 u_t-\mathrm{div}(a(x) \nabla u)=0, \quad  (x,t)\in\Omega\times(0,T),  
\end{equation}
where 
\begin{enumerate}
    \item $\Omega=\{x\in\mathbb{R}^d : r < |x|<R\}$, with $r,R\in\mathbb{R}$, $0<r<R\leq r+1$ and $d\geq 2$;
    \item $a(x):=(|x|-r)^\theta$ with $\theta\in[1,2)$. 
\end{enumerate}
The above equation is associated with the initial datum $u(x,0) = u_0(x)\in L^2(\Omega)$ and the boundary conditions of Dirichlet type $u=0$ in $\Gamma_R\times (0,T)$ and of Neumann type $\nu\cdot a\nabla u=0$ in $\Gamma_r\times (0,T)$, where $\Gamma_R=\{x\in\mathbb{R}^d : |x|=R\}$ and $\Gamma_r=\{x\in\mathbb{R}^d : |x|=r\}$.

In this model, the degeneracy of the diffusion coefficient can be interpreted
as a loss of conductivity or a local failure in the ability of the medium to
transfer heat. More generally, degenerate diffusion coefficients arise in several applications in which the ability of a medium to transfer heat or
matter may vanish in part of the spatial domain, but also in fields like climatology (see \cite{Diaz, Ji-Huang,Sellers}), financial mathematics (see \cite{Black-Scholes}), fluid dynamics (see \cite{Oleinik-etal}), and population genetics (see \cite{Ethier}).

More specifically, we consider a diffusion coefficient that degenerates
on the inner boundary of the domain and behaves as a power of the distance
from that boundary. The degeneracy power describes how rapidly the
diffusion coefficient vanishes near the degeneracy set and therefore
quantifies the strength of the loss of diffusion. Our goal is to identify
this power and, subsequently, the initial datum from suitable boundary
observations of the solution.

The present work is motivated by and extends the recent one-dimensional
results in \cite{PMC-Dou-Yam-24} and \cite{PMC-Dan-Dou-26}. In the first work, the degeneracy point is reconstructed from boundary measurements, with the degeneracy power fixed at $\theta=1$. In the second, both the degeneracy point and the degeneracy power are reconstructed, allowing the latter to vary in the strong degeneracy regime $\theta\in[1,2)$.
In those works, the spectral analysis mainly relies on the explicit representation
of the eigenfunctions in terms of Bessel functions. Such a representation
is no longer available in the multidimensional setting considered here.
We therefore develop an abstract spectral framework based on the
variational characterization of the first eigenvalue and on general
spectral properties of the associated degenerate self-adjoint operator.
The variational approach, which also plays a role in the one-dimensional
analysis of \cite{PMC-Dan-Dou-26}, is thus developed here in a
multidimensional setting. This allows us to extend the identification
result for the degeneracy power to higher space dimensions. The same
spectral framework also provides the basis for the subsequent analysis
of the reconstruction of the multidimensional initial datum from
pointwise boundary flux data.

Inverse problems for degenerate parabolic equations have received
increasing attention in recent years. Previous works in the one-dimensional setting have addressed,
among others, the identification of degenerate diffusion coefficients
(see \cite{PMC-Dan-Dou-26,PMC-Dou-Yam-21,PMC-Dou-Yam-24}), inverse source problems
(see \cite{PMC-Tort-Yam-10,Deng-etal-15,Hussein-etal-20,Kamynin-18,Li-Li-21,Tort}), and the recovery
of the first-order coefficient (see \cite{Deng-Yang,Kamynin-20}). Multidimensional inverse problems for degenerate parabolic equations have also
been considered in \cite{PMC-Mrt-Van-16} for the reconstruction of the source term and in \cite{Kamynin-23,Kamynin-23-lower}, where additional integral observations are used for the identification of source terms or lower-order coefficients. 
More generally, inverse problems for multidimensional parabolic
equations with unknown initial data or coefficients have been studied using boundary or interior observations (see
\cite{Apraiz-etal-26}).

As in general for inverse problems, the recovery of unknown quantities
from indirect observations is ill-posed in the sense of Hadamard. 
In the present work, we focus mainly on uniqueness results and on the numerical reconstruction of the unknown parameters and initial data.

Our contribution is to consider, in the multidimensional degenerate
setting, two different inverse problems associated with boundary flux
measurements over a time interval. First, we prove that the degeneracy
power is uniquely determined by the integrated flux on the external
boundary, without requiring the initial datum to be fixed. Second, once
the degeneracy power is known, we show that the initial datum is uniquely
determined by the pointwise boundary flux. Thus, the two unknowns require
different levels of information in the observation: the integrated flux
is sufficient for the identification of the degeneracy power, whereas
the reconstruction of the multidimensional initial datum requires the
richer pointwise boundary measurement. In particular, the pointwise flux alone determines both unknowns.

Furthermore, we recast the uniqueness result in an
abstract functional framework, identifying sufficient
conditions for the uniqueness of both the parameter and
the initial datum, independently of the specific PDE
structure of the problem.

Finally, we provide numerical reconstructions of both quantities. The inverse problems are formulated as constrained optimization problems and are solved by means of a finite element discretization of the spatial domain and the forward problem. 
This approach is in line with numerical strategies previously developed for inverse problems for partial differential equations (see, for instance, \cite{Apraiz-etal,Dou-etal-15,Lavrentiev-etal,Samarskii-etal, Vogel}).

The numerical experiments illustrate the recovery of the degeneracy power and of the initial data, also simultaneously, in two- and three-dimensional models.

The paper is organized as follows. In Section 2, we introduce the functional
setting. In Section 3 we recall the theory of trace and normal trace operator and its extension to weighted spaces. Section 4 is devoted to the well-posedness of the corresponding direct problem. In
Section 5, we analyze the eigenvalue problem. In Section 6, we provide uniqueness results for distributed measurements over a time
interval, assuming that the initial data are also unknown. Section 7 concludes with
numerical experiments related to the inverse problems under consideration.

\section{Functional spaces}

Let us define the weighted energy spaces in which the problem can be settled, taking into account the weight $a(x):=(|x|-r)^\theta$.
\begin{Definition}
Let
$$
H^1_a(\Omega):=\{u\in L^2(\Omega)\mid \sqrt{a} \nabla u\in L^2(\Omega)^d\},
$$
endowed with the norm
\begin{equation}\label{H1a-norm}
\|u\|^2_{H^1_a(\Omega)}
:=\|u\|^2_{L^2(\Omega)}+\|\sqrt{a}\nabla u\|^2_{L^2(\Omega)},
\end{equation}
where $\nabla u$ denotes the distributional gradient of $u$.
\end{Definition}

An equivalent characterization of this weighted space is the following:  
$u\in H^1_a(\Omega)$ if and only if $u\in L^2(\Omega)$ and there exists
$h=(h_1,\ldots, h_d)\in L^2_{\mathrm{loc}}(\Omega)^d$ such that
$$
\int_\Omega u\,\partial_{x_i}\varphi\,dx
=-\int_\Omega h_i\,\varphi\,dx,
\qquad
\forall\varphi\in C_c^\infty(\Omega),\ i=1,\ldots,d
$$
and
$$
\int_\Omega a(x) |h|^2\,dx<\infty .
$$
Moreover, $H^1_a(\Omega)\subset H^1_{\mathrm{loc}}(\Omega)$.

We also define the following space:
\begin{Definition}
Let
\begin{equation*}
H^2_a(\Omega)
:=\{u\in H^1_a(\Omega)\mid \operatorname{div}(a\nabla u)\in L^2(\Omega)\},
\end{equation*}
endowed with the norm
\begin{equation}\label{H2a-norm}
\|u\|^2_{H^2_a(\Omega)}
:=\|u\|^2_{H^1_a(\Omega)}
+\|\operatorname{div}(a\nabla u)\|^2_{L^2(\Omega)} .
\end{equation}
\end{Definition}

Equivalently, $u\in H^2_a(\Omega)$ if and only if $u\in H^1_a(\Omega)$ and
there exists $g\in L^2(\Omega)$ such that
\begin{equation*}
\int_\Omega a\nabla u\cdot \nabla\varphi\,dx
=-\int_\Omega g\,\varphi\,dx,
\qquad
\forall\varphi\in C_c^\infty(\Omega).
\end{equation*}

Let us also define for every $\delta>0$
\begin{equation*}
    \Omega_\delta:=\{x\in\Omega\mid r<|x|<r+\delta \}, \quad \Omega^\delta:=\Omega\setminus\Omega_\delta, \quad \Gamma^\delta:=\partial\Omega^\delta=\Gamma_{r+\delta} \cup \Gamma_R,
\end{equation*}
where $\Gamma_{r+\delta}=\{x\in\mathbb{R}^d : |x|=r+\delta\}$.

\begin{Proposition}\label{prop-Hilbert}
$H^1_a(\Omega)$ and $H^2_a(\Omega)$ are Hilbert spaces, and $C^\infty(\bar{\Omega})$ is dense in
$H^1_a(\Omega)$.
\end{Proposition}

The proof of Proposition \ref{prop-Hilbert} can be found in Appendix A.

\section{Trace operators}
In this section we briefly recall the classical theory of trace and normal trace operators on Lipschitz domains and its extension to weighted spaces. We refer to \cite{PMC-Roc-Van-08} and the references therein for a complete exposition.

\subsection{Standard trace theory}

Let $\Omega\subset\mathbb{R}^d$ be a Lipschitz domain with boundary $\Gamma$ and let $\varphi\in C^\infty(\bar{\Omega})$.
The map $\varphi \mapsto \varphi|_\Gamma$ can be extended to the continuous trace operator
$$
\gamma:H^1(\Omega)\longrightarrow L^2(\Gamma).
$$
The trace space is defined by
\begin{equation*}
H^{1/2}(\Gamma):=\gamma(H^1(\Omega)),
\end{equation*}
endowed with the norm
\begin{equation*}
\|\phi\|_{H^{1/2}(\Gamma)}
:=\inf\{\|v\|_{H^1(\Omega)}:\gamma v=\phi\}.
\end{equation*}
Then, $H^{1/2}(\Gamma)$ is a Banach space, continuously embedded in $L^2(\Gamma)$.
Its dual is denoted by $H^{-1/2}(\Gamma)$.

\subsection{Standard normal trace theory}

Consider the space
$$
H_{\mathrm{div}}(\Omega)
:=\{w\in L^2(\Omega)^d\mid \operatorname{div}(w)\in L^2(\Omega)\}.
$$
For every $w\in H_{\mathrm{div}}(\Omega)$, the functional
$$
T_w(v):=\int_\Omega \left(\operatorname{div}(w)v+w\cdot\nabla v\right)\,dx,
\qquad v\in H^1(\Omega),
$$
is continuous on $H^1(\Omega)$.
Since $C^\infty(\bar{\Omega})^d$ is dense in $H_{\operatorname{div}}(\Omega)$, there exists a unique linear normal trace operator
$$
\gamma_\nu:H_{\mathrm{div}}(\Omega)\to H^{-1/2}(\Gamma)
$$
such that
$$
T_w(v)
=\langle \gamma_\nu w,\gamma v\rangle_{H^{-1/2}(\Gamma),H^{1/2}(\Gamma)}, \qquad
v\in H^1(\Omega).
$$
Moreover, if $w\in C^\infty(\bar{\Omega})^d$, one recovers the classical identity
$\gamma_\nu w=(\nu\cdot w)|_{\Gamma}$.

\subsection{Extension to weighted spaces}

Define
\begin{equation*}
L^2_{a^{-1}}(\Omega)
:=\{w\in L^2(\Omega)^d\mid a^{-1/2}w\in L^2(\Omega)^d\},
\end{equation*}
and
\begin{equation*}
H_{a}^{\mathrm{div}}(\Omega)
:=\{w\in L^2_{a^{-1}}(\Omega)\mid \operatorname{div}(w)\in L^2(\Omega)\}.
\end{equation*}
This space is endowed with the norm
\begin{equation*}
\|w\|^2_{H_{a}^\mathrm{div}(\Omega)}
:=\|a^{-1/2}w\|^2_{L^2(\Omega)}
+\|\operatorname{div}(w)\|^2_{L^2(\Omega)} .
\end{equation*}

\begin{Lemma}\label{int-by-parts}
The space $H_{a}^\mathrm{div}(\Omega)$ is a Hilbert space. Moreover, if
$w\in H_{a}^\mathrm{div}(\Omega)$, then $T_w \in (H^1_a(\Omega))'$,
where $(H^1_a(\Omega))'$ denotes the dual space of $H^1_a(\Omega)$.
Furthermore, the following integration by parts formula holds:
$$
\forall (w,v)\in H_{a}^\mathrm{div}(\Omega)\times H^1_a(\Omega),
\qquad
\int_\Omega w\cdot\nabla v\,dx
=
-\int_\Omega \operatorname{div}(w)\,v\,dx
+ T_w(v).
$$

Finally, the quantity $T_w(v)$ is characterized by
$$
T_w(v)
=
\lim_{\delta\to 0}
\left\langle
\gamma^\delta_\nu w,\,
\gamma^\delta v
\right\rangle_
{H^{-1/2}(\Gamma^\delta),\,H^{1/2}(\Gamma^\delta)},
$$
where, for every $\delta\in(0,\delta_0)$, the operators
$\gamma^\delta$ and $\gamma^\delta_\nu$ are defined as follows:
\begin{equation}\label{gamma-delta}
\gamma^\delta := \gamma_\delta\circ r_\delta,
\qquad
\gamma^\delta_\nu := \gamma_{\nu,\delta}\circ R_\delta,
\end{equation}
with
\begin{itemize}
\item $r_\delta:H^1_a(\Omega)\to H^1(\Omega^\delta)$ the restriction operator $r_\delta v := v|_{\Omega^\delta}$,
\item $\gamma_\delta\in\mathcal{L}(H^1(\Omega^\delta);H^{1/2}(\Gamma^\delta))$
the standard trace operator,
\item $R_\delta:H_{a}^\mathrm{div}(\Omega)\to H_{\mathrm{div}}(\Omega^\delta)$
the restriction operator $R_\delta w := w|_{\Omega^\delta}$,
\item $\gamma_{\nu,\delta}\in
\mathcal{L}(H_{\mathrm{div}}(\Omega^\delta);H^{-1/2}(\Gamma^\delta))$
the standard normal trace operator.
\end{itemize}
\end{Lemma}

\begin{proof}
First observe that, for every $\delta>0$, the weight $a$ is bounded away from zero on $\Omega^\delta$. Hence, the restriction operators introduced above map weighted spaces continuously into the corresponding standard Sobolev spaces.
The proof is similar to that of Lemma 4.1 in \cite{PMC-Roc-Van-08}, taking $\sigma=a^{1/2}$ and adapting the definitions of functional spaces and norms.
\end{proof}

\begin{Remark}
 Observe that, using the definition of $H^{\operatorname{div}}_a(\Omega)$, the space $H^2_a(\Omega)$ can also be characterized in the following way:
    \begin{equation}\label{H^2-alternative}
    H^2_a(\Omega)=\{ u\in H^1_a(\Omega)\mid a\nabla u\in H^{\operatorname{div}}_a(\Omega) \}.
\end{equation}
\end{Remark}

As a direct consequence, we obtain the following result.

\begin{Corollary}\label{cor:int-by-parts}
For all $u\in H^2_a(\Omega)$ one has $T_{a\nabla u}\in (H^1_a(\Omega))'$.
Moreover, the following integration by parts formula holds:
$$
\forall (u,v)\in H^2_a(\Omega)\times H^1_a(\Omega),
\qquad
\int_\Omega a\nabla u\cdot\nabla v\,dx
=
-\int_\Omega \operatorname{div}(a\nabla u)\,v\,dx
+ T_{a\nabla u}(v).
$$

In general, the boundary term is given by
$$
T_{a\nabla u}(v)
=
\lim_{\delta\to 0}
\left\langle
\gamma^\delta_\nu(a\nabla u),\,
\gamma^\delta v
\right\rangle_
{H^{-1/2}(\Gamma^\delta),\,H^{1/2}(\Gamma^\delta)}.
$$
\end{Corollary}

\begin{proof}
    The proof of Corollary~\ref{cor:int-by-parts} follows from Lemma~\ref{int-by-parts}, taking $w=a\nabla u$ and using the alternative characterization \eqref{H^2-alternative} of the space $H^2_a(\Omega)$.
\end{proof}

\begin{Proposition}\label{normal-trace}
The following property holds: $H_{a}^\mathrm{div}(\Omega)\subseteq\{w\in H_{\mathrm{div}}(\Omega)\mid \gamma_\nu w=0 \;\text{on}\; \Gamma_r\}$.
\end{Proposition}

Before proving Proposition \ref{normal-trace}, we state a preliminary technical result:
\begin{Lemma}\label{tech-Lemma}
    Let $w\in H_{\operatorname{div}}(\Omega)$, $v\in H^1(\Omega)$ be given. Then the functions
    \begin{equation*}
        \begin{aligned}
            &[0,\delta_{0}/2] \ni \delta \longmapsto 
            \int_{\Gamma_{r+\delta}} |\gamma^{\delta} v|^{2}\, dS,\\
            &[0,\delta_{0}/2] \ni \delta \longmapsto 
          \langle \gamma_{\nu}^{\delta} w , \gamma^{\delta} v \rangle_{H^{-1/2}(\Gamma_{r+\delta}),H^{1/2}(\Gamma_{r+\delta})}
        \end{aligned}
    \end{equation*}
    are continuous.
\end{Lemma}
The proof of the Lemma is analogous to that of Lemma 7.9 in \cite{PMC-Roc-Van-08}, taking into account the simplified geometric structure due to the polar coordinates.

\begin{proof}(Proposition \ref{normal-trace})
    We can follow the proof of point (1) of Proposition 5.4 in \cite{PMC-Roc-Van-08}.

Exploiting Lemma \ref{tech-Lemma}, which is formulated in the standard space \(H^1(\Omega)\) as in \cite{PMC-Roc-Van-08}, we can reproduce the proof of point (1) in Proposition 5.4 in \cite{PMC-Roc-Van-08}, by adapting the dimension and estimating
\begin{equation*}
    \int_{\delta_1}^{\delta_2} \left| \langle \gamma_\nu^\delta w,\gamma^\delta v\rangle \right|^2\dfrac{d\delta}{\delta}
\end{equation*}
on the interior boundary $\Gamma_{r+\delta}$.
Notice that, for every \(\delta>0\), the surface \(\Gamma_{r+\delta}\) lies in the non-degenerate part of \(\Omega\), so that the traces \(\gamma^\delta v\) on \(\Gamma_{r+\delta}\) are standard Sobolev traces.

More specifically, this yields
\begin{equation}\label{estimate1}
    \int_{\delta_1}^{\delta_2} \left| \langle \gamma_\nu^\delta w,\gamma^\delta v\rangle \right|^2\dfrac{d\delta}{\delta}\leq M(\delta_2,v)\int_{\Omega^{\delta_1}\setminus\Omega^{\delta_2}} \dfrac{|w(x)\cdot \nu(p_{\Gamma_r} x)|^2}{d(x)}\, dx
\end{equation}
Moreover, we get
\begin{equation}\label{estimate2}
 \int_{\Omega^{\delta_1}\setminus\Omega^{\delta_2}} \dfrac{|w(x)\cdot \nu(p_{\Gamma_r} x)|^2}{d(x)}\, dx\leq \int_{\Omega_{\delta_2}} \dfrac{|w(x)|^2}{a(x)}\, dx =\|w\|^2_{L^2_{a^{-1}}(\Omega_{\delta_2})}<\infty,
\end{equation}
where $d(x)=|x|-r$, $\nu(p_{\Gamma_r} x)=-\dfrac{x}{|x|}$ and we have used $0<d(x)\leq 1$ and $1\leq\theta<2$, therefore $a(x)=d(x)^\theta\leq d(x)$.
Since, by Lemma \ref{tech-Lemma}, the map
\begin{equation*}
\delta\mapsto \langle \gamma_\nu^\delta w,\gamma^\delta v\rangle
\end{equation*}
is continuous, while the estimates \eqref{estimate1} and \eqref{estimate2} imply an integrability condition near $\delta=0$, one necessarily has
\begin{equation*}
\langle \gamma_\nu^\delta w,\gamma^\delta v\rangle\to0
\qquad\text{as }\delta\to0, \qquad \forall\, w\in H_a^{\operatorname{div}}(\Omega), v\in H^1(\Omega)
\end{equation*}
yielding the vanishing of the normal trace on $\Gamma_r$.
\end{proof}

\section{Well-posedness}

In this section, we show that the direct problem is well posed. We first prove a weighted Poincar\'e inequality, which yields the strict dissipativity of the associated operator; then we show that this operator is self-adjoint and m-dissipative.

\begin{Proposition} (Poincaré inequality)\label{Poincare}
    There exists a constant $C>0$ such that
    \begin{equation}\label{eq:Poincare}
        \int_\Omega |u(x)|^2\, dx\leq C\int_\Omega a(x)|\nabla u|^2\,dx, \quad \forall u\in H^1_{a,0}(\Omega),
    \end{equation}
    where $H^1_{a,0}(\Omega):=\{u\in H^1_a(\Omega)\mid \gamma u=0 \; \text{on} \; \Gamma_R\}$.
\end{Proposition}

\begin{proof}
Introducing the polar coordinates $x=\rho \omega$ where $\rho=|x|$ and $\omega=\dfrac{x}{|x|}\in \mathbb{S}^{d-1}$ and exploiting the Dirichlet boundary conditions on $\Gamma_R$, we get
\begin{equation*}
    u(\rho,\omega)=-\int_\rho^R \partial_s u(s,\omega)\, ds, \quad \text{for}\; \rho>r.
\end{equation*}
and, by Cauchy-Schwarz
\begin{equation*}
    |u(\rho,\omega)|^2=\left| \int_\rho^R(s-r)^{\theta/2}\partial_s u(s,\omega) (s-r)^{-\theta/2}\, ds\right|^2\leq\int_\rho^R(s-r)^\theta|\partial_s u|^2\, ds \,\cdot I(\rho),
\end{equation*}
where
\begin{equation}\label{Irho}
    I(\rho):=\int_\rho^R (s-r)^{-\theta}\, ds=\begin{cases}
             \log\dfrac{R-r}{\rho-r}, & \theta=1,\\[2mm]
             \dfrac{(R-r)^{1-\theta}-(\rho-r)^{1-\theta}}{1-\theta}, & 1<\theta<2.
            \end{cases}
\end{equation}
Integrating over $\Omega$, we obtain the following
\begin{equation*}
\begin{aligned}
    \int_\Omega |u(x)|^2\, dx&=\int_{\mathbb{S}^{d-1}}\int_r^R|u(\rho,\omega)|^2\rho^{d-1}\, d\rho\, d\omega
    \leq \int_{\mathbb{S}^{d-1}}\int_r^R \rho^{d-1} I(\rho) \int_\rho^R(s-r)^\theta|\partial_s u|^2\, ds \, d\rho\, d\omega\\
    &\leq \int_{\mathbb{S}^{d-1}}\int_r^R (s-r)^\theta|\partial_s u|^2 s^{d-1} \int_r^s I(\rho)\, d\rho\,ds\,d\omega\\
    \end{aligned}
\end{equation*}
where $I(\rho)$ is integrable for $1\leq \theta<2$.
Hence, we can conclude
\begin{equation*}
    \int_\Omega |u(x)|^2\, dx\leq \int_{\mathbb{S}^{d-1}}\int_r^R (s-r)^\theta|\partial_s u|^2 s^{d-1} \int_r^R I(\rho)\, d\rho\,ds\,d\omega
    \leq C\int_\Omega a(x)|\nabla u|^2\, dx, \quad \forall\, u\in H^1_{a,0}.
\end{equation*}

\end{proof}

We define the operator $A$ by
\begin{equation*}
A u = \operatorname{div}(a\nabla u),
\end{equation*}
with domain
\begin{equation*}
D(A)
=
\bigl\{
u\in H^2_a(\Omega)\ \big|\ 
\gamma_\nu(a\nabla u)=0 \;\text{in}\; \Gamma_r \;\text{and}\; \gamma u=0 \;\text{in}\; \Gamma_R
\bigr\}.
\end{equation*}

\begin{Lemma}\label{lem:well-posedness}
    If $(u,v)\in D(A)\times H^1_{a,0}(\Omega)$ one has
    \begin{equation*}
        \int_\Omega a(x)\nabla u\cdot\nabla v\, dx =-\int_\Omega \operatorname{div}(a\nabla u)v\, dx.    \end{equation*}
\end{Lemma}

\begin{proof} 
The proof is similar to that of Lemma 7.11 in \cite{PMC-Roc-Van-08}, taking into account that $\forall\, (u,v)\in D(A)\times H^1_{a,0}(\Omega)$
\begin{equation*}
  T_{a\nabla u}(v)
=
\lim_{\delta\to 0}\left\langle
\gamma_\nu^\delta(a\nabla u),\,
\gamma^\delta v
\right\rangle_
{H^{-1/2}(\Gamma_{r+\delta}),\,H^{1/2}(\Gamma_{r+\delta})}+ \left\langle
\gamma_\nu(a\nabla u),\,
\gamma v
\right\rangle_
{H^{-1/2}(\Gamma_R),\,H^{1/2}(\Gamma_R)}=0.
\end{equation*}
Indeed, the second term vanishes since $\gamma v=0$ on $\Gamma_R$. As for the first term,
it vanishes for every $v\in H^1(\Omega)$ by Proposition \ref{normal-trace}. Moreover, both $T_{a\nabla u}$ and the map $v\mapsto\langle\gamma_\nu(a\nabla u),\gamma v\rangle_{H^{-1/2}(\Gamma_R),H^{1/2}(\Gamma_R)}$
are continuous on $H^1_a(\Omega)$. Since $H^1(\Omega)$ is dense in $H^1_a(\Omega)$, the first term also vanishes for every $v\in H^1_a(\Omega)$.
 \end{proof}

\begin{Theorem}\label{well-posedness}
The following properties hold:
\begin{enumerate}
\item[(1)]
The operator $(A,D(A))$
is $m$-dissipative and self-adjoint.
\item[(2)]
Moreover, $A$ is strictly dissipative, namely
\[
\sup\Bigl\{
\langle A u, u\rangle_{L^2(\Omega)}
\ \big|\ 
u\in D(A),\ \|u\|_{L^2(\Omega)}=1
\Bigr\}
<0.
\]
\end{enumerate}
\end{Theorem}
As a consequence, $A$ is the infinitesimal generator of a strongly continuous semigroup that is also analytic.

\begin{Remark}
In view of the alternative characterization \eqref{H^2-alternative} and Proposition \ref{normal-trace}, the condition
$\gamma_\nu(a\nabla u)=0$ on $\Gamma_r$
is automatically satisfied for every $u\in H^2_a(\Omega)$.

Therefore, the domain can equivalently be written as $D(A)=\bigl\{
u\in H^2_a(\Omega)\ \big|\ 
 \gamma u=0 \;\text{in}\; \Gamma_R
\bigr\}$. 
\end{Remark}

\begin{proof}

(1): From Lemma \ref{lem:well-posedness}, we derive 
\begin{equation*}
    \forall\, u\in D(A),\quad \langle A u,u\rangle=-\int_\Omega a(x)|\nabla u|^2\, dx\leq 0,
\end{equation*}
hence, $A$ is dissipative.
To obtain that $A$ is symmetric, we apply Lemma \ref{lem:well-posedness} twice:
\begin{equation*}
\begin{aligned}
    \forall\, u,v\in D(A), \quad &\langle Au,v\rangle=\int_\Omega \operatorname{div}(a\nabla u)v\, dx=-\int_\Omega a(x)\nabla u\cdot\nabla v\, dx\\ &=-\int_\Omega a(x)\nabla v\cdot\nabla u\, dx =\int_\Omega \operatorname{div}(a\nabla v)u\, dx=\langle Av,u\rangle.
    \end{aligned}
\end{equation*}
Now, let us show that $A$ is m-dissipative. Thus, we check that $I-A$ is surjective, namely $\forall\, f\in L^2(\Omega)$ $\exists\, u\in H^2_a(\Omega)$ such that $(I-A)u=f$.
By Riesz Theorem, there exists one and only one $u\in H^1_{a,0}(\Omega)$ such that
\begin{equation*}
    \forall\, v\in H^1_{a,0}(\Omega), \quad \int_\Omega \left(uv+a(x)\nabla u\cdot\nabla v\right)\, dx=\int_\Omega fv\, dx.
\end{equation*}
Hence,
\begin{equation*}
    \int_\Omega -\operatorname{div}(a(x)\nabla u)v\, dx=\int_\Omega a(x)\nabla u\cdot\nabla v\, dx=\int_\Omega(f-u)v\, dx, \quad \forall v\in H^1_{a,0}(\Omega).
\end{equation*}
It follows that $ \operatorname{div}(a(x)\nabla u)=u-f\in L^2(\Omega)$. Then $u\in H^2_a(\Omega)$ and $(I-A)u=f$.
Therefore, $A$ is m-dissipative. Since $A$ is also symmetric, we can conclude that $A$ is self-adjoint.

(2): For $u\in D(A)$ and $\|u\|_{L^2(\Omega)}=1$, applying \eqref{eq:Poincare}, we get
\begin{equation*}
    \sup\left( -\int_\Omega a(x)|\nabla u|^2\, dx\right)\leq -\dfrac{1}{C}<0.
\end{equation*}
\end{proof}

\section{Spectral analysis}
In this section, we study the spectral properties of the operator $A$, which are the main ingredients of the uniqueness results of Section~\ref{sec:inverse}.

\begin{Proposition}\label{compact-immersion}
    The space $H^1_{a,0}(\Omega)$ is compactly embedded in $L^2(\Omega)$.
\end{Proposition}

\begin{proof}
We proceed as in the Appendix in \cite{Al-Bou-etal} and in \cite{PMC-Frr-Mrt-19}.
First, observe that the embedding $H^1_{a,0}(\Omega)\hookrightarrow L^2(\Omega)$ is continuous by definition of the norm \eqref{H1a-norm}. 
Now, we want to show that every bounded set $F\subset H^1_{a,0}$, which is also a bounded set in $L^2$, is relatively compact in $L^2$.
In particular, we want to prove it using the Brezis' result (see Corollary IV.26 in \cite{Brezis}).
Hence, let us show that $\forall \varepsilon>0$ there exists $\delta>0$ such that
\begin{equation*} 
    \int_{A^l_\delta \cup A^r_\delta} |u(x)|^2\, dx<\varepsilon, \quad \forall\; u\in F,
\end{equation*}
where $A^l_\delta:=\{x\in\Omega\mid r<|x|<r+\delta \}$ and $A^r_\delta:=\{x\in\Omega\mid R-\delta<|x|<R \}$.
Introducing polar coordinates and proceeding as in the proof of Proposition \ref{Poincare}, we get
\begin{equation*}
\begin{aligned}
    \int_{A^l_\delta} |u(x)|^2\, dx&\leq \int_{\mathbb{S}^{d-1}}\int_r^R (s-r)^\theta |\partial_s u|^2\int_r^{r+\delta} I(\rho)\rho^{d-1}\,d\rho\, ds\, d\omega \\ & \leq \left(\dfrac{R}{r}\right)^{d-1}\int_r^{r+\delta} I(\rho)\,d\rho \int_\Omega (|x|-r)^\theta |\nabla u|^2\, dx
    \leq \left(\dfrac{R}{r}\right)^{d-1}M^2 \int_r^{r+\delta} I(\rho)\,d\rho
    \end{aligned}
\end{equation*}
where $I(\rho)$ is defined as in \eqref{Irho} and we have used $\|u\|_{H^1_a}\leq M$ $\forall\; u\in F$.
By computing the integral, we obtain the following
\begin{equation*}
   C(\delta):=\int_r^{r+\delta} I(\rho)\,d\rho=\begin{cases}
             \delta\log(R-r)-\delta(\log(\delta)-1), & \theta=1,\\[2mm]
             \dfrac{\delta(R-r)^{1-\theta}}{1-\theta}-\dfrac{\delta^{2-\theta}}{(1-\theta)(2-\theta)}, & 1<\theta<2,
            \end{cases}
\end{equation*}
where $C(\delta)\to0$ as $\delta\to0$.
Similar computations can be performed for $A^r_\delta$.

It remains to show that $\forall \varepsilon>0$, $\forall\; K \subset\Omega$ compact there exists $0<\delta<\text{dist}(K,\partial\Omega)$ such that
\begin{equation*}
    \int_K |u(x+h)-u(x)|^2\,dx<\varepsilon, \quad \forall\; u\in F, \quad \forall\; h\in \mathbb{R}^d \;\, \text{s.t.}\;\, |h|<\delta.
\end{equation*}
Specifically, we get
\begin{equation*}
\begin{aligned}
    \int_K |u(x+h)-u(x)|^2\,dx &\leq \int_K \left| \int_0^1 \nabla u(x+th)\cdot h\, dt\right|^2 dx \leq |h|^2\int_K \int_0^1 |\nabla u(x+th)|^2\, dt\, dx \\
    &= |h|^2 \int_0^1 \int_K|\nabla u(x+th)|^2\, dx\, dt \leq |h|^2 \int_{K^\prime}|\nabla u(y)|^2\, dy\\ &\leq \dfrac{|h|^2}{m}\int_{K^\prime}(|y|-r)^\theta |\nabla u(y)|^2\,dy\leq \delta^2m^{-1}M^2 \to 0\quad \text{as}\quad \delta\to 0,
    \end{aligned}
\end{equation*}
where $m=\min_{K^\prime}(|y|-r)^\theta$ and $K':=\{y\in\Omega:\ \operatorname{dist}(y,K)\le\delta_K\}$, with
$\delta_K:=\tfrac12\operatorname{dist}(K,\partial\Omega)$, is a compact subset of $\Omega$ containing $x+th$ for all $x\in K$, $t\in[0,1]$ and $|h|<\delta_K$.
Now, we are in position to apply Brezis' result and conclude that $F$ is relatively compact in $L^2$.
\end{proof}

The operator $A$ is self-adjoint and strictly dissipative.
Moreover, since $(I-A)^{-1}$ maps continuously $L^2(\Omega)$ into $H^1_{a,0}(\Omega)$ and the embedding $H^1_{a,0}(\Omega)\hookrightarrow L^2(\Omega)$
is compact, the resolvent of $A$ is compact.
As a consequence of the spectral theorem, the spectrum of $A$ is purely discrete and consists of a sequence of eigenvalues
$$
\sigma(A)=\{-\lambda_k\}_{k\in\mathbb{N}}, 
\qquad
\lambda_1\le \lambda_2\le \cdots,\qquad \lambda_k\to+\infty.
$$
There exists an orthonormal basis $\{\varphi_k\}_{k\in\mathbb{N}}\subset D(A)$ of $L^{2}(\Omega)$ such that
$$
A\varphi_k = -\lambda_k \varphi_k \qquad \forall k\in\mathbb{N}.
$$
For every $u_0\in L^{2}(\Omega)$ one has the expansion $u_0(x) = \sum_{k=1}^{\infty} \langle u_0,\varphi_k\rangle\,\varphi_k(x)$
and the corresponding solution is given by
$$
u(x,t)=e^{tA}u_0
=
\sum_{k=1}^{\infty} e^{-\lambda_k t}\,\langle u_0,\varphi_k\rangle\,\varphi_k(x),
\qquad t\ge 0.
$$
The first eigenvalue can also be characterized by the following variational formulation:
\begin{equation}\label{first-eigenvalue}
    \lambda_1=\min\Bigl\{\int_\Omega a(x)|\nabla u|^2\, dx \mid u\in H^1_{a,0}(\Omega), \|u\|_{L^2(\Omega)}=1 \Bigr\}=\min_{u\neq0,u\in H^1_{a,0}(\Omega)}\Biggl\{\dfrac{\int_\Omega a(x)|\nabla u|^2\, dx}{\|u\|^2_{L^2(\Omega)}}\Biggr\},
\end{equation}
where the function $u$ is an associated eigenfunction.

\begin{Proposition}\label{spectral-properties}
The first eigenvalue is positive and simple, and the first eigenfunction can be chosen strictly positive.
\end{Proposition}

\begin{proof}
The positivity of the first eigenvalue $\lambda_1$ simply follows from the Poincaré inequality \eqref{eq:Poincare}.

We first observe that every minimizer of the Rayleigh quotient is an eigenfunction associated with $\lambda_1$.

Regarding the positivity of the first eigenfunction, let $u$ be an associated real eigenfunction.
Since $u\in H^1_{loc}(\Omega)$, also $|u|\in H^1_{loc}(\Omega)$,
with $|\nabla|u||=|\nabla u|$ a.e. in $\Omega$; moreover, $\gamma|u|=|\gamma u|=0$ on
$\Gamma_R$. Hence $|u|\in H^1_{a,0}(\Omega)$ and
\[
\frac{\int_\Omega a(x)|\nabla|u||^2dx}{\int_\Omega|u|^2dx}=\frac{\int_\Omega a(x)|\nabla u|^2dx}{\int_\Omega u^2dx}=\lambda_1 .
\]
Hence $|u|$ is a minimizer and therefore a nonnegative eigenfunction associated with $\lambda_1$.

We now show that a nonnegative, nontrivial first eigenfunction is strictly positive in $\Omega$.
Assume that $v\ge0$ is an eigenfunction associated with $\lambda_1$. Then $v$ satisfies
\begin{equation*}
Av=\operatorname{div}(a(x)\nabla v)=-\lambda_1 v\leq 0.
\end{equation*}
Since $a$ is smooth in $\Omega$ and bounded away from zero on every compact subset of $\Omega$, interior elliptic regularity gives
$v\in C^\infty(\Omega)$.
Writing the operator in non-divergence form, we get
\begin{equation*}
Av=\sum_{i=1}^d a(x) \partial_i^2 v+\sum_{i=1}^d b_i(x) \partial_i v,
\end{equation*}
where $b_i(x)=\partial_i(a(x))=\theta(|x|-r)^{\theta-1}\dfrac{x_i}{|x|}$.
One can verify that the coefficients $a(x)$ and $b_i(x)$ satisfy the structural conditions required in the strong maximum principle of Section 3, Chapter 2 in \cite{Protter}. 
More precisely, there exists a function $\mu(x)$ such that the quantities
\begin{equation*}
\frac{\sum_i a(x)}{\mu(x)}
\qquad \text{and} \qquad
\frac{\sum_i |b_i(x)|}{\mu(x)}
\end{equation*}
are bounded on every closed ball $B$ in $\Omega$.
In particular, taking $\mu(x)=a(x)$, we obtain
\begin{equation*}
    \frac{\sum_i a(x)}{\mu(x)}=d
\qquad \text{and} \qquad
\frac{\sum_i |b_i(x)|}{\mu(x)}\leq \dfrac{C}{(|x|-r)},
\end{equation*}
with $C$ positive constant.

Therefore, the strong maximum principle applies to $-v$. If $v$ vanished at an interior point of $\Omega$, then $v$ would be constant in $\Omega$. Since $v$ is a nontrivial eigenfunction, this is impossible. Hence, $v(x)>0$ in $\Omega$.

Applying this to $v=|u|$, we obtain $|u|>0$ in $\Omega$, so that $u$ never vanishes in $\Omega$. Since $u$ is continuous and $\Omega$
is connected, $u$ has a constant sign; replacing $u$ by $-u$ if necessary, we conclude that $u>0$ in $\Omega$.

It remains to prove the simplicity of $\lambda_1$. Let $\varphi_1$ be a normalized first eigenfunction such that $\varphi_1>0$ in $\Omega$.
Suppose, by contradiction, that $\lambda_1$ is not simple. Since $A$ is self-adjoint, there exists a nonzero first eigenfunction $\psi_1$ such that
$\langle \psi_1,\varphi_1\rangle_{L^2(\Omega)}=0$.
By the argument above, applied to the first eigenfunction $\psi_1$, we may assume that
$\psi_1>0$ in $\Omega$.
Thus,
$
\langle \psi_1,\varphi_1\rangle_{L^2(\Omega)}>0
$,
which is a contradiction. Therefore, $\lambda_1$ is simple.

\end{proof}

\section{Inverse problem}\label{sec:inverse}

Our goal is to determine or approximate the degeneracy power $\theta\in[1,2)$ and initial data from suitable measurements at the external boundary $\Gamma_R$. In particular, we require measurements distributed over a time interval.
In this section, we first prove that the first eigenvalue is strictly monotone with respect to the degeneracy power. We then establish the uniqueness result for the degeneracy power and the initial datum, and finally we reformulate it as an abstract spectral criterion.

\subsection{Monotonicity of the first eigenvalue with respect to the degeneracy power}

The first eigenvalue admits the variational characterization
\begin{equation*}
\lambda_1(\theta)
:=
\min_{\varphi\in H^1_{a,0,\theta}(\Omega)\setminus\{0\}}
\frac{\displaystyle\int_\Omega a_\theta(x)\,|\nabla\varphi|^2\,dx}
{\displaystyle\int_\Omega |\varphi|^2\,dx},
\end{equation*}
where we have clarified the dependence of the degenerate coefficient $a(x)$ and of the space $H^1_{a,0}$ on the degeneracy power $\theta$.

First of all, we prove that if $\theta_1\leq\theta_2$, then $\lambda_1(\theta_1)\geq\lambda_1(\theta_2)$.
Since $\theta_1\leq\theta_2$ and $0<|x|-r<R-r\le 1$ in $\Omega$, we have
$a_{\theta_2}(x)\le a_{\theta_1}(x)$ for all $x\in\Omega$.

Therefore, for every
$\varphi\in H^1_{a,0,\theta_1}(\Omega)$,
\begin{equation*}
\frac{\displaystyle\int_\Omega a_{\theta_2}(x)|\nabla\varphi|^2\,dx}
{\displaystyle\int_\Omega |\varphi|^2\,dx}
\le
\frac{\displaystyle\int_\Omega a_{\theta_1}(x)|\nabla\varphi|^2\,dx}
{\displaystyle\int_\Omega |\varphi|^2\,dx}.
\end{equation*}
Hence $H^1_{a,0,\theta_1}(\Omega)\subseteq H^1_{a,0,\theta_2}(\Omega)$.
Thus, taking the minimum over
$H^1_{a,0,\theta_1}(\Omega)\setminus\{0\}$,
we obtain
\begin{equation*}
\lambda_1(\theta_2)
\le
\min_{\varphi\in H^1_{a,0,\theta_1}(\Omega)\setminus\{0\}}
\frac{\displaystyle\int_\Omega a_{\theta_2}(x)|\nabla\varphi|^2\,dx}
{\displaystyle\int_\Omega |\varphi|^2\,dx}
\le
\lambda_1(\theta_1).
\end{equation*}

Now, we want to prove the strict monotonicity of $\lambda_1$ w.r.t. $\theta$.
Let $\widetilde\varphi_1$ be a minimizer associated with
$\lambda_1(\theta_1)$.
Taking $\theta_1<\theta_2$,
we have $a_{\theta_2}(x)<a_{\theta_1}(x)$ for all $x\in\Omega$.
Hence,
\begin{equation*}
\int_\Omega
\big(a_{\theta_1}(x)-a_{\theta_2}(x)\big)
|\nabla\widetilde\varphi_1|^2\,dx
= 0.
\end{equation*}
can hold only if
$\nabla\widetilde\varphi_1=0$ almost everywhere in $\Omega$.
Hence $\widetilde\varphi_1$ is constant in $\Omega$ and, since
$\widetilde\varphi_1=0$ on $\Gamma_R$, we obtain
$\widetilde\varphi_1\equiv 0$, a contradiction.

Therefore,
\begin{equation*}
\int_\Omega
\big(a_{\theta_1}(x)-a_{\theta_2}(x)\big)
|\nabla\widetilde\varphi_1|^2\,dx
>0,
\end{equation*}
which yields
\begin{equation*}
\lambda_1(\theta_2)
<
\frac{\displaystyle\int_\Omega a_{\theta_1}(x)
|\nabla\widetilde\varphi_1|^2\,dx}
{\displaystyle\int_\Omega |\widetilde\varphi_1|^2\,dx}
=
\lambda_1(\theta_1).
\end{equation*}

\subsection{Uniqueness result}

\begin{Theorem}
\label{thm:uniq-theta-total-flux}
Let $\theta_1,\theta_2\in[1,2)$ and $0<t_1<t_2$. Let
$u^{\theta_1},\widetilde u^{\theta_2}$ be two solutions of \eqref{eq.deg} that correspond to the initial data $u_0$ and $\widetilde u_0$, respectively.
\begin{itemize}
\item Assume that
\begin{equation}\label{hyp-uniq}
\langle u_0,\varphi_1^{\theta_1}\rangle\neq0,
\qquad
\langle \widetilde u_0,\varphi_1^{\theta_2}\rangle\neq0,
\end{equation}
and define the total flux at the external boundary by
\begin{equation*}
\Phi_\theta(t)
:=
\int_{\Gamma_R}\gamma_{\nu}(a_\theta\nabla u^\theta)(x,t)\,dS(x).
\end{equation*}
 If $\Phi_{\theta_1}(t)=\widetilde\Phi_{\theta_2}(t)$ for all $ t\in(t_1,t_2)$,
then $\theta_1=\theta_2$.
\item Assume that $\theta_1=\theta_2=:\theta$. If $\gamma_{\nu}(a_\theta\nabla u^\theta)(x,t)=\gamma_{\nu}(a_\theta\nabla \widetilde u^\theta)(x,t)$ on $\Gamma_R\times (t_1,t_2)$, then $u_0=\widetilde u_0$.
\end{itemize}
\end{Theorem}

\begin{Remark}\label{positivity-u0}
A simple sufficient condition for the spectral hypothesis \eqref{hyp-uniq} is that $u_0$ and
$\widetilde u_0$ are nonzero and have a constant sign in $\Omega$, for instance
$u_0,\widetilde u_0>0$ in $\Omega$. Indeed, since the first eigenfunction
$\varphi_1^\theta$ can be chosen strictly positive in $\Omega$ (Proposition~\ref{spectral-properties}),
if $u_0\ge0$ and $u_0\not\equiv0$ (or $u_0\le0$ and $u_0\not\equiv0$), then $\langle u_0,\varphi_1^\theta\rangle_{L^2(\Omega)}\neq0$,
and the same holds for $\widetilde u_0$. This provides a simple and transparent
condition that can be exploited in numerical simulations.
\end{Remark}

\begin{Remark}\label{joint_rec}
    The pointwise flux alone determines both $\theta$ and $u_0$. Indeed, assume that \eqref{hyp-uniq} holds and that $\gamma_\nu(a_{\theta_1}\nabla u^{\theta_1})=\gamma_\nu(a_{\theta_2}\nabla \tilde u^{\theta_2})$ on $\Gamma_R\times(t_1,t_2)$.
Integrating over $\Gamma_R$, we get $\Phi_{\theta_1}(t)=\tilde\Phi_{\theta_2}(t)$ for $t\in(t_1,t_2)$, so that $\theta_1=\theta_2$, and then $u_0=\tilde u_0$.
\end{Remark}

\begin{proof}

Consider the graph norm of $D(A)$:
\begin{equation*}
    \|v\|_{D(A)}:=\|v\|_{L^2(\Omega)}+\|Av\|_{L^2(\Omega)}\, \quad \forall\, v\in D(A).
\end{equation*}
We first recall that, for every fixed $\theta$, the
spectral expansion of $u^\theta(t)$ converges in the
graph norm of $D(A_\theta)$, uniformly for
$t\geq\varepsilon$, for every $\varepsilon>0$.
Consequently, by the continuity of the normal trace
operator, namely
\begin{equation}\label{cont-normaltrace}
\|\gamma_\nu(a_\theta\nabla u^\theta)\|_{H^{-1/2}(\Gamma_R)}
\leq
C\left(
\|u^\theta\|_{L^2(\Omega)}
+
\|A_\theta u^\theta\|_{L^2(\Omega)}
\right),
\qquad u^\theta\in D(A_\theta),
\end{equation}
and of the total flux functional $\Phi_\theta(t)$,
we can apply these operators to the spectral
expansion term by term. In particular, defining
\begin{equation*}
b_k^\theta:=
\int_{\Gamma_R}
\gamma_\nu(a_\theta\nabla\varphi_k^\theta)\,dS,
\end{equation*}
we obtain
\begin{equation*}
\Phi_\theta(t)
=
\sum_{k=1}^{+\infty}
e^{-\lambda_k^\theta t}
\langle u_0,\varphi_k^\theta\rangle
b_k^\theta,
\end{equation*}
where the series converges uniformly for
$t\geq\varepsilon$, for every fixed $\theta$.
Moreover, since the semigroup $e^{tA_\theta}$ is
analytic and the total flux functional is continuous on $D(A_\theta)$,
$\Phi_\theta(t)$ is analytic in time for
$t>0$.

Hence, using the equality of the total flux at the external boundary, for $t\in(t_1,t_2)$, we get
\begin{equation}\label{eq-flux}
    \sum_{k=1}^\infty e^{-\lambda_k^{\theta_1}t}
\langle u_0,\varphi_k^{\theta_1}\rangle
b_k^{\theta_1}= \sum_{k=1}^\infty e^{-\lambda_k^{\theta_2}t}
\langle \widetilde u_0,\varphi_k^{\theta_2}\rangle
b_k^{\theta_2} \qquad \forall\, t>0. 
\end{equation}
Assume by contradiction that $\theta_1\neq\theta_2$.
Without loss of generality, let $\theta_1<\theta_2$.

Therefore, we obtain
\begin{equation*}
e^{-(\lambda_1^{\theta_1}-\lambda_1^{\theta_2})t}\langle u_0,\varphi_1^{\theta_1}\rangle b_1^{\theta_1}+\sum_{k=2}^\infty e^{-(\lambda_k^{\theta_1}-\lambda_1^{\theta_2})t}
\langle u_0,\varphi_k^{\theta_1}\rangle
b_k^{\theta_1}
=
\langle \widetilde u_0,\varphi_1^{\theta_2}\rangle b_1^{\theta_2}
+
\sum_{k=2}^\infty e^{-(\lambda_k^{\theta_2}-\lambda_1^{\theta_2})t}
\langle \widetilde u_0,\varphi_k^{\theta_2}\rangle b_k^{\theta_2}
.
\end{equation*}
By the monotonicity of the first eigenvalue with respect to $\theta$, we have $\lambda_1^{\theta_1}>\lambda_1^{\theta_2}$.
Moreover, $\lambda_k^{\theta_j}>\lambda_1^{\theta_j}$ for $k\ge2$ and $j=1,2$.
By the spectral convergence property established above applied to the rescaled series and the continuity of the total flux functional,
the tail of the flux expansion, after multiplication by
$e^{\lambda_1^{\theta_2}t}$, tends to zero as
$t\to+\infty$.
Hence, letting $t\to+\infty$, yields
\begin{equation*}
\langle \widetilde u_0,\varphi_1^{\theta_2}\rangle b_1^{\theta_2}=0.
\end{equation*}
Observe that, from Corollary \ref{cor:int-by-parts} and Proposition \ref{normal-trace}, we have
\begin{equation*}
    \int_\Omega \operatorname{div}(a_{\theta_2}\nabla \varphi_1^{\theta_2})\,dx=\int_{\Gamma_R}\gamma_\nu(a_{\theta_2}\nabla\varphi_1^{\theta_2})\,dS:=b_1^{\theta_2}.
\end{equation*}
Moreover, from the eigenvalue equation, we get
\begin{equation*}
    \int_\Omega \operatorname{div}(a_{\theta_2}\nabla \varphi_1^{\theta_2})\,dx=-\lambda_1^{\theta_2}\int_{\Omega} \varphi_1^{\theta_2}\, dx <0.
\end{equation*}
Hence, we obtain $b_1^{\theta_2}\neq 0$.
By assumption \eqref{hyp-uniq}, we get a contradiction.
Therefore, $\theta_1=\theta_2$.

It remains to prove the uniqueness of the initial datum.

Since $\theta_1=\theta_2=:\theta$, we now denote by
$\{\mu_j\}_{j\in\mathbb N}$ the distinct positive eigenvalues of $-A$,
and by
$E_j=\ker(A+\mu_jI)$
their corresponding eigenspaces.
Set $w:=u^\theta-\widetilde u^\theta$,
so that
$$\partial_t w-A w=0,
\qquad
w(\cdot,0)=w_0:=u_0-\widetilde u_0.
$$
Using the equality
\begin{equation*}
\gamma_\nu(a_\theta\nabla u^\theta)
=
\gamma_\nu(a_\theta\nabla\widetilde u^\theta)
\qquad
\text{on }\Gamma_R\times(t_1,t_2),
\end{equation*}
and the analyticity with respect to time, we obtain
\begin{equation*}
\gamma_\nu(a_\theta\nabla w)=0
\qquad
\text{on }\Gamma_R\times(0,+\infty).
\end{equation*}

Since $A$ is self-adjoint with compact resolvent, denoting by
$P_j$ the orthogonal projection onto $E_j$, we have the spectral
decomposition
\begin{equation*}
w_0=\sum_{j=1}^\infty P_jw_0.
\end{equation*}
For simplicity, we set $\psi_j:=P_jw_0\in E_j$.
Hence,
\begin{equation*}
w(t)
=
\sum_{j=1}^\infty
e^{-\mu_jt}\psi_j.
\end{equation*}
Exploiting the graph norm estimate \eqref{cont-normaltrace}, we justify the application of the normal trace operator to this expansion. 
Therefore, for every fixed $\theta$, 
$$
\sum_{j=1}^\infty
e^{-\mu_jt}
\gamma_\nu(a_\theta\nabla\psi_j)
$$
converges uniformly for \(t\in[\varepsilon,\infty)\), for every $\varepsilon>0$.
Consequently,
\begin{equation}\label{eq:trace-decomp}
\sum_{j=1}^\infty
e^{-\mu_jt}
\gamma_\nu(a_\theta\nabla\psi_j)
=
0
\qquad
\text{in }H^{-1/2}(\Gamma_R),
\quad
t>0.
\end{equation}

Assume by contradiction that $w_0\neq0$.
Let $j_0:=\min\{j\ge1:\psi_j\neq0\}$. Such an index exists since $w_0\neq0$.

Multiplying \eqref{eq:trace-decomp} by
$e^{\mu_{j_0}t}$ yields
$$
\gamma_\nu(a_\theta\nabla\psi_{j_0})
+
\sum_{j=j_0+1}^\infty
e^{-(\mu_j-\mu_{j_0})t}
\gamma_\nu(a_\theta\nabla\psi_j)
=
0.
$$

Since $\mu_j>\mu_{j_0}$ for every $j>j_0$, using the spectral convergence argument applied to the normal trace operator for the rescaled series, the tail of the above
expansion converges to zero in $H^{-1/2}(\Gamma_R)$, as
$t\to+\infty$. Hence, letting
$t\to+\infty$ we obtain
\begin{equation*}
\gamma_\nu(a_\theta\nabla\psi_{j_0})=0
\qquad\text{on }\Gamma_R.
\end{equation*}

Moreover,
$\psi_{j_0}\in E_{j_0}$ satisfies $A\psi_{j_0}
=
-\mu_{j_0}\psi_{j_0}$,
and therefore $\gamma\psi_{j_0}=0$ on $\Gamma_R$.
Since $a_\theta$ is smooth and strictly positive on the nondegenerate boundary
portion $\Gamma_R$, the eigenvalue equation is uniformly elliptic in a
neighborhood of $\Gamma_R$. 
Moreover, $\gamma_\nu(a_\theta\nabla\psi_{j_0})=(R-r)^\theta\partial_\nu\psi_{j_0}$ on $\Gamma_R$.
Hence, $\psi_{j_0}$ satisfies an elliptic
Cauchy problem there, with vanishing Dirichlet and weighted Neumann
data. By uniqueness for the elliptic Cauchy problem (see \cite[Theorem 3.3.1]{Isakov2010}), the vanishing Cauchy data imply that \(\psi_{j_0}\) vanishes in a neighborhood of $\Gamma_R$.

Since $\psi_{j_0}$ solves an elliptic equation in $\Omega$ and vanishes
in a nonempty open subset of $\Omega$, the interior unique continuation
property for elliptic equations yields $\psi_{j_0}\equiv0$ in $\Omega$.
This contradicts the definition of $j_0$.

Therefore, $w_0=0$, namely $u_0=\widetilde u_0$.
\end{proof}

\begin{Remark}
The second statement of Theorem~\ref{thm:uniq-theta-total-flux} still holds if the pointwise flux is known only on $\Sigma\times(t_1,t_2)$, where $\Sigma\subset\Gamma_R$ is a nonempty, open subset. Indeed, in the proof, $\psi_{j_0}$ has vanishing Cauchy data on $\Sigma$, and the uniqueness for the elliptic Cauchy problem, together with unique continuation, still gives $\psi_{j_0}\equiv0$.
\end{Remark}

\subsection{An abstract spectral criterion for uniqueness}

In this section, we reformulate the uniqueness results of Theorem~\ref{thm:uniq-theta-total-flux} as an abstract criterion for the identification of a parameter and of an initial datum.

We consider an abstract family of evolution equations
\begin{equation*}
\partial_tu-A(q)u=0,
\qquad
u(\cdot,0)=u_0,
\end{equation*}
where $q$ is an unknown parameter.
Let $H$ and $Y$ be Hilbert spaces, and let $Q\subset\mathbb R$ be the
set of admissible parameters. For every $q\in Q$, we
consider a self-adjoint and dissipative operator
\begin{equation*}
A(q):D(A(q))\subset H\longrightarrow H
\end{equation*}
with compact resolvent. 
We also assume that $A(q)$ is strictly dissipative, namely, for every $q\in Q$
there exists $c_q>0$ such that
\begin{equation*}
\langle A(q)v,v\rangle_H
\leq -c_q\|v\|_H^2,
\qquad v\in D(A(q)).
\end{equation*}
Let $\mathcal B_q:D(A(q))\longrightarrow Y$ be a linear observation operator, continuous with respect to the graph norm, that is, for every $q\in Q$ there exists $C_q>0$ such that
\begin{equation*}
\|\mathcal B_qv\|_Y
\leq C_q\left(\|v\|_{H}+\|A(q)v\|_{H}\right),
\qquad v\in D(A(q)).
\end{equation*}
Finally, let $\ell\in Y'$ be a nonzero continuous linear functional.

Under these assumptions, the spectrum of $-A(q)$ consists of positive eigenvalues of finite multiplicity, with no finite accumulation point. We denote the distinct eigenvalues, arranged in increasing order, by
\begin{equation*}
0<\mu_1(q)<\mu_2(q)<\cdots,
\qquad
\mu_j(q)\longrightarrow+\infty.
\end{equation*}
For every $j\in\mathbb N$, we denote by $E_j(q):=\ker(A(q)+\mu_j(q)I)$ the corresponding eigenspaces and by $P_j(q):H\longrightarrow E_j(q)$ the orthogonal projections onto them. 
We do not assume that the eigenvalues are simple. Hence, the eigenspaces $E_j(q)$ may have dimensions greater than one.
Observe that under the assumptions of self-adjointness, dissipativity and compact resolvent, strict dissipativity is equivalent to $0\notin\sigma(A(q))$.

For every fixed $q\in Q$, the solution of the evolution equation is given by the analytic semigroup generated by $A(q)$, and admits the spectral representation
\begin{equation*}
u(t)=e^{tA(q)}u_0
=\sum_{j=1}^{\infty}e^{-\mu_j(q)t}P_j(q)u_0,
\qquad t>0.
\end{equation*}
Moreover, for every $v\in H$ and every $\varepsilon>0$, the
spectral expansion
\begin{equation*}
e^{tA(q)}v
=
\sum_{j=1}^{\infty}e^{-\mu_j(q)t}P_j(q)v
\end{equation*}
converges in the graph norm of $D(A(q))$, uniformly for
$t\geq\varepsilon$. Consequently, since
$\mathcal B_q:D(A(q))\to Y$ is continuous with respect to
the graph norm, the observed spectral expansion
\begin{equation*}
\mathcal B_q e^{tA(q)}v
=
\sum_{j=1}^{\infty}
e^{-\mu_j(q)t}\mathcal B_qP_j(q)v
\end{equation*}
converges in $Y$, uniformly for $t\geq\varepsilon$.

We aim at establishing conditions ensuring that the parameter $q$ can be uniquely identified from the observation of the corresponding solution on a nonempty open time interval $(t_1,t_2)$. 
We also investigate under which additional assumptions the initial datum $u_0$ can be uniquely determined.

\begin{Theorem}
Let $A(q):D(A(q))\subset H\longrightarrow H$, for $q\in Q$, be a self-adjoint and strictly dissipative operator with compact resolvent, let $\mathcal B_q:D(A(q))\longrightarrow Y$ be a linear observation operator, continuous with respect to the graph norm, and let $\ell\in Y'$ be the nonzero
continuous linear functional introduced above. For $i=1,2$, let $(q_i,u_{0,i})\in Q\times H$ and $u_i(t):=e^{tA(q_i)}u_{0,i}$, and let $(t_1,t_2)\subset (0,+\infty)$ be a nonempty open interval.

\begin{itemize}
\item
Assume that the following conditions hold:
\begin{enumerate}
    \item[(1)] The first eigenvalue $\mu_1(q)$ depends strictly
monotonically on the parameter $q$.
    \item[(2)] The first observed spectral component of the two pairs does not vanish:
    \begin{equation}\label{obs-first-comp}
    \ell\bigl(\mathcal B_{q_i}P_1(q_i)u_{0,i}\bigr)\neq0, \qquad i=1,2.
    \end{equation}
\end{enumerate}
If $\ell(\mathcal B_{q_1}u_1(t))
=
\ell(\mathcal B_{q_2}u_2(t))$ for all $t\in(t_1,t_2)$,
then $q_1=q_2$.

\item Assume that $q_1=q_2:=q$ and that the following condition holds:
\begin{enumerate}
    \item[(3)] For every $j\in\mathbb N$, the restriction
    \begin{equation*}
\mathcal B_q|_{E_j(q)}:E_j(q)\longrightarrow Y
\end{equation*}
is injective.
\end{enumerate}
If $\mathcal B_{q}u_1(t)=\mathcal B_{q}u_2(t)$ for all $t\in(t_1,t_2)$, then
$u_{0,1}=u_{0,2}$. Conversely, if condition (3) fails for some $j$, there exist $u_{0,1}\neq u_{0,2}$ in $H$ with $\mathcal B_{q}u_1(t)=\mathcal B_{q}u_2(t)$ for all $t>0$.
\end{itemize}
\end{Theorem}

\begin{proof}
Since $A(q)$ is self-adjoint, dissipative and has compact
resolvent, its spectral decomposition yields
\begin{equation*}
H=\overline{\bigoplus_{j\geq1}E_j(q)}.
\end{equation*}
Moreover, the analyticity of the semigroup and the continuity
of $\mathcal B_q$ with respect to the graph norm imply
that $t\mapsto\mathcal B_qu(t)$ is analytic for $t>0$. Hence every equality of the observations on $(t_1,t_2)$ holds for every $t>0$.

We first prove that $q_1=q_2$.
 Applying the spectral representation to the equality of the scalar observations $\ell(\mathcal B_{q_1}u_1(t))=\ell(\mathcal B_{q_2}u_2(t))$, we get
\begin{equation}\label{eq-obs}
\sum_{j=1}^{\infty}
e^{-\mu_j(q_1)t}
\ell\bigl(\mathcal B_{q_1}P_j(q_1)u_{0,1}\bigr)=\sum_{j=1}^{\infty}
e^{-\mu_j(q_2)t}
\ell\bigl(\mathcal B_{q_2}P_j(q_2)u_{0,2}\bigr), \qquad t>0.
\end{equation}
 Suppose, by contradiction,
that $q_1\neq q_2$. By the strict monotonicity of
$q\mapsto\mu_1(q)$, we have $\mu_1(q_1)\neq\mu_1(q_2)$.
Without loss of generality, we assume that $\mu_1(q_1)<\mu_1(q_2)$.
 Multiplying both sides in \eqref{eq-obs} by $e^{\mu_1(q_1)t}$, we obtain
\begin{equation*}
\begin{aligned}
&\ell\bigl(\mathcal B_{q_1}P_1(q_1)u_{0,1}\bigr)
+
\sum_{j\geq 2}
e^{-(\mu_j(q_1)-\mu_1(q_1))t}
\ell\bigl(\mathcal B_{q_1}P_j(q_1)u_{0,1}\bigr)
\\[2mm]
&=
e^{-(\mu_1(q_2)-\mu_1(q_1))t}
\ell\bigl(\mathcal B_{q_2}P_1(q_2)u_{0,2}\bigr)
+
\sum_{j\geq 2}
e^{-(\mu_j(q_2)-\mu_1(q_1))t}
\ell\bigl(\mathcal B_{q_2}P_j(q_2)u_{0,2}\bigr).
\end{aligned}
\end{equation*}
Since $\mu_j(q_1)>\mu_1(q_1)$ for $j\geq 2$, and $\mu_j(q_2)>\mu_1(q_1)$ for $j\geq 1$,
all the corresponding exponential terms vanish as
$t\to+\infty$. The convergence of the spectral expansions
in the graph norm for the rescaled series, together with the continuity of
$\ell\circ\mathcal B_{q_i}$, justifies passing to the limit in
the spectral tails. We thus obtain
$$
\ell\bigl(\mathcal B_{q_1}P_1(q_1)u_{0,1}\bigr)=0,
$$
which contradicts \eqref{obs-first-comp} for $i=1$.
Therefore, $q_1=q_2$.

We now prove the uniqueness of the initial datum. Set
$q:=q_1=q_2$ and $w_0:=u_{0,1}-u_{0,2}$.
By linearity and the equality of the observations,
\begin{equation*}
\mathcal B_q e^{tA(q)}w_0=0,
\qquad t>0.
\end{equation*}
Writing the spectral decomposition of $w_0$, we obtain
\begin{equation*}
\sum_{j=1}^{\infty}
e^{-\mu_j(q)t}\mathcal B_qP_j(q)w_0=0
\quad\text{in }Y,\qquad t>0.
\end{equation*}

We successively isolate the contributions associated with
the distinct eigenvalues. Multiplying the previous identity
by $e^{\mu_1(q)t}$ and letting $t\to+\infty$, the convergence of the spectral expansion
in the graph norm for the rescaled series and the continuity of $\mathcal B_q$
give
\begin{equation*}
\mathcal B_qP_1(q)w_0=0.
\end{equation*}
By the injectivity of $\mathcal B_q$ on $E_1(q)$, this
implies $P_1(q)w_0=0$.
Repeating the same argument after removing the previous
spectral component, we obtain $P_j(q)w_0=0$, for every $j\in\mathbb N$.
Since the eigenspaces form a complete orthogonal
decomposition of $H$, it follows that $w_0=0$,
and hence $u_{0,1}=u_{0,2}$.
Conversely, if $0\neq v\in E_j(q)$ satisfies $\mathcal{B}_q v=0$, then the initial data $u_{0,1}=v$ and $u_{0,2}=0$ give $\mathcal{B}_q u_1(t)= e^{-\mu_j(q)t}\mathcal{B}_q v=0=\mathcal{B}_q u_2(t)$ for all $t>0$.
This concludes the proof.
\end{proof}

\begin{Remark}
In this abstract setting, no specific boundary
conditions are prescribed. Their effect is implicitly encoded
in the domain of the operator $A(q)$ and in
the associated quadratic form.
In our concrete problem, the homogeneous Dirichlet condition
imposed on the outer boundary $\Gamma_R$ is essential to
establish the weighted Poincar\'e inequality. Together with
the nonnegativity of the diffusion coefficient, this inequality
yields the coercivity of the associated quadratic form and
hence the strict dissipativity of the operator $A$.
Thus, in the abstract formulation, strict dissipativity
replaces the coercivity property that, in the concrete
problem, is obtained from the boundary conditions and the
weighted Poincar\'e inequality. In particular, it ensures
that the spectrum of $-A(q)$ is strictly positive.
\end{Remark}

\begin{Remark} We also note the following:

\begin{itemize}

\item The two uniqueness conclusions
involve different observations. To identify the parameter, we only use the scalar
observation $\ell\circ\mathcal B_q$. To identify the initial datum, instead, we
use the full observation $\mathcal B_q$, with values
in $Y$, and require its injectivity on each eigenspace.

\item If the first eigenvalue is simple and
$\varphi_1(q)$ is a normalized first eigenfunction, the
nonvanishing condition on the first observed spectral component
can be written as
\begin{equation*}
\langle u_0,\varphi_1(q)\rangle_H\,
\ell\bigl(\mathcal B_q\varphi_1(q)\bigr)\neq0.
\end{equation*}
Thus, this condition amounts to requiring both that the
initial datum is not orthogonal to the first eigenfunction
and that the observation does not vanish on that
eigenfunction. If the first eigenvalue is multiple, the
formulation \eqref{obs-first-comp} is the appropriate one and does not require choosing a
particular eigenfunction in the first eigenspace.

\item Theorem~\ref{thm:uniq-theta-total-flux} corresponds to the choice $H=L^2(\Omega)$, $q=\theta$, $Y=H^{-1/2}(\Gamma_R)$, $\mathcal B_\theta v=\gamma_\nu(a_\theta\nabla v)|_{\Gamma_R}$ and $\ell(g)=\int_{\Gamma_R}g\,dS$ for $g\in Y$, so that $\ell\circ\mathcal B_\theta$ is the total flux. In this case, the observation does not vanish on the first eigenfunction, since
$\ell(\mathcal B_\theta\varphi_1^\theta)=\int_{\Gamma_R}\gamma_\nu(a_\theta\nabla\varphi_1^\theta)\,dS=-\lambda_1^\theta\int_\Omega\varphi_1^\theta\,dx\neq0$ by the positivity of $\lambda_1^\theta$ and $\varphi_1^\theta$, and \eqref{obs-first-comp} reduces to \eqref{hyp-uniq}.

\item The injectivity of $\mathcal B_q$ on each eigenspace
$E_j(q)$ is not only sufficient but also necessary for the uniqueness
of an arbitrary initial datum $u_0\in H$. In the concrete inverse problem considered
in this paper, such an injectivity
property is not assumed but proved. 
It follows from the PDE structure, by the uniqueness for the elliptic Cauchy problem near $\Gamma_R$ and the interior unique continuation property. The abstract criterion thus isolates the property of the observation operator that the PDE argument has to provide.
\end{itemize}
\end{Remark}

\section{Numerical results}\label{sec:numerics}

In this section, we show some numerical results related to the identification of the degeneracy power $\theta \in [1,2)$ and of the initial data for the problem
\begin{equation}\label{eq.cp} 
\begin{cases}
  \partial_t u -\operatorname{div} (a(x)\nabla u) = 0  & \text{in }  \Omega\times(0,T),   
  \\[1mm]
 u = 0                              & \text{on }   \Gamma_R \times (0,T),
\\[1mm]
\gamma_\nu(a(x)\nabla u) = 0 & \text{on }   \Gamma_r \times (0,T),
\\[2mm]
u(x,0) = u_0(x)                       & \text{in }   \Omega,
\end{cases}
\end{equation}
where $a(x) = (|x| - r)^\theta$, $\Omega=\{x\in\mathbb{R}^2 : r < |x|<R\}$, $0<r<R\leq r+1$, $\Gamma_R=\{x\in\mathbb{R}^2 : |x|=R\}$ and $\Gamma_r=\{x\in\mathbb{R}^2 : |x|=r\}$. The three-dimensional case is considered in Subsection~\ref{subsec:3D}.

We first study separately the following two inverse problems, and then, in Subsection~\ref{subsec:joint}, their simultaneous solution:
\begin{problem}\label{IP1}
Find $\theta \in [1,2)$  from the integrated flux on the external boundary 
$$
\Phi(t) =\displaystyle\int_{\Gamma_R} \gamma_\nu(a(x)\nabla u) \, dS, \quad \text{ for } t\in (t_1,t_2), \quad 0<t_1<t_2.
$$
\end{problem}

\begin{problem}\label{IP2}
Find $u_0(x)$  from the pointwise flux on the external boundary 
$$
\eta(x,t) = \gamma_\nu(a(x)\nabla u)\quad \text{ on }  \Gamma_R \times (t_1,t_2).
$$
\end{problem}

\begin{Remark}
    In Inverse Problem 1 we consider a simplified setting compared with the theoretical uniqueness result. Indeed, in Theorem~\ref{thm:uniq-theta-total-flux}, the integrated flux uniquely determines the degeneracy power $\theta$ even when the initial datum is unknown, provided that it satisfies \eqref{hyp-uniq}. In Tests \ref{test1} and \ref{test3}, instead, we assume that the initial datum is known and we reconstruct only the degeneracy power. The simultaneous reconstruction of $\theta$ and $u_0$ from the pointwise flux $\eta(x,t)$ is considered in Subsection~\ref{subsec:joint}.
\end{Remark}

 \begin{Remark}\label{rem7.3}
In all the following tests, the initial data are strictly positive in $\Omega$ and vanish on $\Gamma_R$. Hence, by Remark~\ref{positivity-u0}, the assumptions
of Theorem~\ref{thm:uniq-theta-total-flux} are satisfied.
\end{Remark}

In what follows, the problem \eqref{eq.cp} will be discretized with $P_1$-Lagrange finite elements in space, on a suitable mesh $\mathcal{T}_h$ of $\Omega$, and with an implicit scheme in time. Let $W_h = \{ v_h\in C^0(\overline{\Omega}) | \: v_h \big |_{T}\in P_1(T) \, \forall\, T\in\mathcal{T}_h \}$ and  $V_h = \{ v_h\in W_h| \: v_h\big |_{\Gamma_R} = 0   \}$. We consider $M>0$ subintervals uniformly distributed in $[0,T]$ with the length $ \tau = T/M$ (the time step of the numerical scheme) and $t_k = k\, \tau$, $k = 0,\dots M$, and we denote by $u^k_h\in V_h$ the approximation of $u(\cdot,t_k)$, with $u^0_h$ the interpolant of $u_0$.
For all $k=1,\dots,M$, the discrete solution $u^k_h\in V_h$ satisfies
\begin{equation}\label{eq.discrete3D}
\int_\Omega D_\tau u^k_h\,v_h\,dx + \int_\Omega a(x)\nabla u^k_h\cdot\nabla v_h\,dx = 0
\qquad \forall\, v_h\in V_h,
\end{equation}
where $D_\tau u^k_h$ is the backward difference approximation of $\partial_t u(\cdot,t_k)$ given by the Gear’s scheme,
\begin{equation}\label{eq.bdf2}
D_\tau u^k_h=\frac{3u^k_h-4u^{k-1}_h+u^{k-2}_h}{2\tau}, \qquad k\ge 2.
\end{equation}
Since \eqref{eq.bdf2} involves two previous time levels, the first step $k=1$ is computed with the implicit Euler scheme,
\begin{equation}\label{eq.euler}
D_\tau u^1_h=\frac{u^1_h-u^0_h}{\tau}.
\end{equation}
The scheme is implicit and unconditionally stable, each time step requires the solution of one linear system, and its error is $\mathcal O(\tau^2)$. This second order accuracy in time is important in our setting, since the data and the minimization problem are computed with different discretizations (see Table~\ref{tab:tau} below). The same scheme is used in all the tests below (Tests~\ref{test1}, \ref{test2}, ~\ref{test3} and ~\ref{test4}).

Since $a$ does not depend on time, only two matrices are needed for each value of $\theta$: $\frac{1}{\tau} M+ K_\theta$ for the first step $k=1$ and $\frac{3}{2\tau} M+K_\theta$ for $k\ge 2$, where $ M$ and $K_\theta$ are the mass and stiffness matrices of $V_h$, respectively. Therefore, both matrices can be assembled and factorized only once for each value of $\theta$; this is done in the three-dimensional Test~\ref{test3}, where the cost of the factorization is significant.

\medskip
\noindent\textbf{Evaluation of the coefficient $a$.}
The vertices of the discrete inner boundary $\Gamma_{r,h}$ (a polygon in 2D, a polyhedral surface in 3D) lie on $\Gamma_r$, so its edges or faces lie in $\{|x|<r\}$, where $(|x|-r)^\theta$ is not defined. In all the tests, $a$ is not interpolated: the function $a_\theta(x)=\big(\max(|x|-r,0)\big)^\theta$ is evaluated at the quadrature points of each element, both in the matrices and in the fluxes \eqref{eq.4} and \eqref{eq.etah}, for the data and for the minimization problem. In 2D the truncation is never active, since all the quadrature points satisfy $|x|-r\ge3.8\times10^{-3}$. In 3D, $a_\theta$ vanishes in a thin layer between $\Gamma_{r,h}$ and $\Gamma_r$ (of thickness at most $4.4\times10^{-2}$ on $\mathcal T_h$); replacing $a_\theta$ there by $\big||x|-r\big|^\theta$ changes the flux by only $4.4\times10^{-5}$, whereas replacing $a_\theta$ by its $P_1$ interpolant changes it by $5.6\%$, more than four times the discretization error ($1.3\%$, see Test~\ref{test3}).
\subsection{Degeneracy power reconstruction}

Let us consider the Inverse Problem~\ref{IP1}. 
 Therefore, given $\Phi(t)$ for $t\in (t_1,t_2)$, our goal is  to find $\theta \in [1,2)$ such that the corresponding solution, $u^\theta$, to \eqref{eq.cp} satisfies
\begin{equation*}
\displaystyle\int_{\Gamma_R} \gamma_\nu(a_\theta(x)\nabla u^\theta)(x,t) \, dS = \Phi(t), \quad \text{ for } t\in (t_1,t_2), \quad 0<t_1<t_2\le T.
\end{equation*}

In order to perform the reconstruction process, we reformulate the inverse problem as the following optimization problem: 

\begin{equation}\label{optpb1}
\left\{\begin{array}{l}
\text{Minimize  $\mathcal{J}(\theta) $, }   \\[1mm]
\text{where $\theta\in \mathcal{U}^{\theta}_{ad}$ and $u^\theta$ satisfies \eqref{eq.cp},}
\end{array}\right.
\end{equation}

\noindent
where $\mathcal{U}^{\theta}_{ad}= \{\theta: \theta\in [1,2-\delta]\}$, with a fixed small $\delta>0$ ($\delta=0.01$ in the tests below), and $\mathcal{J} : \theta\in \mathcal{U}^{\theta}_{ad}\mapsto \mathds{R}$ defined as follows:

\begin{equation*}
\mathcal{J}(\theta) = \dfrac{1}{2}\displaystyle  \int_{t_1}^{t_2} \Big|\Phi(t) -  \int_{\Gamma_R} \gamma_\nu(a_\theta(x)\nabla u^\theta)(x,t) \, dS 	\Big| ^2 \, dt.
\end{equation*}

\medskip

The optimization problem~\eqref{optpb1} is solved with \texttt{IPOPT} (\textit{Interior Point OPTimizer}) through the \texttt{FreeFem++} interface \texttt{ff-Ipopt} (see the description of the optimizer below), using $P_1$-Lagrange finite elements for the direct problem. The gradient is approximated using finite differences and passed to  \texttt{IPOPT}.

However, computing the flux $\Phi(t)$ directly as
$\int_{\Gamma_R} \gamma_\nu(a(x)\nabla u_h)(x,t)\, dS$ is inaccurate for
$P_1$ elements, because $\nabla u_h$ is constant on each triangle. We therefore
compute it variationally.
For the exact solution, multiplying \eqref{eq.cp}  by any smooth $w$ with $w=1$ on $\Gamma_R$ and
$w=0$ on $\Gamma_r$ and integrating by parts gives
\begin{equation}\label{eq.fluxweak}
\Phi(t)=\int_\Omega \partial_t u\, w\,dx+\int_\Omega a(x)\nabla u\cdot\nabla w\,dx ,
\end{equation}
an identity that does not depend on the choice of $w$. Let us remark that \eqref{eq.fluxweak} can also be taken as the definition of the integrated flux in a weak sense, without requiring the normal trace $\gamma_\nu(a\nabla u)$ to be a function on $\Gamma_R$; the discrete flux below is the counterpart of \eqref{eq.fluxweak}.

The discrete equations \eqref{eq.discrete3D} are imposed only for test functions
$v_h\in V_h$, which vanish on $\Gamma_R$; hence they are not imposed at the degrees of freedom on $\Gamma_R$, the boundary flux is not an
unknown of the discrete problem, and it has to be recovered a posteriori. Let $w_h\in W_h$ be the
nodal function equal to $1$ at the nodes of $\Gamma_R$ and $0$ at all other
nodes. Note that $w_h\notin V_h$ on purpose: $w_h|_{\Gamma_R}\equiv 1$, while
$w_h$ vanishes on $\Gamma_r$ and outside the layer of elements adjacent to
$\Gamma_R$. We then define the discrete flux as
\begin{equation}\label{eq.4}
\Phi_h(t_k):=\int_\Omega D_\tau u_h^k\,w_h\,dx
+\int_\Omega a(x)\nabla u_h^k\cdot\nabla w_h\,dx ,
\end{equation}
with the same discrete time derivative $D_\tau$ as in the scheme. 
In algebraic terms, $\Phi_h(t_k)$ is the sum of the algebraic residuals of the discrete equations, evaluated at $u_h^k$, associated with the boundary degrees of freedom on $\Gamma_R$ (the residuals associated with the remaining degrees of freedom vanish by \eqref{eq.discrete3D}).

The flux is observed at the $N$ times $s_n=n\,dt$, $n=1,\dots,N$, where $dt=T/N$ denotes the spacing between two observations; $dt$ is a multiple of the time step $\tau$ of the scheme. Accordingly, the observation interval is $[t_1,t_2]=[s_1,s_N]=[dt,T]$. The discrete functional is the least-squares misfit on the $N$ observation samples, normalized by the energy of the data,
\begin{equation}\label{eq.Jh3D}
\mathcal{J}_h(\theta)=\frac{1}{J_{ref}}\,\frac{ dt}{2}\sum_{n=1}^{N}\big|\Phi(s_n)-\Phi_h^{\theta}(s_n)\big|^2,
\qquad J_{ref}=\frac{ dt}{2}\sum_{n=1}^{N}|\Phi(s_n)|^2.
\end{equation}
The factor $dt/2$ cancels in \eqref{eq.Jh3D} with the normalization and is kept only to show the analogy with $\mathcal J$. 
The normalization makes $\mathcal J_h$ dimensionless and expresses the squared mismatch relative to the energy of the observations
(in the tests below, the initial cost is about $1.3\times10^{-1}$ in Test~\ref{test1} and $1.3\times10^{-1}$ at $\theta=1$ in Test~\ref{test3}). Note also that $\sqrt{\mathcal J_h(\theta)}$ is the relative error of the computed flux $\Phi_h^\theta$ in the discrete $\ell^2$ norm over the observation times; all the relative errors of the integrated flux reported in Tests~\ref{test1} and~\ref{test3} are measured in this norm.
The derivative $\mathcal{J}_h'(\theta)$ is approximated by the centered difference quotient $\big(\mathcal{J}_h(\theta+\varepsilon)-\mathcal{J}_h(\theta-\varepsilon)\big)/(2\varepsilon)$, with $\varepsilon=10^{-4}$.

In the following tests the flux is observed at $N=20$ equispaced times, that is, $dt = T / 20$, $t_1 = dt$ and $t_2 = T$.

The minimization is performed with \texttt{IPOPT}~\cite{Wachter}, through the \texttt{ff-Ipopt} interface of \texttt{FreeFem++}~\cite{Hecht}. \texttt{IPOPT} implements a primal-dual interior point method with a filter line-search~\cite{Wachter} (see~\cite{Forsgren} for a review of interior methods for nonlinear optimization), and the bound constraints of the admissible sets are handled through a logarithmic barrier. Let us remark that the optimization problems considered here have only one (Tests~\ref{test1} and~\ref{test3}), two (Test~\ref{test2}) or three (Test~\ref{test4}) unknowns: the computational cost lies in the evaluation of the functional, since each evaluation requires the solution of the direct problem on the whole mesh, and each evaluation of the finite-difference gradient requires two more direct solves per unknown. 

\begin{figure}[h!]
  \centering
  \includegraphics[width=0.32\textwidth]{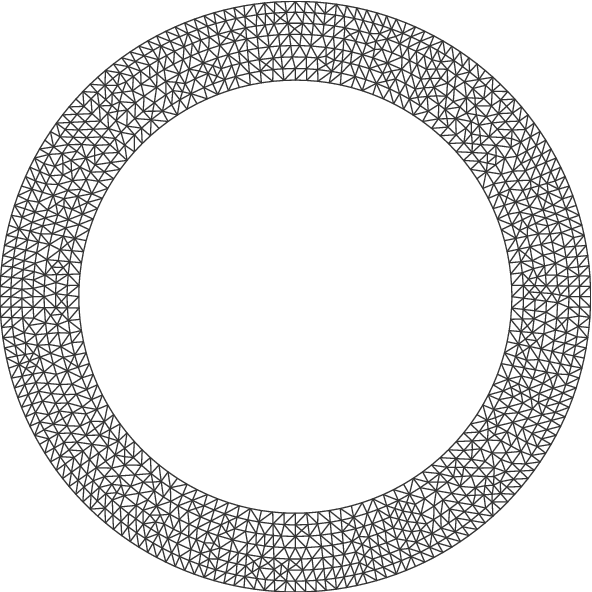}\hfill
  \includegraphics[width=0.32\textwidth]{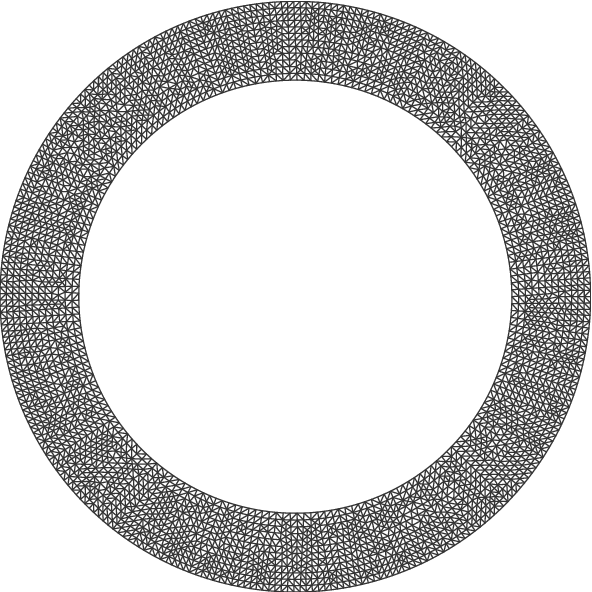}\hfill
  \includegraphics[width=0.32\textwidth]{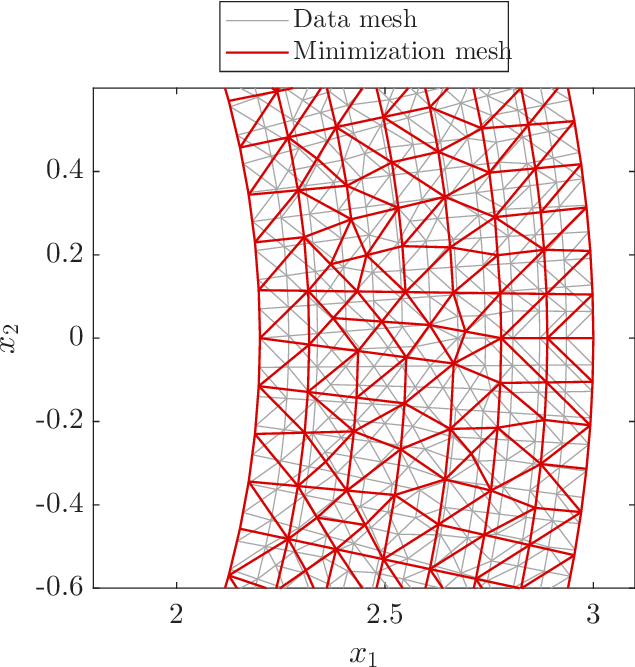}
  \caption{Test~\ref{test1}: Left: minimization mesh $\mathcal T_h$ ($2296$ triangles, $1298$ vertices).  Center:  data mesh $\mathcal T_h^d$ ($6642$ triangles and $3567$ vertices). Right: zoom of both
  meshes superposed (gray: $\mathcal T_h^d$, red: $\mathcal T_h$).}
  \label{fig.mesh}
\end{figure}

\begin{figure}[h!]
\centering
\includegraphics[width=0.49\linewidth]{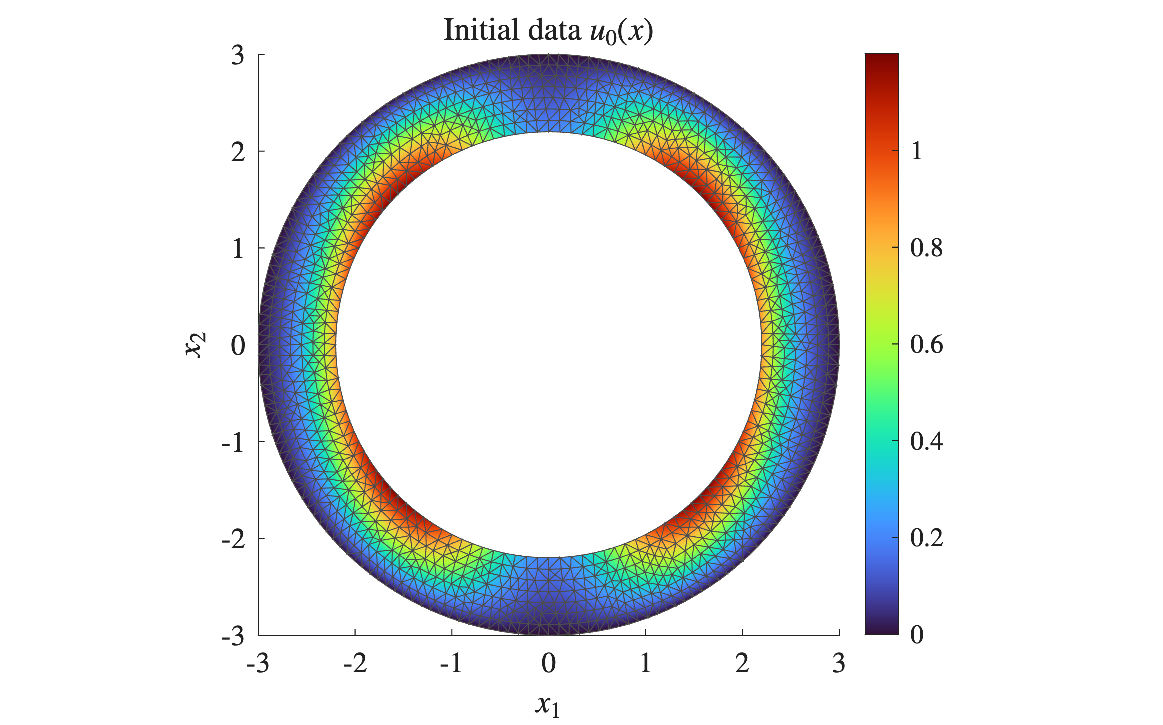}  
\includegraphics[width=0.49\linewidth]{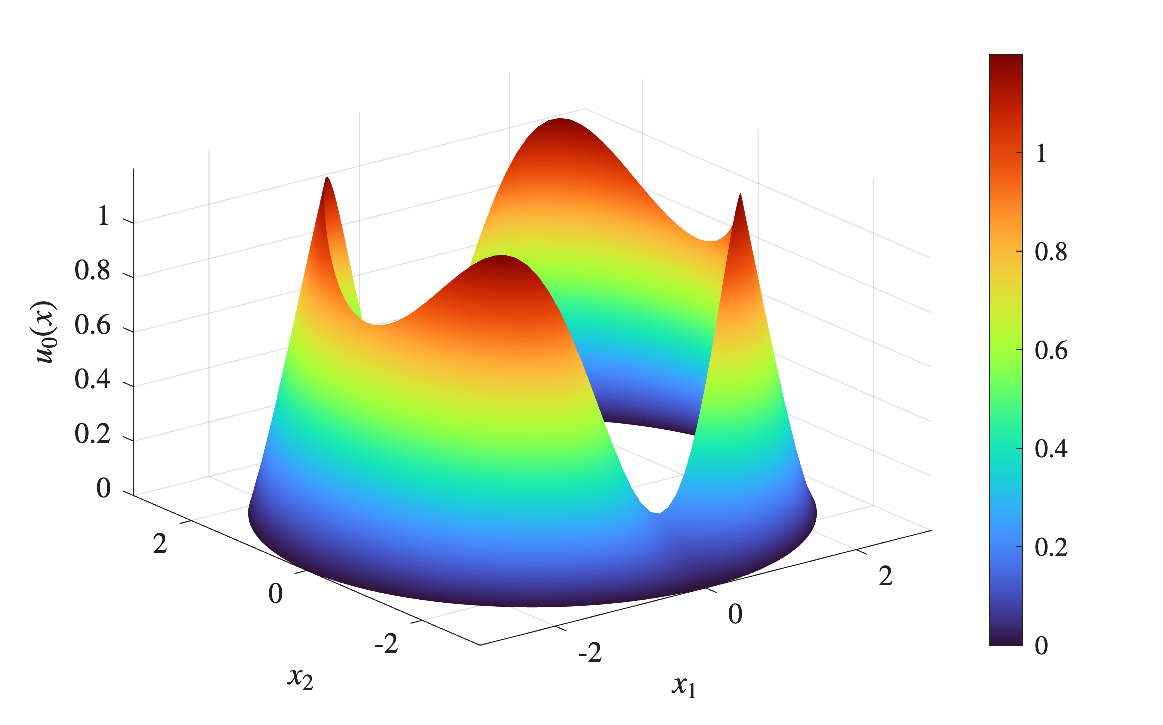}
\caption{Test~\ref{test1}: Initial data. }
\label{Initial_data_u0_3D}
\end{figure}

\begin{figure}[h!]
\bigskip
\centering
\includegraphics[width=0.8\linewidth]{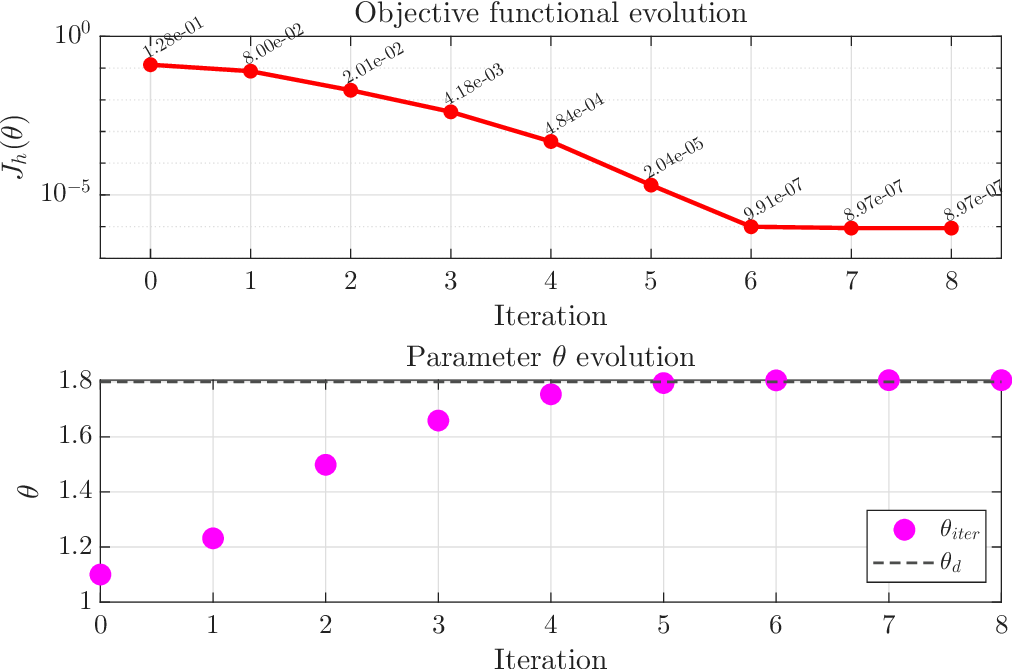}
\caption{Test~\ref{test1}: Evolution of the cost in the \texttt{IPOPT} algorithm  and iterations in the computation of $\theta$ by minimization algorithm, $\theta_i=1.1$.}
\label{IPOPT_convergence}
\end{figure}

\begin{figure}[h!]
\centering
\includegraphics[width=0.8\linewidth]{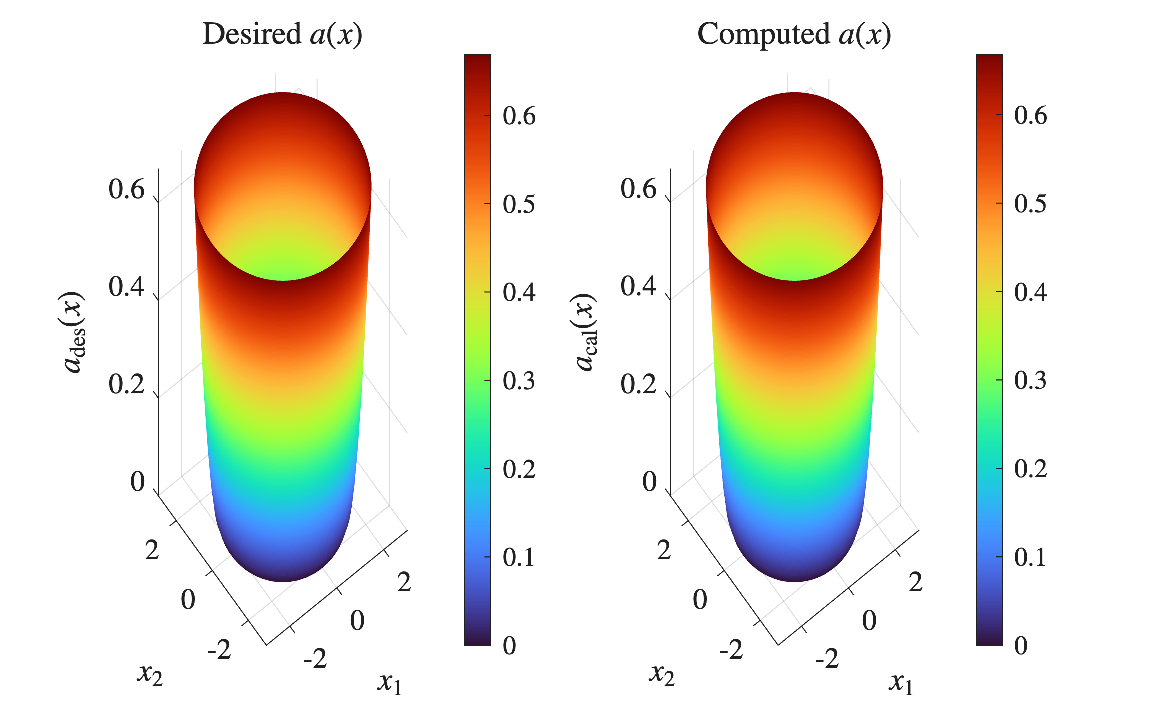}
\caption{Test~\ref{test1}: Desired diffusion and computed diffusion. }
\label{Diffusion_coefficient_3D}
\end{figure}

\begin{figure}[h!]
  \centering
  \includegraphics[width=0.65\textwidth]{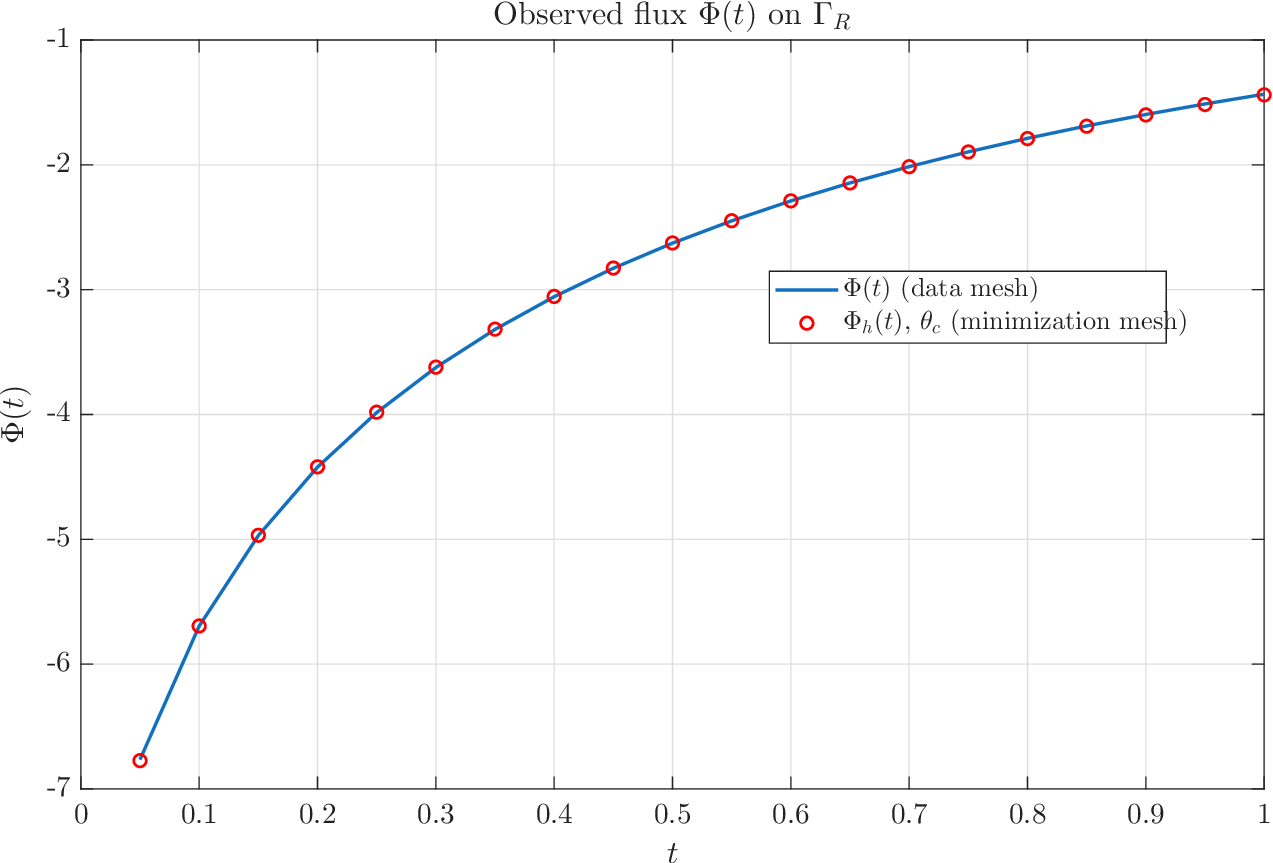}
  \caption{Test~\ref{test1}: Observed flux $\Phi(t)$ (computed on
  $\mathcal T_h^d$) and flux $\Phi_h(t)$ computed on $\mathcal T_h$ with
  $\theta_c$.}
  \label{fig:test1_phi}
\end{figure}

\medskip
\noindent\textbf{Settings of \texttt{IPOPT}.} We use \texttt{IPOPT} (version 3.12.4) with its default options, except for the maximum number of iterations in Test~\ref{test3}, which is set to $100$ (the default is $3000$). No Hessian is supplied to \texttt{IPOPT}. Instead, the Hessian of the functional is replaced by a quasi-Newton (BFGS) matrix, which is updated at each iteration from the change of the gradient between two consecutive iterates, so that only the functional and its gradient are needed. For one unknown (Tests~\ref{test1} and~\ref{test3}), this reduces to the secant approximation $\mathcal J_h''(\theta_k)\approx\big(\mathcal J_h'(\theta_k)-\mathcal J_h'(\theta_{k-1})\big)/(\theta_k-\theta_{k-1})$. We use the default stopping criterion of \texttt{IPOPT}: the iterations stop when the optimality error, which measures how far the iterate is from satisfying the first-order optimality conditions of the bound-constrained problem, is below $\texttt{tol}=10^{-8}$ (see~\cite{Wachter}).
In all the tests \texttt{IPOPT} terminates with this criterion (``Optimal Solution Found''). The number of iterations and the final optimality error are $8$ and $2.0\times10^{-9}$ in Test~\ref{test1}, $9$ and $4.8\times10^{-9}$ in Test~\ref{test2}, $5$ and $1.5\times10^{-10}$ in Test~\ref{test3}, and $16$ and $3.8\times10^{-9}$ in Test~\ref{test4}.
\begin{test} \label{test1}
The goal is to reconstruct the  degeneracy power $\theta\in[1,2)$ for given initial data $u_0$. 
We will take $r = 2.2$, $R = 3$, $T=1$ and $u_0(x) =(0.2+\sin^2(x_1))(R-|x|)/(R-r)$ (see Figure~\ref{Initial_data_u0_3D}).

In order to avoid the so-called \emph{inverse crime}, the observed data
$\Phi(t)$ and the solution of the minimization problem are computed with
different meshes and different time steps. In both cases we use the Gear’s
scheme \eqref{eq.discrete3D}--\eqref{eq.euler}. The observations are taken at
the times $s_n=n\,dt$, $n=1,\dots,20$, with $dt=T/20=0.05$. The minimization
problem is solved on the mesh $\mathcal T_h$, obtained by taking $120$ and
$180$ segments on the interior and the exterior boundary, respectively
($2296$ triangles and $1298$ vertices), with the time step
$\tau=dt/4=0.0125$. The data are generated on a finer mesh
$\mathcal T_h^{d}$, obtained by taking $197$ and $295$ segments on the interior
and the exterior boundary, respectively ($6642$ triangles and $3567$
vertices), with the time step $\tau^{d}=dt/32=0.0015625$.
The two meshes do not match (see Figure~\ref{fig.mesh}). In both cases, the
flux on $\Gamma_R$ is computed variationally by \eqref{eq.4}.

Let us remark that, in this test, the observations and the two discretizations
use three different time grids in $(0,T]$:
\begin{center}
\renewcommand{\arraystretch}{1.2}
\begin{tabular}{lccc}
\hline
 & time points & spacing & number of points \\
\hline
observations & $s_n=n\,dt$ & $dt=0.05$ & $20$ \\
minimization problem & $t_k=k\,\tau$ & $\tau=dt/4$ & $80$ \\
data & $t^d_k=k\,\tau^d$ & $\tau^d=dt/32$ & $640$ \\
\hline
\end{tabular}
\end{center}
The full grids are different, but every observation time is a time level of
both numerical grids. The functional \eqref{eq.Jh3D} compares the data $\Phi$ with the computed flux
$\Phi_h^\theta$, so it can only be evaluated at the times where both are
available, that is, at the observation times $s_n$, which are common to the
three grids:
\[
s_n=t_{4n}=t^d_{32n}, \qquad n=1,\dots,20 .
\]
In other words, $\Phi_h^\theta(s_n)$ is the flux \eqref{eq.4} computed at the
time level $k=4n$ of the minimization problem, and $\Phi(s_n)$ is the flux
computed at the time level $k=32n$ of the data problem. The flux at the
intermediate time levels is not used in \eqref{eq.Jh3D}. A sum over all the
time levels $t_k$ would require the data at $80$ times instead of $20$, and
would make the observations depend on the time step of the minimization
problem, which is precisely what we want to avoid. For the same reason, the
sum in \eqref{eq.Jh3D} runs over the observation samples, with the observation
spacing $dt$ (and not $\tau$) as weight.

Each of the three grids plays a different role. The observation times $s_n$
are fixed by the experiment and do not depend on the numerical method. The
data grid replaces the continuous problem: with $\tau^d=dt/32$ and the finer
mesh $\mathcal T_h^d$, the discretization error of the data is expected to be much smaller
than that of the minimization problem. For a second order scheme in the
asymptotic convergence regime, the time error is reduced by the factor
$(\tau/\tau^d)^2=64$; this does not mean that the total error of the data is
reduced by the same factor, since the spatial meshes also differ and the
spatial error is reduced much less. The time step $\tau=dt/4$
of the minimization problem is a compromise between accuracy and cost. On the
one hand, the flux is weakly sensitive to $\theta$, so that a small
discretization error in $\Phi_h^\theta$ produces a large error in the
reconstructed value of $\theta$. 

Table~\ref{tab:tau} shows the results obtained
with the same data and the same mesh $\mathcal T_h$ for several values of $\tau$:
with $\tau=dt$ the error in $\theta$ is about seven times larger than with
$\tau=dt/4$, while with $\tau=dt/8$ it is only reduced from $6.0\times10^{-3}$ to
$4.7\times10^{-3}$. The ratios between the errors for two consecutive values of
$\tau$ ($3.2$, $2.3$ and $1.3$) are smaller than the factor $4$ expected for a
second order scheme: for $\tau=dt$ the computation is not yet in the asymptotic
regime, and for $\tau\le dt/4$ the error is dominated by the spatial
discretization on $\mathcal T_h$, which does not depend on $\tau$. Indeed,
writing the error as $C\tau^2+e_s$ and using the values for $\tau=dt/4$ and
$\tau=dt/8$, we obtain that the spatial part $e_s\approx4.3\times10^{-3}$. Therefore, further refinement of $\tau$ does not improve the result significantly.

On the other hand, every iteration
of \texttt{IPOPT} requires several solutions of the direct problem, so the cost of
taking $\tau=\tau^d$ would be eight times higher. Finally, $dt/\tau$ and
$dt/\tau^d$ are integers, so that every observation time is a time level of
both discretizations and no interpolation in time is needed.
\begin{table}[h!]
\centering
\renewcommand{\arraystretch}{1.2}
\begin{tabular}{ccccc}
\hline
$\tau$ & $\theta_c$ & $|\theta_c-\theta_d|$ & ratio & $\mathcal J_h(\theta_c)$ \\
\hline\hline
$dt$   & $1.84484$ & $4.5\times10^{-2}$ & --    & $4.7\times10^{-4}$ \\
$dt/2$ & $1.81395$ & $1.4\times10^{-2}$ & $3.2$ & $3.4\times10^{-5}$ \\
$dt/4$ & $1.80603$ & $6.0\times10^{-3}$ & $2.3$ & $9.0\times10^{-7}$ \\
$dt/8$ & $1.80470$ & $4.7\times10^{-3}$ & $1.3$ & $5.2\times10^{-7}$ \\
\hline
\end{tabular}
\caption{Test~\ref{test1}: Computed value $\theta_c$ and error for several time
steps $\tau$ of the minimization problem, with the same data (computed on
$\mathcal T_h^d$ with $\tau^d=dt/32$) and the same mesh $\mathcal T_h$. The ratio
is the quotient between the errors for $2\tau$ and $\tau$.}
\label{tab:tau}
\end{table}
We choose $\theta_i=1.1$ as initial guess for recovering the desired value of $\theta_d=1.8$ by the minimization algorithm.  
The numerical results can be seen in Figures~\ref{IPOPT_convergence}, ~\ref{Diffusion_coefficient_3D} and
\ref{fig:test1_phi}. In
Figure~\ref{IPOPT_convergence} the top panel shows the cost
$\mathcal J_h(\theta_k)$ (log scale) and the bottom panel the iterates
$\theta_k$. \texttt{IPOPT} converges in $8$ iterations, and we obtain the
computed value $\theta_c=1.80603$, with $|\theta_c-\theta_d|\approx
6.0\times10^{-3}$ and $\mathcal J_h(\theta_c)\approx 9.0\times10^{-7}$.

Since the data and the computed flux come from different discretizations,
$\mathcal J_h(\theta_c)$ does not vanish up to round-off: its value, as well as
$|\theta_c-\theta_d|$, reflects the discretization error. 
Note that
$\sqrt{\mathcal J_h(\theta_c)}\approx 9.5\times10^{-4}$, that is, the computed
and the observed fluxes differ by only about $0.1\%$, and yet
$|\theta_c-\theta_d|\approx6.0\times10^{-3}$. This reflects the weak
sensitivity of the flux with respect to $\theta$ measured by
\begin{equation}\label{eq.sens}
S(\theta)=\frac{\big\|\Phi_h^{\theta+\varepsilon}-\Phi_h^{\theta-\varepsilon}\big\|}{2\varepsilon\,\|\Phi\|}
\end{equation}
in the norm of \eqref{eq.Jh3D}.  Since $\mathcal J_h'(\theta_c)=0$,
a Taylor expansion gives
$\mathcal J_h(\theta)\approx\mathcal J_h(\theta_c)+S(\theta_c)^2(\theta-\theta_c)^2$
near the minimum. Using the values of $\mathcal J_h$ at two of the \texttt{IPOPT} iterates near $\theta_c$ ($\theta=1.7548$ and $\theta=1.7956$), we obtain
$S(\theta_c)\approx\sqrt{\mathcal J_h(\theta)-\mathcal J_h(\theta_c)}\,/\,|\theta-\theta_c|\approx0.42$,
that is, a change of $0.01$ in $\theta$ only changes the flux by about $0.4\%$.
Figure~\ref{fig:test1_phi} shows that the flux computed on $\mathcal T_h$ with
$\theta_c$ agrees with the observed data $\Phi(t)$. The desired and the
computed diffusion coefficients are shown in
Figure~\ref{Diffusion_coefficient_3D}.

The uniqueness results for the continuous problem do not guarantee that the
discrete functional $\mathcal J_h$ has a unique minimizer, since it is a
least-squares misfit on $N=20$ samples and the data and the computed fluxes
come from different discretizations. We have therefore checked it
numerically: we have evaluated $\mathcal J_h$ at $34$ equispaced values of
$\theta$ in the whole admissible set $[1,1.99]$ (step $0.03$), and at $33$
equispaced values in $[1.77,1.85]$ (step $0.0025$); see
Figure~\ref{fig.costTest1}. A single minimum is observed: the computed values of $\mathcal J_h$ decrease up to a neighborhood of $\theta_c$ and increase afterwards, and the minimizer of
the fine scan, $\theta=1.805$, agrees with $\theta_c$ up to the step of the
scan.
\end{test}

%

\bigskip

\bigskip
\begin{figure}[h!]
\centering
\includegraphics[width=0.6\linewidth]{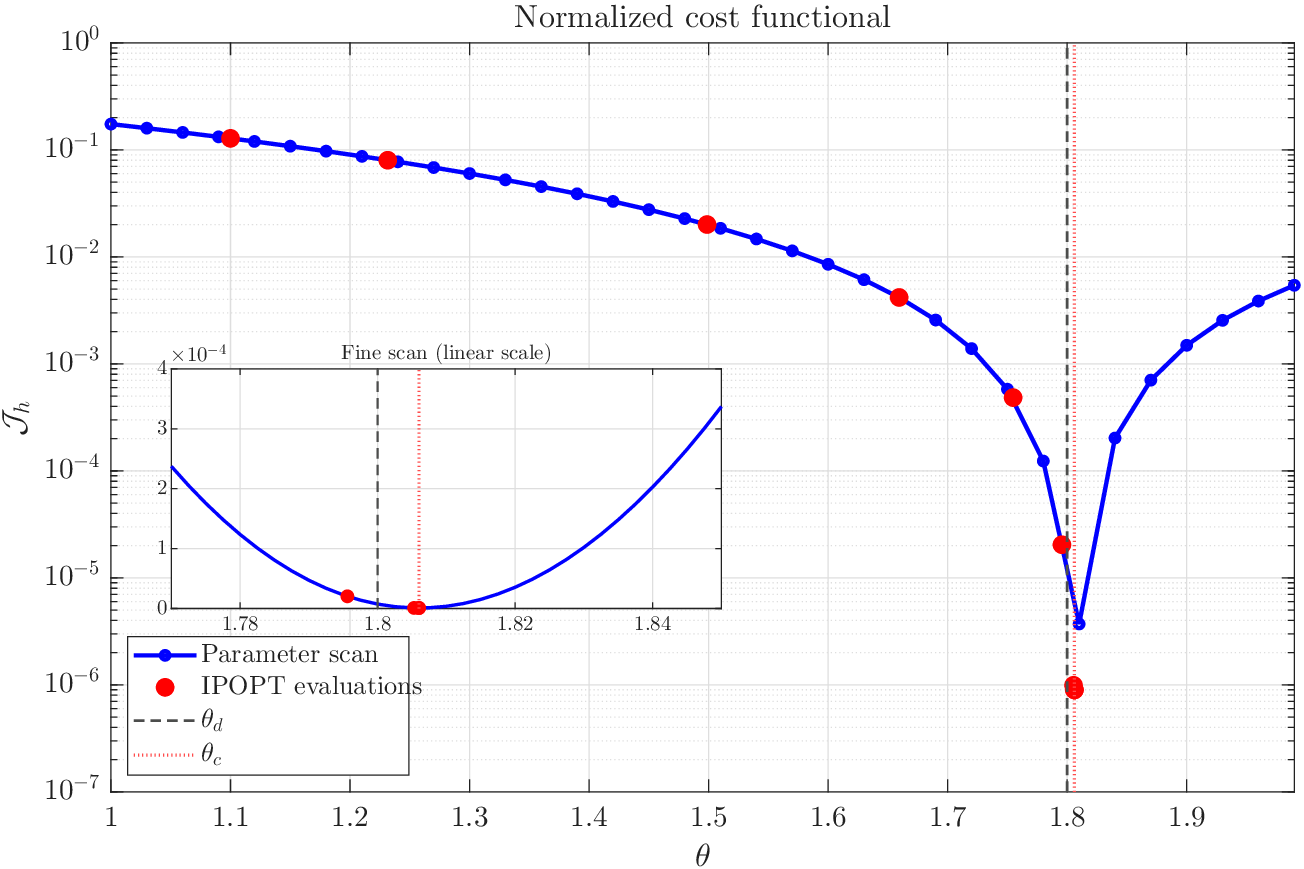}
\caption{{Test~\ref{test1}: Normalized cost $\mathcal{J}_h(\theta)$ on the admissible set $[1,1.99]$ ($34$ values, step $0.03$) and }\texttt{{IPOPT}} {evaluations. Inset: fine scan of $\mathcal J_h$ on $[1.77,1.85]$ (step $0.0025$, linear scale) and }\texttt{IPOPT} evaluations in this interval.}
\label{fig.costTest1}
\end{figure}
\bigskip 

\bigskip 

%

\eject
\subsection{Initial data reconstruction}

Let us consider the Inverse Problem~\ref{IP2}. 
 Therefore, given $\eta$ on $\Gamma_R\times(t_1,t_2)$ and $\theta\in [1,2)$, our goal is to find $u_0$ such that the corresponding solution, $u^{u_0}$, to \eqref{eq.cp} satisfies
\begin{equation*}
\eta(x,t) = \gamma_\nu(a(x)\nabla u^{u_0}) \quad \text{ on }  \Gamma_R \times (t_1,t_2)
\end{equation*}

In order to perform the reconstruction process, as before, we reformulate the inverse problem as the following optimization problem: 

\begin{equation}\label{optpb1x0}
\left\{\begin{array}{l}
\text{Minimize  $\mathcal{I}(u_0) $, }   \\[1mm]
\text{where $u_0\in \mathcal{U}^{u_0}_{ad}$ and $u^{u_0}$ satisfies \eqref{eq.cp},}
\end{array}\right.
\end{equation}

\noindent
where $\mathcal{U}^{u_0}_{ad}= \{u_0 \in D(A): u_0>0\,\,\text{a.e. in}\,\, \Omega \}$ and $\mathcal{I} : u_0\in \mathcal{U}^{u_0}_{ad}\mapsto \mathds{R}$ is defined as follows:

\begin{equation*}
\mathcal{I}(u_0) = \dfrac{1}{2}\displaystyle  \int_{t_1}^{t_2}\!\!\!\int_{\Gamma_R}\Big|\eta(x,t)-  \gamma_\nu(a(x)\nabla u^{u_0})	\Big| ^2 \,dS\, dt
\end{equation*}

\begin{Remark}
The functional $\mathcal I$ involves the $L^2(\Gamma_R)$ norm of the pointwise flux, whereas, for a weak solution, the normal trace $\gamma_\nu(a\nabla u)$ is in general only defined in a dual trace space. This causes no difficulty here, since $t_1>0$ and the degeneracy only occurs on $\Gamma_r$: in a neighborhood $\{R-\rho<|x|<R\}$ of $\Gamma_R$, with $0<\rho<R-r$, the coefficient $a$ is smooth and bounded from below by $(R-r-\rho)^\theta>0$, so that the equation is uniformly parabolic there. Then, by local parabolic regularity up to the boundary $\Gamma_R$ (see, e.g.,~\cite{LSU}), the solution is smooth near $\Gamma_R$ for $t\ge t_1>0$, and $\eta=\gamma_\nu(a\nabla u)\in L^2(\Gamma_R\times(t_1,t_2))$.
\end{Remark}

\begin{figure}[h!]
\centering
\includegraphics[width=0.7\linewidth]{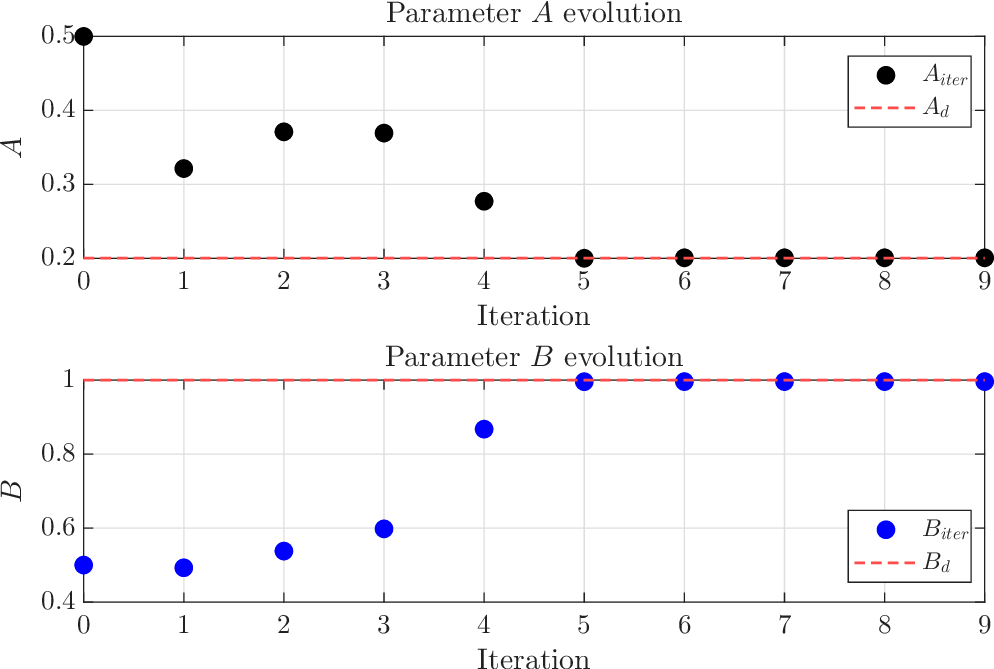}
\caption{Test~\ref{test2}: Iterations in the computation of $A$ and $B$ by the minimization algorithm, $A_i=0.5$, $B_i=0.5$.}
\label{fig.u0Test2}
\end{figure}

\begin{figure}[h!]
\centering
\includegraphics[width=0.7\linewidth]{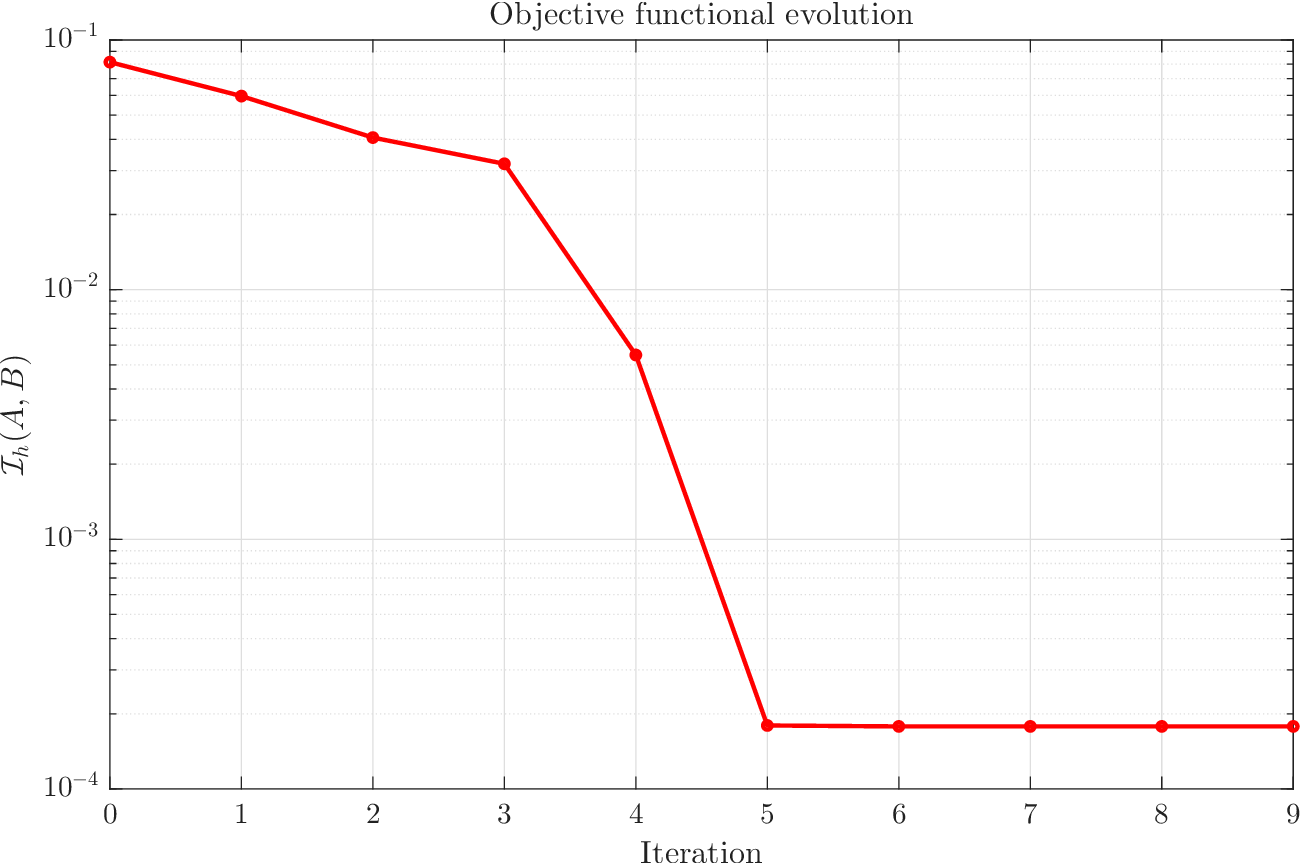}
\caption{Test~\ref{test2}: Evolution of the cost $\mathcal I_h$ (log scale) in the \texttt{IPOPT} algorithm, $A_i=0.5$, $B_i=0.5$.}
\label{fig.fvalTest2}
\end{figure}

\begin{figure}[h!]
\centering
 \includegraphics[width=0.98\linewidth]{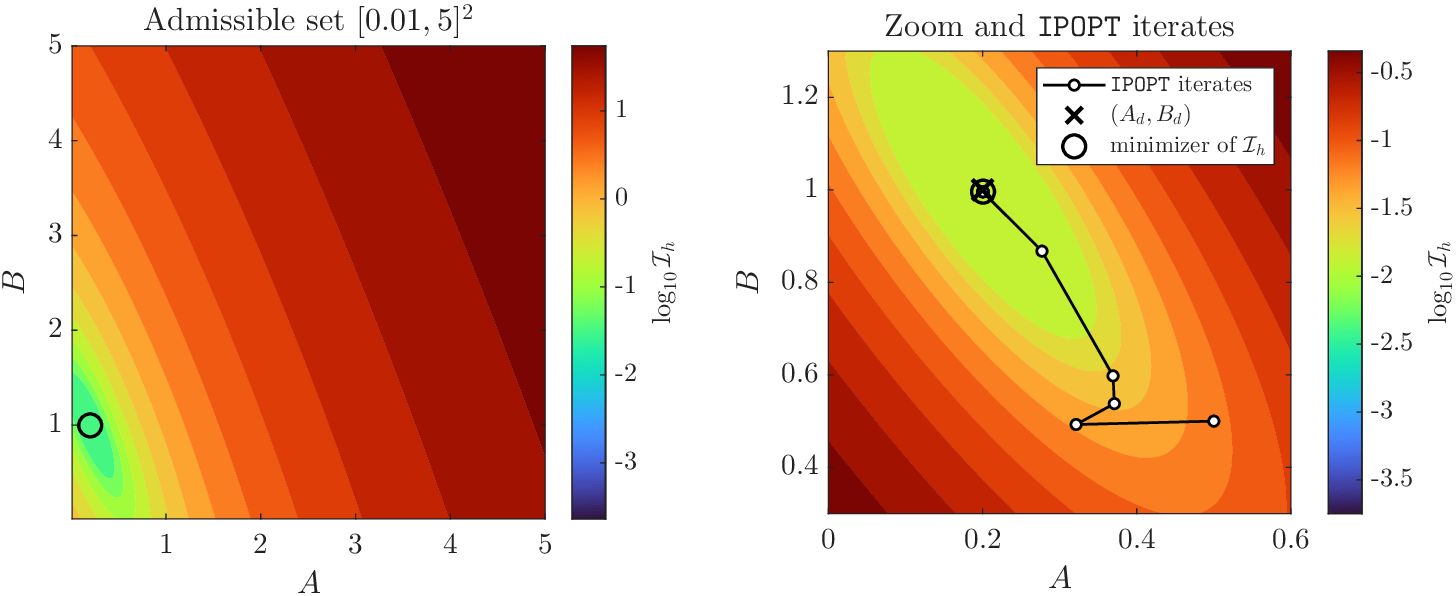}
\caption{{Test~\ref{test2}: Level curves of $\log_{10}\mathcal I_h(A,B)$ on the admissible set $[0.01,5]^2$ (left) and around the minimizer (right), with the }\texttt{{IPOPT}} {iterates starting from $(A_i,B_i)=(0.5,0.5)$. The circle is the unique minimizer of $\mathcal I_h$ and the cross is $(A_d,B_d)$.}}
\label{fig.costTest2}
\end{figure}

\begin{figure}[h!]
\centering
\includegraphics[width=0.7\linewidth]{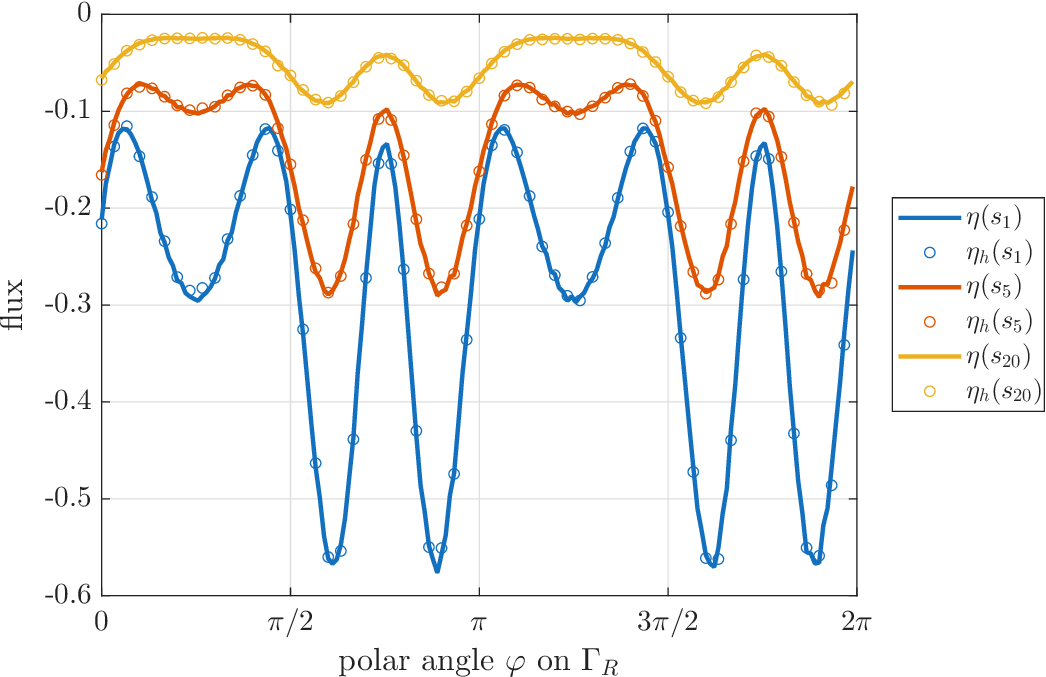}
\caption{Test~\ref{test2}: Observed flux $\eta(\cdot,s_n)$ (computed on $\mathcal T_h^d$, solid lines) and flux $\eta_h(\cdot,s_n)$ computed on $\mathcal T_h$ with $(A_c,B_c)$ (circles) on $\Gamma_R$, as functions of the polar angle, for $s_1=0.05$, $s_5=0.25$ and $s_{20}=1$.}
\label{fig.etaTest2}
\end{figure}

\begin{figure}[h!]
\centering
\includegraphics[width=0.9\linewidth]{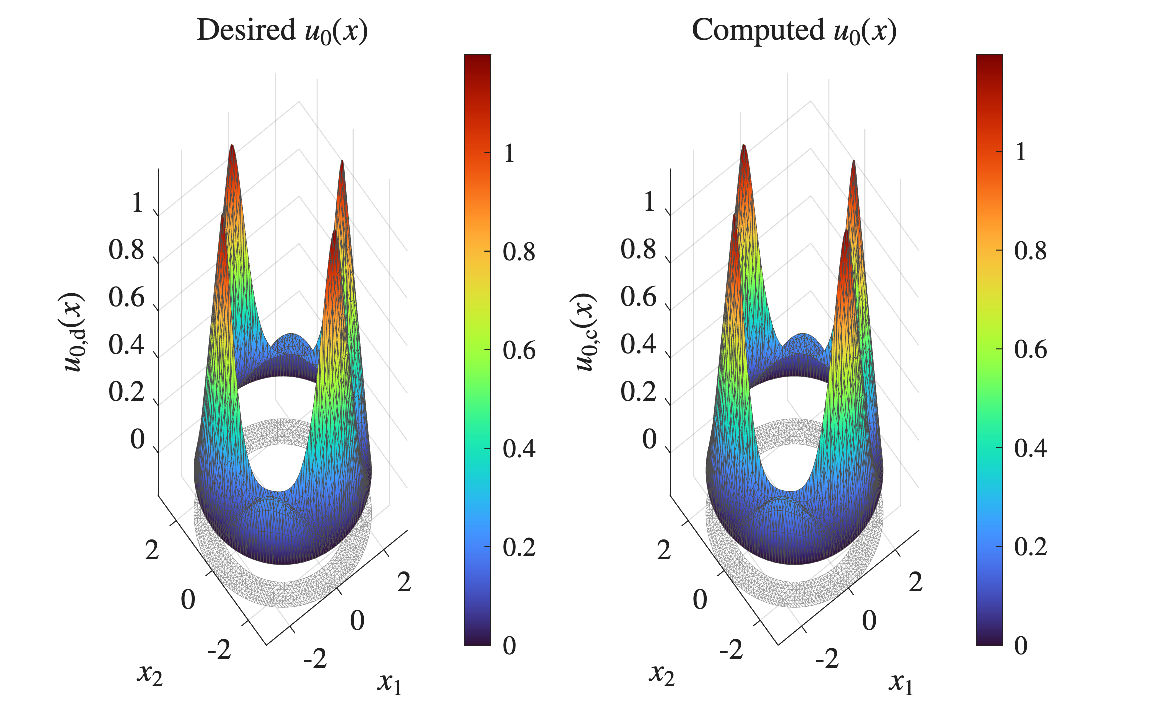}
\caption{Test~\ref{test2}: Desired initial data vs computed initial data.}
\label{fig.compInDataTest2}
\end{figure}

\begin{figure}[h!]
\centering
\includegraphics[width=0.6\linewidth]{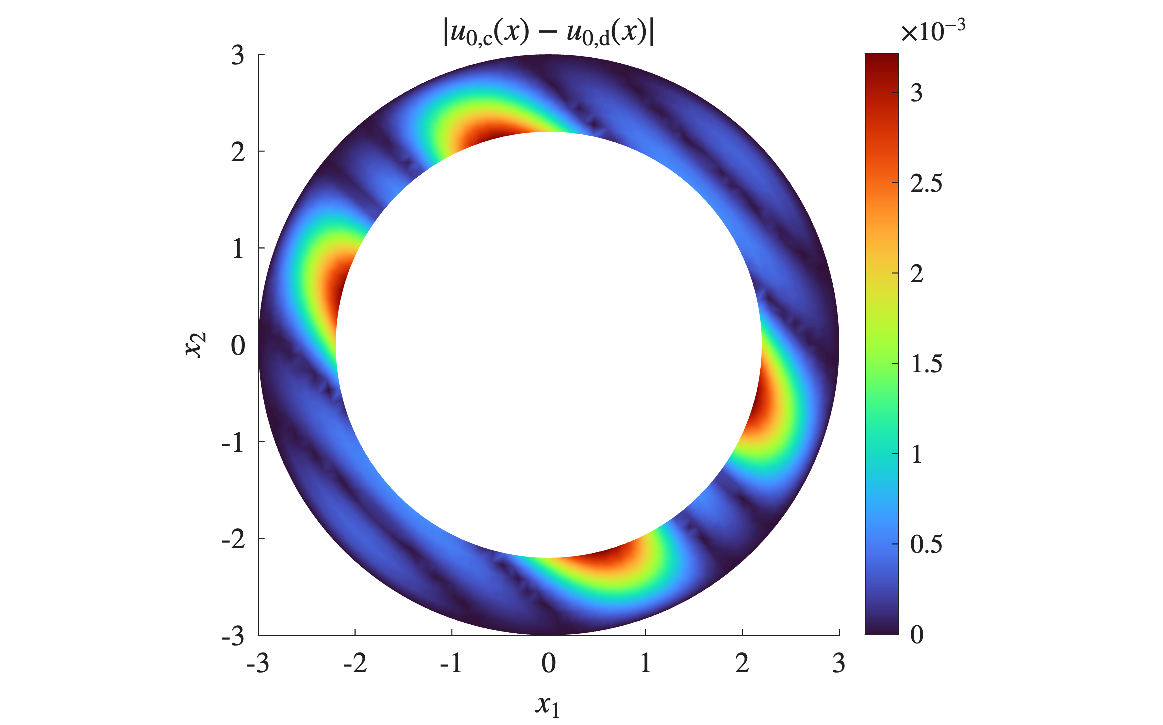}
\caption{Test~\ref{test2}: Pointwise error $|u_{0,c}-u_{0,d}|$ of the computed initial data.}
\label{fig.errTest2}
\end{figure}

\begin{test} \label{test2}
The goal is to reconstruct the initial data $u_0$ for a given degeneracy power $\theta\in[1,2)$.
We will take $r = 2.2$, $R = 3$, $T=1$ and $\theta = 1.8$. We will look for initial data of the form
\[
u_0(x) =\big(A+B\sin^2(x_1+x_2)\big)\frac{R-|x|}{R-r},
\]
where $A$ and $B$ are the unknown positive constants to recover. In practice, we have taken
\[
\mathcal{U}^{u_0}_{ad}:= \mathcal{U}^{A,B}_{ad}= \{(A,B): \delta\le A\le c_1,\ \delta\le B\le c_2 \},
\]
with $\delta=0.01$ and $c_1=c_2=5$.

As in Test~\ref{test1}, in order to avoid the inverse crime, the observed data and the solution of the minimization problem are computed with different discretizations. The minimization problem is solved on the mesh $\mathcal T_h$ with the time step $\tau=dt/4$, and the data are generated on the finer mesh $\mathcal T_h^d$ with the time step $\tau^d=dt/32$ (see Figure~\ref{fig.mesh}). In both cases we use the Gear's scheme \eqref{eq.discrete3D}--\eqref{eq.euler}, and the data are observed at the times $s_n=n\,dt$, $n=1,\dots,20$, which are common to the three time grids of Test~\ref{test1}.

The pointwise flux is also computed variationally. For each node $x_i\in\Gamma_R$ of the mesh, let $\varphi_i\in W_h$ be the corresponding nodal basis function and $m_i=\int_{\Gamma_R}\varphi_i\,dS$. We define $\eta_h(\cdot,t_k)$ as the continuous, piecewise linear function on $\Gamma_R$ with the nodal values
\begin{equation}\label{eq.etah}
\eta_h(x_i,t_k):=\frac{1}{m_i}\Big(\int_\Omega D_\tau u_h^k\,\varphi_i\,dx
+\int_\Omega a(x)\nabla u_h^k\cdot\nabla \varphi_i\,dx\Big),
\end{equation}
that is, the algebraic residual of the discrete equations, evaluated at $u_h^k$, associated with the boundary degree of freedom $x_i$, divided by the corresponding lumped boundary mass $m_i$. Let us remark that this residual does not vanish in general, since the discrete equations \eqref{eq.discrete3D} are imposed only for $v_h\in V_h$ and $\varphi_i\notin V_h$.

Since $\sum_{x_i\in\Gamma_R}\varphi_i=w_h$, we have
\[
\int_{\Gamma_R}\eta_h(\cdot,t_k)\,dS=\sum_{x_i\in\Gamma_R} m_i\,\eta_h(x_i,t_k)=\Phi_h(t_k),
\]
so $\eta_h$ is a lumped nodal reconstruction of the pointwise flux whose integral over $\Gamma_R$ coincides with the integrated flux $\Phi_h$ defined in \eqref{eq.4} and used in Test~\ref{test1}. The nodes of $\Gamma_R$ in $\mathcal T_h$ and $\mathcal T_h^d$ do not coincide; the data $\eta(\cdot,s_n)$ computed on $\mathcal T_h^d$ are therefore transferred to the nodes of $\Gamma_R$ in $\mathcal T_h$ by linear interpolation with respect to the polar angle. The discrete functional is
\begin{equation}\label{eq.Ih}
\mathcal{I}_h(A,B)=\frac{1}{I_{ref}}\,\frac{dt}{2}\sum_{n=1}^{20}\int_{\Gamma_R}\big|\eta(\cdot,s_n)-\eta_h^{A,B}(\cdot,s_n)\big|^2\,dS,
\qquad I_{ref}=\frac{dt}{2}\sum_{n=1}^{20}\int_{\Gamma_R}|\eta(\cdot,s_n)|^2\,dS,
\end{equation}
where $\eta_h^{A,B}$ is computed by \eqref{eq.etah} on $\mathcal T_h$ with the initial data given by $(A,B)$. 

As for $\mathcal J_h$, $\sqrt{\mathcal I_h}$ is the relative error of the
computed flux in $L^2(\Gamma_R)$ over all the observation times; the initial cost is
$\mathcal{I}_h(A_i,B_i)\approx 8.2\times10^{-2}$. The
relative error at each observation time is
\begin{equation}\label{eq.En}
E(s_n)=\frac{\|\eta(\cdot,s_n)-\eta_h^{A,B}(\cdot,s_n)\|_{L^2(\Gamma_R)}}{\|\eta(\cdot,s_n)\|_{L^2(\Gamma_R)}},\qquad n=1,\dots,20.
\end{equation}
Since the solution depends linearly on $u_0$, $\eta_h^{A,B}$ depends linearly on $(A,B)$ and $\mathcal I_h$ is a quadratic function of $(A,B)$. In particular, the centered difference quotients used for its gradient are exact up to round-off errors.

This also implies that $\mathcal I_h$ has a unique minimizer. Indeed,
$\eta_h^{A,B}=A\,\eta_h^{(1)}+B\,\eta_h^{(2)}$, where $\eta_h^{(1)}$ and
$\eta_h^{(2)}$ are the fluxes computed for the initial data $\rho$ and
$\rho\sin^2(x_1+x_2)$, with $\rho(x)=(R-|x|)/(R-r)$. Hence $\mathcal I_h$ is a
quadratic function of $(A,B)$, which is strictly convex as long as
$\eta_h^{(1)}$ and $\eta_h^{(2)}$ are linearly independent. We have checked
this with two forward solves: the Gram matrix of $\eta_h^{(1)}$ and
$\eta_h^{(2)}$ (in the norm of \eqref{eq.Ih}) is positive definite, with
condition number $17.1$. Therefore, the minimizer of $\mathcal I_h$ on
$\mathcal U^{A,B}_{ad}$ is unique; it agrees with the result of
\texttt{IPOPT} up to $10^{-9}$. The level curves of $\mathcal I_h$ are shown
in Figure~\ref{fig.costTest2}.

We choose $A_i=0.5$, $B_i=0.5$ as initial guesses for recovering the desired values $A_d=0.2$ and $B_d=1$ by the minimization algorithm.
The numerical results can be seen in Figures~\ref{fig.u0Test2}--\ref{fig.errTest2}. The round points in Figure~\ref{fig.u0Test2} correspond to the iterates of the optimization algorithm, and the evolution of the cost is represented in Figure~\ref{fig.fvalTest2}. \texttt{IPOPT} converges in $9$ iterations, and we obtain the computed values $A_c=0.20059$ and $B_c=0.99619$, that is, $|A_c-A_d|\approx 5.9\times10^{-4}$, $|B_c-B_d|\approx 3.8\times10^{-3}$, with $\mathcal I_h(A_c,B_c)\approx 1.8\times10^{-4}$. The relative error of the computed initial data in $L^2(\Omega)$ is $2.3\times10^{-3}$, and the pointwise error is below $3.3\times10^{-3}$ (Figure~\ref{fig.errTest2}). The desired and computed initial data can be seen in Figure~\ref{fig.compInDataTest2}.

As in Test~\ref{test1}, $\mathcal I_h(A_c,B_c)$ does not vanish, since the data and the computed flux come from different discretizations.

The relative $L^2(\Gamma_R)$ error of the computed flux is
$\sqrt{\mathcal I_h(A_c,B_c)}\approx1.3\%$ over all the observation times,
and $E(s_n)$ increases from $1.2\%$ at $s_1$ to $1.6\%$ at $s_{20}$
(Figure~\ref{fig.etaTest2}).\footnote{Since $\Gamma_R$ is the circle $|x|=R$, we parametrize it by the polar angle, $x=(R\cos\varphi,R\sin\varphi)$, $\varphi\in[0,2\pi)$, and represent the
fluxes on $\Gamma_R$ as functions of $\varphi$.} This difference is mainly due to the space
discretization of the pointwise flux. Indeed, computing $\eta_h$ on
$\mathcal T_h$ with $(A_d,B_d)$, the difference between the fluxes obtained
with $\tau=dt/4$ and $\tau=dt/32$ (time error) is only $0.18\%$ over all the
observation times ($0.36\%$ at $s_1$), while the difference between the flux
obtained with $\tau=dt/32$ and the data, computed with the same time step on
$\mathcal T_h^d$ (space error), is $1.35\%$.

The pointwise flux is more sensitive to the space discretization than its integral over $\Gamma_R$, which explains why $\mathcal I_h(A_c,B_c)$ is larger than the final cost of Test~\ref{test1}. On the contrary, if the data are generated with the same mesh and the same time step as the minimization problem, we obtain $A_c$ and $B_c$ with an error of order $10^{-9}$ and $\mathcal I_h(A_c,B_c)\approx 10^{-18}$. This inverse-crime experiment is only a consistency check of the discrete problem and of the optimization procedure, and not evidence of the accuracy of the reconstruction for the continuous inverse problem.

\end{test}

\subsection{A three-dimensional case}\label{subsec:3D}

We now consider the Inverse Problem~\ref{IP1} in dimension $d=3$. As indicated above, the two matrices of the Gear's scheme (for $k=1$ and for $k\ge2$) are assembled and factorized only once for each value of $\theta$.

\begin{figure}[h!]
\centering
\includegraphics[width=0.99\linewidth]{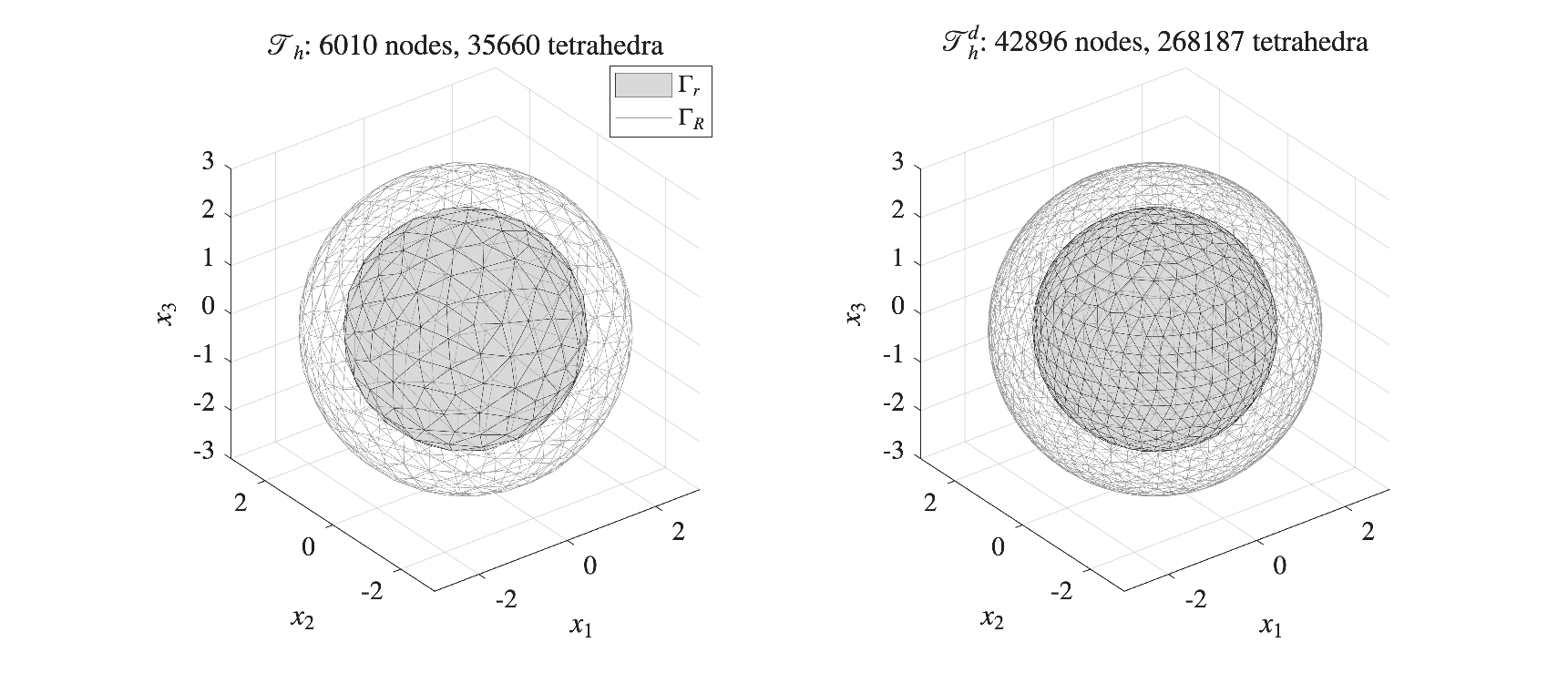}
\caption{Test~\ref{test3}: Boundary of the tetrahedral meshes of the shell $\Omega$: inner sphere $\Gamma_r$ (gray) and outer sphere $\Gamma_R$ (wireframe). Left: minimization mesh $\mathcal T_h$ ($6010$ vertices, $35660$ tetrahedra). Right: data mesh $\mathcal T_h^d$ ($42896$ vertices, $268187$ tetrahedra).}
\label{fig.meshTest3}
\end{figure}

\begin{figure}[h!]
\centering
\includegraphics[width=0.8\linewidth]{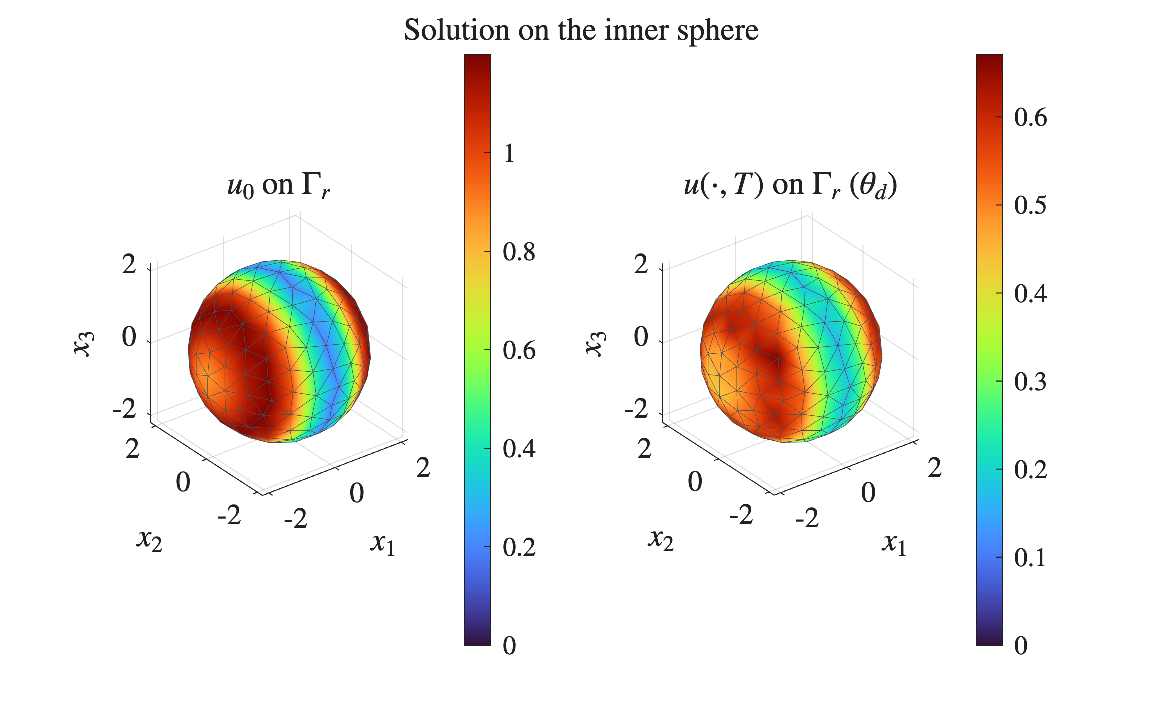}
\caption{Test~\ref{test3}: Initial data $u_0$ (left) and solution $u(\cdot,T)$ for $\theta_d$ (right) on the inner sphere $\Gamma_r$.}
\label{fig.InnerTest3}
\end{figure}

\begin{figure}[h!]
\centering
\includegraphics[width=0.6\linewidth]{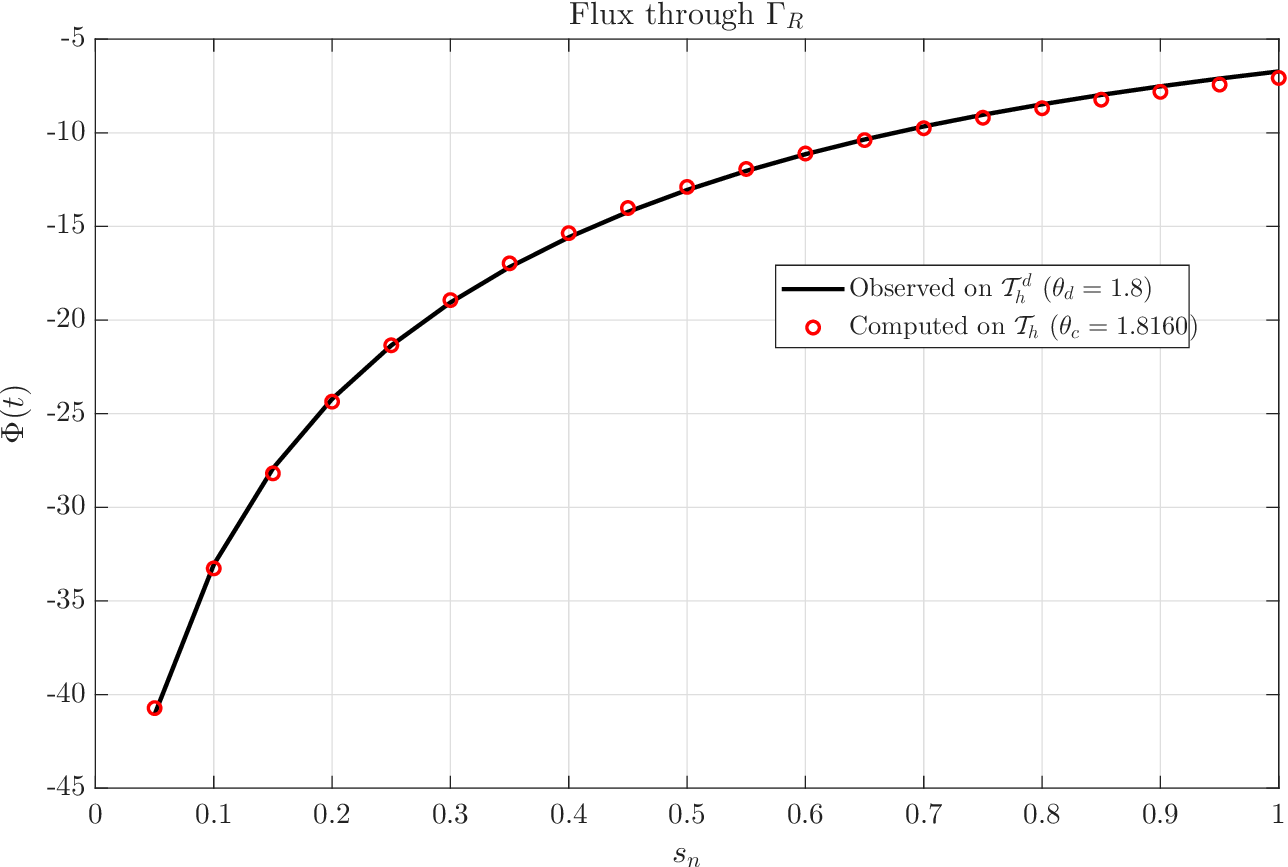}
\caption{Test~\ref{test3}: Observed flux $\Phi(s_n)$ (computed on $\mathcal T_h^d$ with $\theta_d=1.8$) and flux $\Phi_h(s_n)$ computed on $\mathcal T_h$ with $\theta_c$ through $\Gamma_R$.}
\label{fig.fluxTest3}
\end{figure}

\begin{figure}[h!]
\centering
\includegraphics[width=0.65\linewidth]{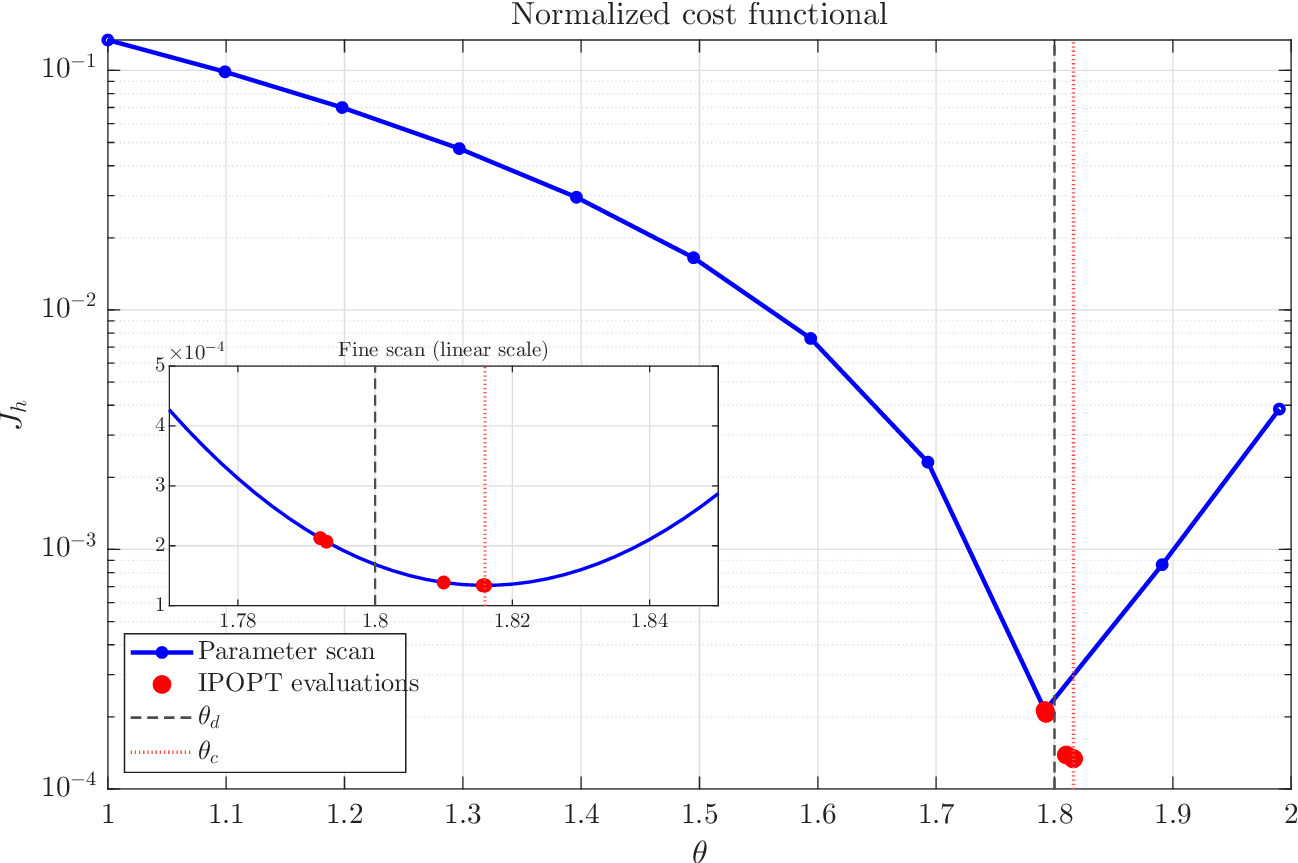}
\caption{Test~\ref{test3}: Normalized cost $\mathcal{J}_h(\theta)$: preliminary scan and \texttt{IPOPT} evaluations. Inset: fine scan of $\mathcal J_h$ on $[1.77,1.85]$ (step $0.0025$, linear scale) and \texttt{IPOPT} evaluations in this interval.}
\label{fig.costTest3}
\end{figure}

\begin{figure}[h!]
\centering
\begin{minipage}[t]{0.5\linewidth}
\centering
\includegraphics[width=0.98\linewidth]{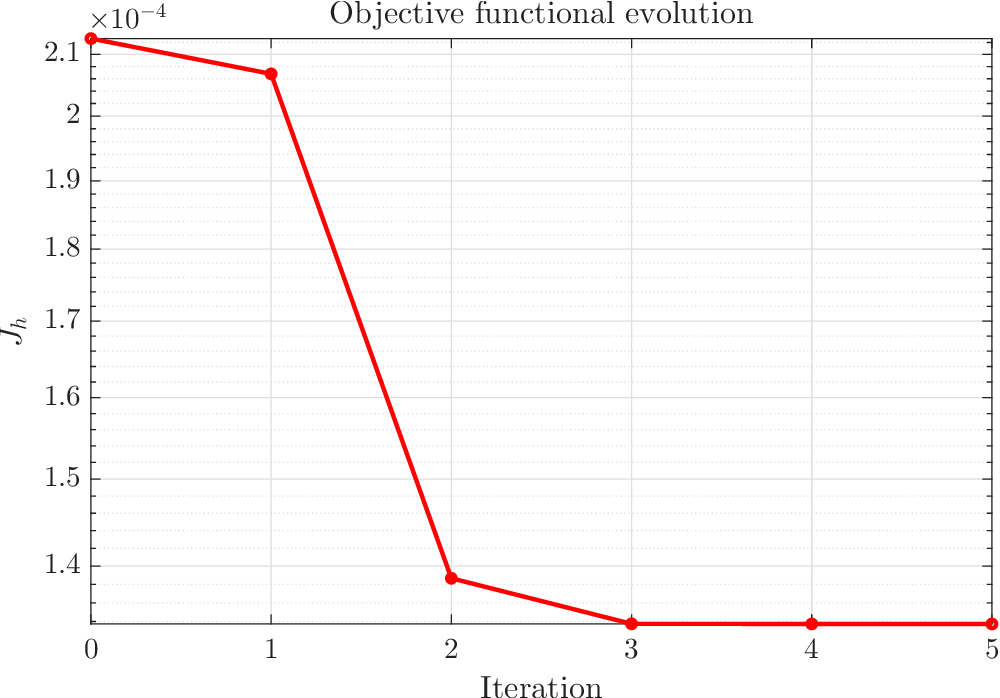}
\end{minipage}
\hfill
\begin{minipage}[t]{0.49\linewidth}
\centering
\includegraphics[width=0.98\linewidth]{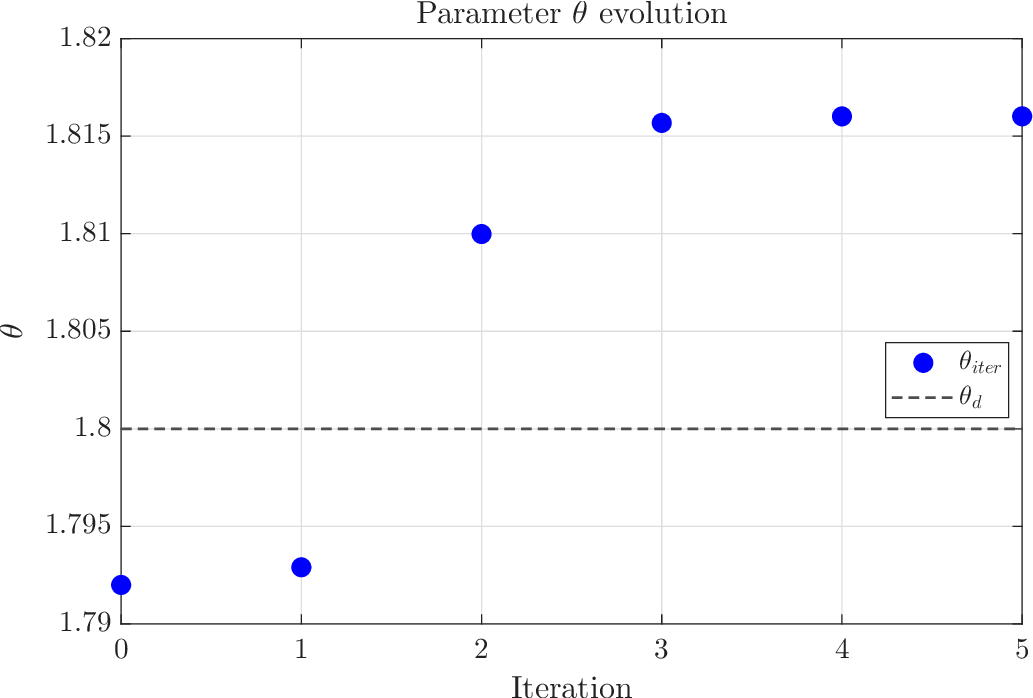}
\end{minipage}
\caption{Test~\ref{test3}: Evolution of the cost in the \texttt{IPOPT} algorithm (left) and iterates $\theta$ of the minimization algorithm (right), $\theta_i=1.792$.}
\label{fig.ipoptTest3}
\end{figure}

\begin{figure}[h!]
\centering
\includegraphics[width=0.65\linewidth]{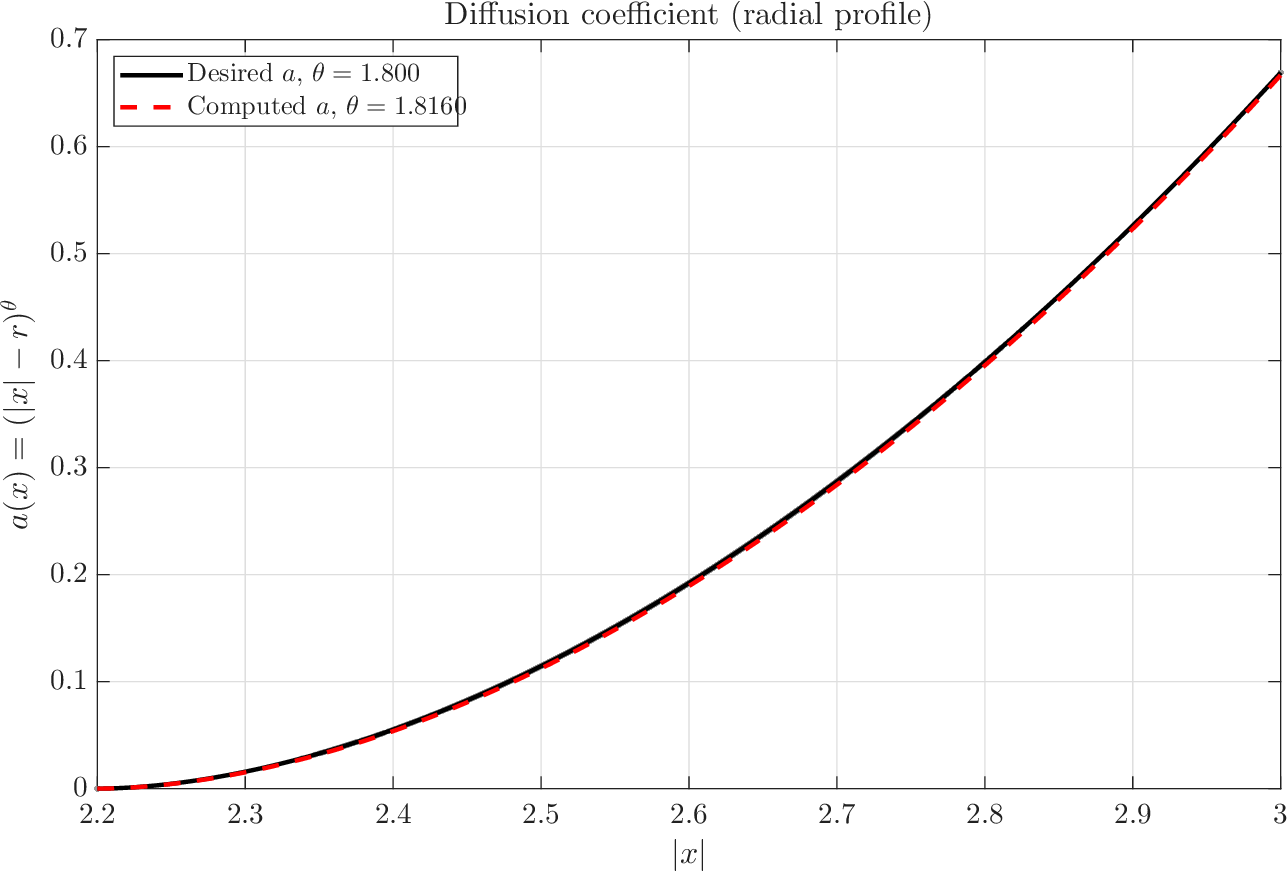}
\caption{Test~\ref{test3}: Radial profile of the desired and computed diffusion coefficients $a(x)=(|x|-r)^\theta$.}
\label{fig.radialTest3}
\end{figure}

\begin{figure}[h!]
\centering
\includegraphics[width=0.9\linewidth]{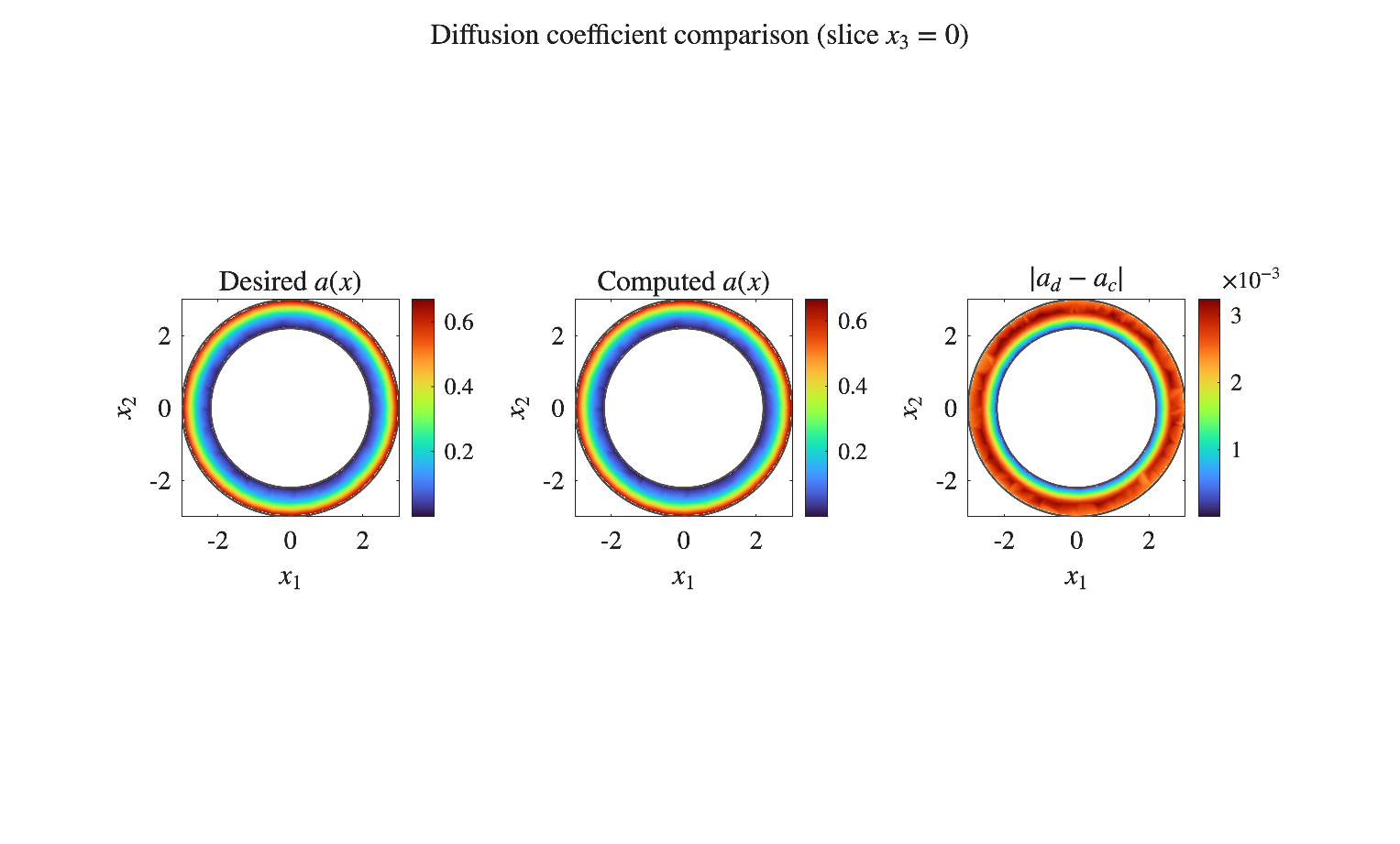}
\caption{Test~\ref{test3}: Desired diffusion (left), computed diffusion (center) and absolute error (right) on the slice $x_3=0$.}
\label{fig.DTest3}
\end{figure}

\begin{figure}[h!]
\centering
\includegraphics[width=0.9\linewidth]{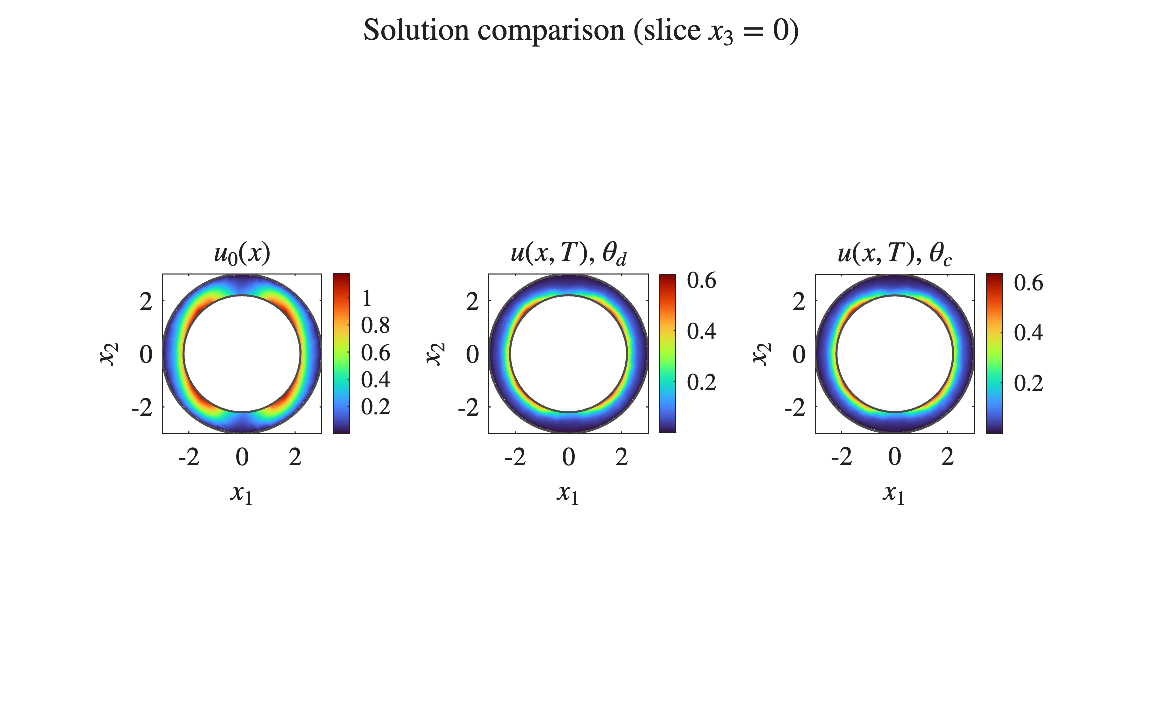}
\caption{Test~\ref{test3}: Initial data $u_0$ (left) and solutions $u(\cdot,T)$ for $\theta_d$ (center) and $\theta_c$ (right) on the slice $x_3=0$.}
\label{fig.solTest3}
\end{figure}

\begin{test} \label{test3}
The goal is to reconstruct the degeneracy power $\theta\in[1,2)$ in the three-dimensional shell. We take $r = 2.2$, $R = 3$, $T=1$ and $dt=T/20$. The initial data is
\[
u_0(x)=\big(0.2+\sin^2(x_1)\big)\,\frac{R-|x|}{R-r},
\]
which is the same profile as in Test~\ref{test1}, compatible with the boundary condition $u=0$ on $\Gamma_R$ (see Figure~\ref{fig.InnerTest3}).

As in Tests~\ref{test1} and~\ref{test2}, in order to avoid the inverse crime, the observed data and the solution of the minimization problem are computed with different meshes and different time steps, and in both cases we use the Gear's scheme \eqref{eq.discrete3D}--\eqref{eq.euler}. The volume meshes are generated with \texttt{tetgen}, with maximum tetrahedron volume $h^3/(6\sqrt{2})$. For the minimization problem, the spheres $\Gamma_r$ and $\Gamma_R$ are meshed from a $24\times 12$ and a $36\times 18$ partition of the spherical coordinates, respectively, and $h=0.2$, which gives about four layers of elements across the shell. The resulting mesh $\mathcal T_h$ has $6010$ vertices and $35660$ tetrahedra, with $386$ boundary triangles on $\Gamma_r$ and $910$ on $\Gamma_R$, and the time step is $\tau=dt/4$. The data are generated on a finer mesh $\mathcal T_h^d$, obtained from a $40\times 20$ and a $60\times 30$ partition of the spheres and $h=0.13$, with $42896$ vertices and $268187$ tetrahedra ($1104$ boundary triangles on $\Gamma_r$ and $2452$ on $\Gamma_R$), and with the time step $\tau^d=dt/32$. The two meshes do not match (see Figure~\ref{fig.meshTest3}). The flux is computed variationally by \eqref{eq.4}, and the data $\Phi(s_n)$ are observed at the times $s_n=n\,dt$, $n=1,\dots,20$, which are time levels of both discretizations, as in Test~\ref{test1}.

The data are generated with the desired value $\theta_d=1.8$ (see Figure~\ref{fig.fluxTest3}). Before running \texttt{IPOPT}, we evaluate $\mathcal{J}_h$ at $11$ equispaced values of $\theta$ in $[1,1.99]$ (step $0.099$). The minimizer of this scan, $\theta_i=1.792$, is taken as the initial guess (see Figure~\ref{fig.costTest3}). This procedure gives an initial value close to the desired one and, therefore, fewer iterations of the optimization algorithm. The admissible set is $\mathcal{U}^{\theta}_{ad}=[1,1.99]$.
%
The evolution of the cost and of the iterates is shown in Figure~\ref{fig.ipoptTest3}. \texttt{IPOPT} stops after $5$ iterations. We obtain the computed value $\theta_c = 1.81601$, that is $|\theta_c-\theta_d|\approx 1.6\times10^{-2}$, and the cost $\mathcal{J}_h(\theta_c)\approx 1.3\times10^{-4}$. The observed and computed fluxes differ by $\sqrt{\mathcal J_h(\theta_c)}\approx1.2\%$ in the norm of \eqref{eq.Jh3D} (Figure~\ref{fig.fluxTest3}), and the pointwise error in the diffusion coefficient is below $3.3\times10^{-3}$ (Figure~\ref{fig.DTest3}). Figures~\ref{fig.radialTest3} and~\ref{fig.DTest3} compare the desired and computed diffusion coefficients, and Figure~\ref{fig.solTest3} shows the solution at the final time for both values of $\theta$.

As in the previous tests, $\mathcal{J}_h(\theta_c)$ does not vanish. The
discrepancy between $\theta_c$ and $\theta_d$ is mainly attributable to the
different spatial discretizations, together with the limited sensitivity of
the flux with respect to $\theta$:
\begin{itemize}
\item The three-dimensional mesh $\mathcal T_h$ is much coarser than in
Test~\ref{test1}, and the polyhedral surface approximating $\Gamma_R$ has an
area $0.68\%$ smaller than the exact one ($0.26\%$ for $\mathcal T_h^d$).
Since the observation is a normal flux, this affects the computed flux: with
$\theta=\theta_d$, it differs from the data by $1.3\%$.
\item The flux is weakly sensitive to $\theta$, which is a property of the
inverse problem and not of the mesh: the sensitivity \eqref{eq.sens} is
$S(\theta_d)\approx0.373$ (to be compared with $S(\theta_c)\approx0.42$ in
Test~\ref{test1}), that is, a change of $0.01$ in $\theta$ only changes the
flux by $0.37\%$. Hence, a forward error of about $1\%$ may produce an error
in $\theta$ of order $10^{-2}$.
\end{itemize}
The optimization error is negligible: a scan of $\mathcal J_h$ at $33$
equispaced values of $\theta$ in $[1.77,1.85]$, independent of
\texttt{IPOPT} (inset of Figure~\ref{fig.costTest3}), gives the minimizer
$\theta=1.815$, in agreement with $\theta_c$. This scan also shows that the
minimum is well defined but broad: a change of $0.01$ in $\theta$ only
increases $\mathcal J_h$ by about $10\%$. As in Test~\ref{test1}, a single
minimum of $\mathcal J_h$ is observed, both in the preliminary scan on
$[1,1.99]$ and in the fine scan. Moreover, since the observations
are scalar, no transfer of the data between the meshes is needed, so this
possible source of error, present in Test~\ref{test2}, does not occur here.

In order to quantify the effect of the mesh, we have repeated the complete
reconstruction on a finer minimization mesh ($32\times16$ and $48\times24$
partitions of the spheres, $h=0.16$), with the same data, time step and
initial guess. The results are compared in Table~\ref{tab:test3mesh}: the
flux mismatch at $\theta_d$ decreases from $1.3\%$ to $0.49\%$, and the error
in $\theta$ from $1.6\times10^{-2}$ to $9.4\times10^{-3}$, while $S(\theta_d)$
does not change. This confirms that the spatial discretization is a major
factor in the discrepancy, whereas the weak sensitivity of the flux does not
depend on the mesh.
Let us remark that, when the data are generated with the same mesh and the same time step as the minimization problem (inverse crime), the value $\theta_d$ is recovered up to an error of order $10^{-10}$; as in Test~\ref{test2}, this is only a consistency check of the discrete problem, and not evidence of the accuracy of the reconstruction for the continuous inverse problem.
\begin{table}[h!]
\centering
\renewcommand{\arraystretch}{1.2}
\begin{tabular}{lcc}
\hline
 & $\mathcal T_h$ & refined mesh \\
\hline\hline
partition of $\Gamma_r$ / $\Gamma_R$, $h$ & $24\times12$ / $36\times18$, $0.2$ & $32\times16$ / $48\times24$, $0.16$ \\
vertices / tetrahedra & $6010$ / $35660$ & $18885$ / $116432$ \\
area defect of $\Gamma_R$ & $0.68\%$ & $0.40\%$ \\
flux mismatch at $\theta_d$ & $1.30\%$ & $0.49\%$ \\
$S(\theta_d)$ & $0.373$ & $0.373$ \\
$\theta_c$ & $1.81601$ & $1.80940$ \\
$|\theta_c-\theta_d|$ & $1.6\times10^{-2}$ & $9.4\times10^{-3}$ \\
flux mismatch at $\theta_c$ & $1.16\%$ & $0.34\%$ \\
\hline
\end{tabular}
\caption{Test~\ref{test3}: Reconstruction on the minimization mesh $\mathcal T_h$
and on a refined mesh, with the same data (computed on $\mathcal T_h^d$ with
$\tau^d=dt/32$). The flux mismatch is the relative error in the norm of
\eqref{eq.Jh3D}, that is, $\sqrt{\mathcal J_h}$.}
\label{tab:test3mesh}
\end{table}
\end{test}

\subsection{Simultaneous reconstruction of the degeneracy power and the initial data}\label{subsec:joint}

In Tests~\ref{test1}--\ref{test3} one of the two unknowns, $\theta$ or $u_0$, is assumed to be known. Theorem~\ref{thm:uniq-theta-total-flux} also covers the joint setting (see Remark \ref{joint_rec}): if the pointwise flux on $\Gamma_R\times(t_1,t_2)$ is known, then the integrated flux determines $\theta$, even if the initial datum is unknown, and then the pointwise flux determines $u_0$. In this subsection we consider this setting: given $\eta$ on $\Gamma_R\times(t_1,t_2)$, we look for $(\theta,u_0)$ such that the corresponding solution $u^{\theta,u_0}$ to \eqref{eq.cp} satisfies
\begin{equation*}
\eta(x,t) = \gamma_\nu(a_\theta(x)\nabla u^{\theta,u_0}) \quad \text{ on }  \Gamma_R \times (t_1,t_2).
\end{equation*}

\begin{figure}[h!]
\centering
\includegraphics[width=0.98\linewidth]{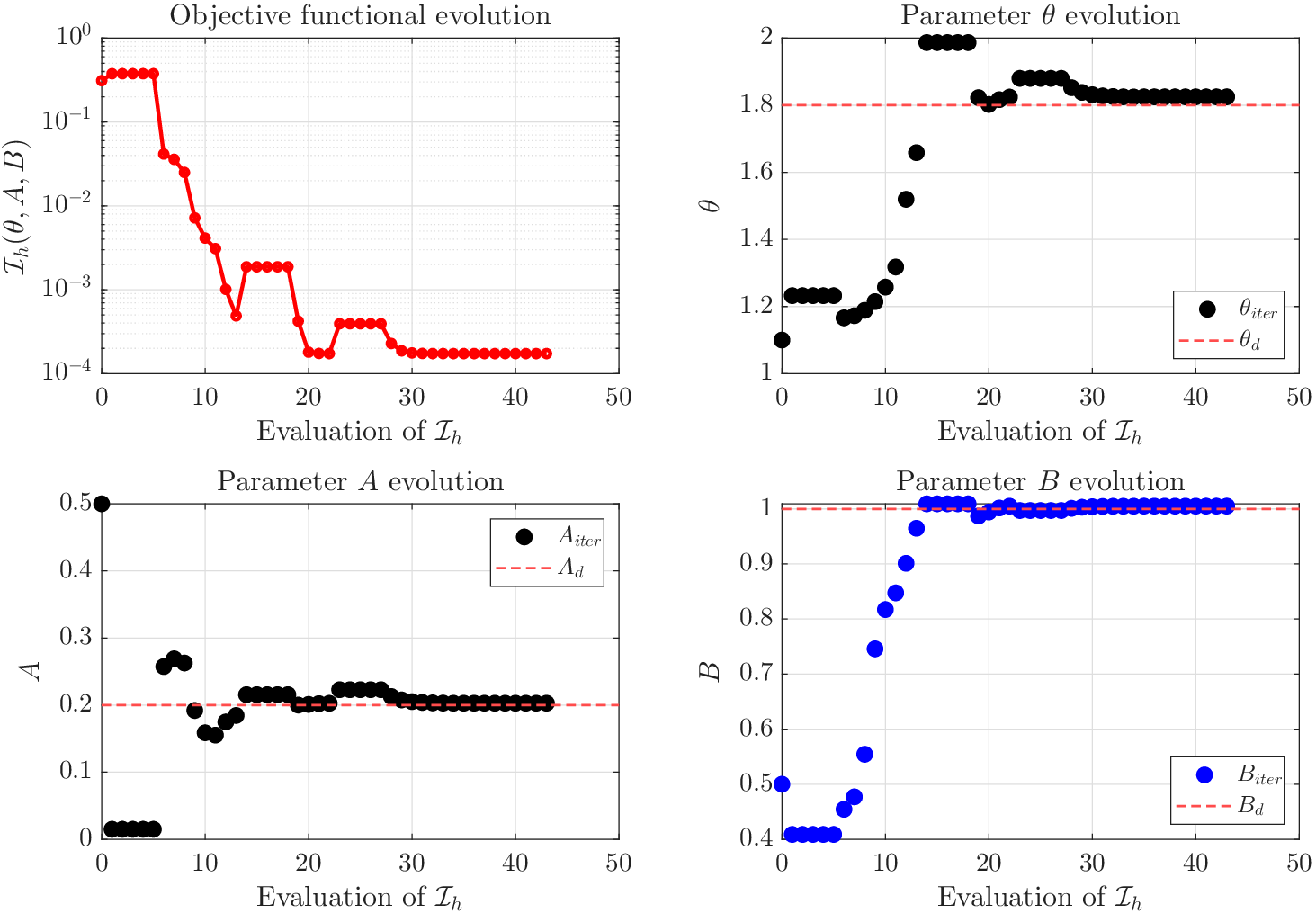}
\caption{Test~\ref{test4}: Values of the cost $\mathcal I_h$ (log scale) and of $\theta$, $A$ and $B$ at the $44$ evaluations of $\mathcal I_h$ performed by \texttt{IPOPT} ($16$ iterations, including the line-search trials and excluding the finite-difference evaluations), $(\theta_i,A_i,B_i)=(1.1,0.5,0.5)$. The dashed lines are the desired values.}
\label{fig.ipoptTest4}
\end{figure}

\begin{figure}[h!]
\centering
\includegraphics[width=0.65\linewidth]{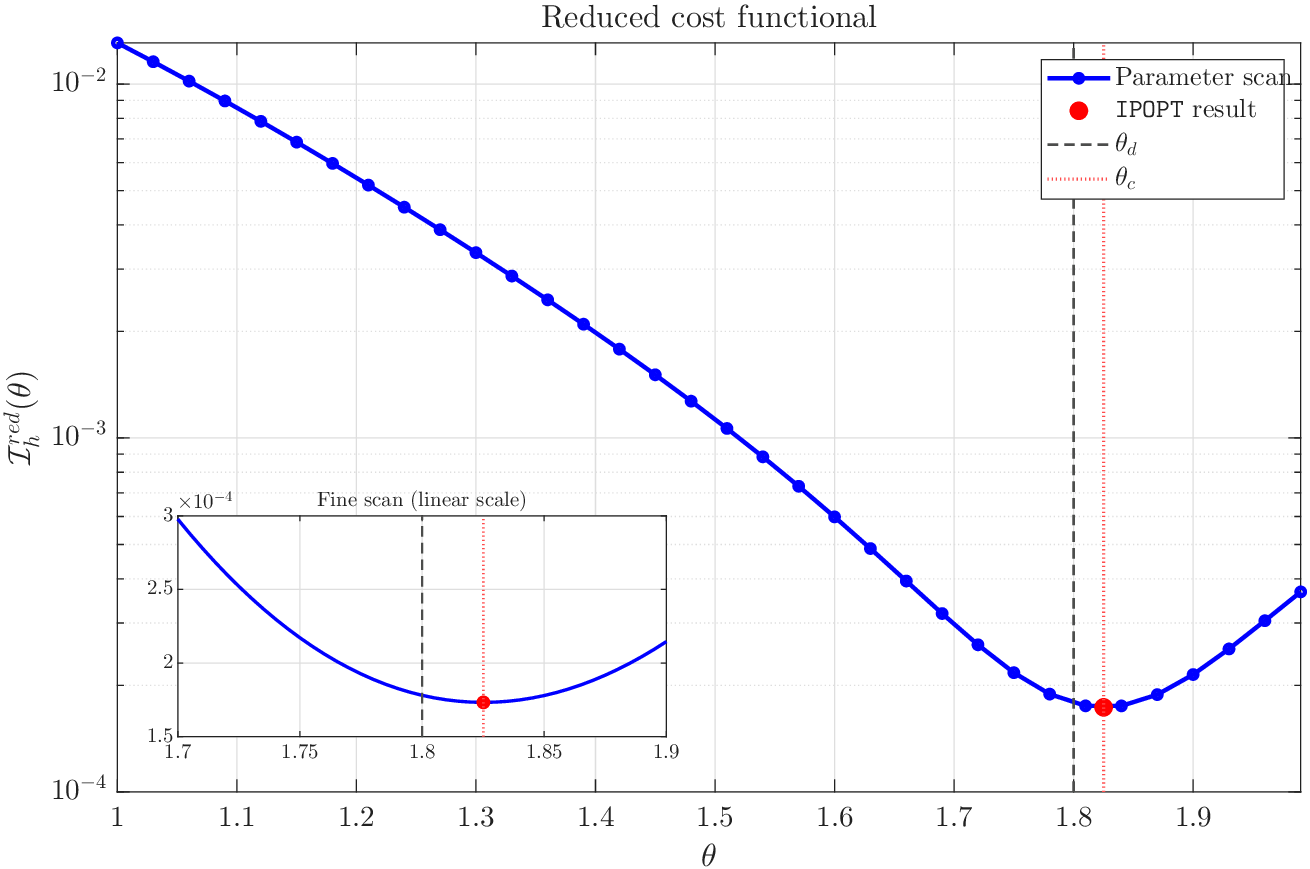}
\caption{Test~\ref{test4}: Reduced functional $\mathcal I_h^{red}(\theta)=\min_{A,B}\mathcal I_h(\theta,A,B)$ on the admissible set $[1,1.99]$ ($34$ values, step $0.03$, log scale) and value at the computed $\theta_c$ given by \texttt{IPOPT}. Inset: fine scan of $\mathcal I_h^{red}$ on $[1.70,1.90]$ (step $0.005$, linear scale).}
\label{fig.redTest4}
\end{figure}

\begin{test} \label{test4}
The goal is to reconstruct simultaneously the degeneracy power $\theta$ and the initial data $u_0$. We take the same setting as in Test~\ref{test2}: $r = 2.2$, $R = 3$, $T=1$, and initial data in the two-parameter family
\[
u_0(x) =\big(A+B\sin^2(x_1+x_2)\big)\frac{R-|x|}{R-r},
\]
so that the unknowns are $(\theta,A,B)$, with the admissible set
\[
\mathcal U^{\theta,A,B}_{ad}=[1,1.99]\times[0.01,5]\times[0.01,5].
\]
Since $A,B>0$, $u_0$ is positive in $\Omega$, so that the hypothesis \eqref{hyp-uniq} of Theorem~\ref{thm:uniq-theta-total-flux} holds. The data are those of Test~\ref{test2}, that is, the pointwise flux computed on $\mathcal T_h^d$ with $\tau^d=dt/32$ for $\theta_d=1.8$, $A_d=0.2$ and $B_d=1$, observed at $s_n=n\,dt$, $n=1,\dots,20$, and transferred to the nodes of $\Gamma_R$ in $\mathcal T_h$. The minimization problem is solved on $\mathcal T_h$ with $\tau=dt/4$, the flux is computed by \eqref{eq.etah}, and we minimize the functional \eqref{eq.Ih}, now depending on the three unknowns,
\[
\mathcal I_h(\theta,A,B)=\frac{1}{I_{ref}}\,\frac{dt}{2}\sum_{n=1}^{20}\int_{\Gamma_R}\big|\eta(\cdot,s_n)-\eta_h^{\theta,A,B}(\cdot,s_n)\big|^2\,dS,
\]
with \texttt{IPOPT}, with the same settings as in the previous tests. The gradient is approximated by centered difference quotients in each variable, with $\varepsilon=10^{-4}$.

\emph{Reduced functional.} The functional $\mathcal I_h$ is quadratic in $(A,B)$ for each fixed $\theta$, but it is not convex with respect to $\theta$. In order to check that its minimizer is unique, we use the linearity with respect to $(A,B)$ as in Test~\ref{test2}: for each $\theta$, two forward solves give the fluxes $\eta_h^{(1)}$ and $\eta_h^{(2)}$ associated with the initial data $\rho$ and $\rho\sin^2(x_1+x_2)$, and the solution $(A^*(\theta),B^*(\theta))$ of the $2\times2$ Gram system gives the reduced functional
\[
\mathcal I_h^{red}(\theta)=\min_{A,B}\mathcal I_h(\theta,A,B)=\mathcal I_h\big(\theta,A^*(\theta),B^*(\theta)\big).
\]
We have computed $\mathcal I_h^{red}$ at $34$ equispaced values of $\theta$ in $[1,1.99]$ (step $0.03$) and at $41$ equispaced values in $[1.70,1.90]$ (step $0.005$); see Figure~\ref{fig.redTest4}. For all these values, $(A^*(\theta),B^*(\theta))$ lies inside the admissible set. A single minimum is observed: $\mathcal I_h^{red}$ decreases on $[1,1.825]$ and increases on $[1.825,1.99]$, the minimizer of the fine scan being $\theta=1.825$. Hence the minimizer of $\mathcal I_h$ on $\mathcal U^{\theta,A,B}_{ad}$ is unique, up to the step of the scan.

\emph{Results.} We choose $(\theta_i,A_i,B_i)=(1.1,0.5,0.5)$ as initial guess. \texttt{IPOPT} terminates with the stopping criterion described above (``Optimal Solution Found'') after $16$ iterations, with final optimality error $3.8\times10^{-9}$. We obtain
\[
\theta_c=1.82510,\qquad A_c=0.20284,\qquad B_c=1.00503,
\]
that is, $|\theta_c-\theta_d|\approx2.5\times10^{-2}$, $|A_c-A_d|\approx2.8\times10^{-3}$ and $|B_c-B_d|\approx5.0\times10^{-3}$, with $\mathcal I_h(\theta_c,A_c,B_c)\approx1.73\times10^{-4}$. The relative error of the computed initial data in $L^2(\Omega)$ is $7.5\times10^{-3}$, and the pointwise error is below $7.9\times10^{-3}$. The values of the cost and of the unknowns at the evaluations of $\mathcal I_h$ performed by \texttt{IPOPT} are shown in Figure~\ref{fig.ipoptTest4}.

As in the previous tests, $\mathcal I_h(\theta_c,A_c,B_c)$ does not vanish, since the data and the computed flux come from different discretizations. The reduced functional is very flat near its minimum (it changes by less than $3\%$ on $[1.80,1.85]$), which reflects the weak sensitivity of the flux with respect to $\theta$, so that the discretization error of the pointwise flux produces an error in $\theta$ of order $10^{-2}$. Since the optimal values $A^*(\theta)$ and $B^*(\theta)$ increase with $\theta$, this error also accounts for most of the errors in $A$ and $B$. Nevertheless, the initial data are recovered with a relative error below $1\%$.

\medskip
\end{test}
\medskip

\appendix
\section{Proof of Proposition \ref{prop-Hilbert}}
        The proof is analogous to that in the two-dimensional case in \cite{PMC-Roc-Van-08}, but with a simplified geometric structure.
        Specifically, we need to prove that $H^1_a(\Omega)$ is complete for the norm defined in \eqref{H1a-norm}. 
        First of all, we define the weighted space 
        \begin{equation*}
            L^2_a(\Omega):=\{w\in L^1_{loc}(\Omega)^d\mid\int_\Omega a(x)|w|^2\; dx <\infty \}.
        \end{equation*}
        Taking a Cauchy sequence $(v_n)_n$ in $H^1_a(\Omega)$, then there exist $v\in L^2(\Omega)$ and $g=(g_1,\ldots,g_d)\in L^2(\Omega)^d$ such that 
        \begin{equation*}
            v_n \to v \quad \text{in } L^2(\Omega), \qquad \sigma\nabla v_n \to g \quad \text{in } L^2(\Omega)^d.
        \end{equation*}
        where $\sigma=a^{1/2}$. Then, it is possible to show that $\nabla v=\sigma^{-1}g$ following the proof of Proposition 3.1 in \cite{PMC-Roc-Van-08}.
        As regards the space $H^2_a(\Omega)$, we can refer to the proof of completeness in Lemma 3.1 in \cite{PMC-Roc-Van-08}, taking into account the norm defined in \eqref{H2a-norm}.

        Now, we prove that $C^\infty(\bar{\Omega})$ is dense in $H^1_a(\Omega)$.
        Observe that it is sufficient to prove the density of $H^1(\Omega)$ in $H^1_a(\Omega)$, the injection of $H^1(\Omega)$ into $H^1_a(\Omega)$ being continuous.

     Let $v\in H^1_a(\Omega)$ be given and define the family $(v_\delta)_\delta$,
      with $\delta\in(0,\delta_0/2)$, in the following way:
     \[
     v_\delta(x):=
     \begin{cases}
      v(x), & x\in\Omega^\delta,\\[1mm]
      v\!\left(\rho_\delta x\right),
      & x\in\Omega_\delta,
      \end{cases}
      \]
    where $\rho_\delta:x\longmapsto\rho_\delta x:=p_{\Gamma_{r+2\delta}}x+\nu(p_{\Gamma_r} x)(|x|-r)$ is a radial reflection w.r.t. $\Gamma_{r+\delta}$, $p_{\Gamma_{r+2\delta}}x$ and $p_{\Gamma_{r}}x$ are the projection of $x$ onto $\Gamma_{r+2\delta}$ and $\Gamma_{r}$, respectively,  and $\nu(p_{\Gamma_r} x)=-\dfrac{x}{|x|}$ is the outward unit normal to $\Omega$ for the boundary $\Gamma_r$.
   We want to show that
    \begin{itemize}
    \item[(i)] $v_\delta\in H^1(\Omega)$ for all $\delta\in(0,\delta_0/2)$;
    \item[(ii)] $v_\delta\to v$ in $H^1_a(\Omega)$ as $\delta\to0$.
    \end{itemize}
For this purpose, we can follow the proof of Proposition 3.1 in \cite{PMC-Roc-Van-08}.

\noindent
\textit{Proof of (i)}:
First, observe that the reflection map, explicitly given by
\[
\rho_\delta(x)=\frac{2(r+\delta)-|x|}{|x|}x,
\qquad x\in\Omega_\delta,
\]
is a $C^\infty$-diffeomorphism between $\Omega_\delta$ and $\Omega^\delta\setminus\Omega^{2\delta}$.
Now, observe that $a(x)>\delta^\theta$ on the set $\Omega^\delta\setminus\Omega^{2\delta}=\{x\in\Omega: r+\delta<|x|<r+2\delta\}$.
Hence, from the assumption $v\in H^1_a(\Omega)$, we infer
\begin{equation*}
    \int_{\Omega^\delta\setminus\Omega^{2\delta}}|\nabla v|^2\, dx\leq \delta^{-\theta}\int_{\Omega^\delta\setminus\Omega^{2\delta}} a(x)|\nabla v|^2\, dx<\infty,
\end{equation*}
obtaining $v\in H^1(\rho_\delta(\Omega_\delta))$ and $v\circ\rho_\delta\in H^1(\Omega_\delta)$.
Moreover,
\begin{equation}\label{grad-v-delta}
\nabla(v\circ\rho_\delta)(x)
=D\rho_\delta(x)\nabla v(\rho_\delta (x)),
\quad \text{a.e. in }\Omega_\delta.
\end{equation}

As a consequence, for all $\varphi\in\mathcal{C}^\infty_0(\Omega)$ one has
$$
\begin{aligned}
\int_\Omega v_\delta\nabla\varphi\,dx
&=\int_{\Omega^\delta}v\nabla\varphi\,dx
+\int_{\Omega_\delta}v\circ\rho_\delta\nabla\varphi\,dx\\
&=-\int_{\Omega^\delta}\nabla v\,\varphi\,dx
-\int_{\Omega_\delta}\nabla(v\circ\rho_\delta)\,\varphi\,dx\\
&\quad
+\int_{\Gamma_{r+\delta}}\gamma^\delta v\,\varphi\nu\,dS
-\int_{\Gamma_{r+\delta}}\gamma^\delta(v\circ\rho_\delta)\,
\varphi\nu\,dS\\
&=-\int_\Omega\nabla v_\delta\,\varphi\,dx,
\end{aligned}
$$
where 
$$
\nabla v_\delta=
\begin{cases}
\nabla v & \text{in }\Omega^\delta,\\
\nabla(v\circ\rho_\delta) & \text{in }\Omega_\delta
\end{cases}
$$
and we have used the definition of $\gamma^\delta$ in \eqref{gamma-delta}, $\gamma^\delta v=\gamma^\delta (v\circ \rho_\delta)$ and the fact that the outward unit normals to $\Omega^\delta$ and $\Omega_\delta$ on $\Gamma_{r+\delta}$ are opposite.

\medskip
\noindent
\textit{Proof of (ii)}:
One has
$$
\|v_\delta-v\|^2_{H^1_a(\Omega)}
=\|v_\delta-v\|^2_{H^1_a(\Omega_\delta)}
\le
2\|v\|^2_{H^1_a(\Omega_\delta)}
+2\|v_\delta\|^2_{H^1_a(\Omega_\delta)},
$$
where $\|v\|^2_{H^1_a(\Omega_\delta)}\to0$ as $\delta\to0$, by absolute continuity of the integral.
Hence, we have to estimate the term
$\|v_\delta\|^2_{H^1_a(\Omega_\delta)}$.

Exploiting the explicit expression of the radial reflection $\rho_\delta(x)=\beta(|x|)x$, with $\beta(|x|)=\dfrac{2(r+\delta)-|x|}{|x|}$, we get
\begin{equation*}
    D\rho_\delta(x)=\beta(|x|)I+\beta^\prime(|x|)\dfrac{x}{|x|}\otimes x,
\end{equation*}
where $\beta^\prime(|x|)=-\dfrac{2(r+\delta)}{|x|^2}$.
Introducing the polar coordinates $x=\rho\omega$ with $\rho=|x|$ and $\omega=\dfrac{x}{|x|}\in \mathbb{S}^{d-1}$, we can write $\rho_\delta(x)=(2(r+\delta)-\rho)\omega:=s\omega$ and we obtain
\begin{equation*}
 D\rho_\delta(x)=\beta(\rho)I+\beta'(\rho)\rho \,\omega\otimes\omega.
\end{equation*}
Therefore,
\begin{equation}\label{decomposition}
D\rho_\delta(x)\,\omega=-\omega,
\qquad
D\rho_\delta(x)\,z=\beta(\rho)z
\quad\forall z\perp \omega
\end{equation}

By using \eqref{grad-v-delta}, the decomposition of the gradient in polar coordinates and \eqref{decomposition}, one has that
\begin{equation*}
\begin{aligned}
&\|v_\delta\|^2_{H^1_a(\Omega_\delta)}=\int_{\Omega_\delta}
\bigl(|v_\delta(x)|^2+a(x)|\nabla v_\delta(x)|^2\bigr)\,dx= \int_{\Omega_\delta}
\bigl(|v_\delta(x)|^2+a(x)|D\rho_\delta(x)\nabla v(\rho_\delta(x))|^2\bigr)\,dx\\
&=
\int_{r}^{r+\delta}\int_{S^{d-1}}
\Biggl(
|v_\delta(\rho,\omega)|^2
+a(\rho)\left(|\omega\cdot\nabla v(s(\rho),\omega)|^2
+\dfrac{\beta(\rho)^2}{s^2}|\nabla_{S^{d-1}} v(s(\rho),\omega)|^2\right)
\Biggr)\rho^{d-1}\,d\omega\,d\rho\\
&=
\int_{r}^{r+\delta}\int_{S^{d-1}}
\Biggl(
|v_\delta(\rho,\omega)|^2
+a(\rho)\left(|\partial_\rho v(s(\rho),\omega)|^2
+\dfrac{1}{\rho^2}|\nabla_{S^{d-1}} v(s(\rho),\omega)|^2\right)
\Biggr)\rho^{d-1}\,d\omega\,d\rho
\end{aligned}
\end{equation*}
Exploiting the change of variables $s=2(r+\delta)-\rho$ and $d\rho=-ds$, we get
\begin{equation*}
\begin{aligned}
&\|v_\delta\|^2_{H^1_a(\Omega_\delta)}=\int_{r+\delta}^{r+2\delta}\int_{S^{d-1}} \Biggl(
|v(s,\omega)|^2
+a(\rho(s))\left(|\partial_s v(s,\omega)|^2
+\dfrac{1}{\rho(s)^2}|\nabla_{S^{d-1}} v(s,\omega)|^2\right)
\Biggr)\rho(s)^{d-1}\,d\omega\,ds \\
\end{aligned}
\end{equation*}

Since $a(\rho(s))\le a(s)$, $s\in(r+\delta,r+2\delta)$ and $\dfrac{1}{\rho^2(s)}\leq \dfrac{C}{s^2}$ for some positive constant $C$, we infer
$$
\|v_\delta\|^2_{H^1_a(\Omega_\delta)}
\le
C
\int_{r+\delta}^{r+2\delta}\int_{S^{d-1}} \Biggl(
|v(s,\omega)|^2
+a(s)\left(|\partial_s v(s,\omega)|^2
+\dfrac{1}{s^2}|\nabla_{S^{d-1}} v(s,\omega)|^2\right)
\Biggr)s^{d-1}\,d\omega\,ds.
$$
Passing to the limit as $\delta\to0$, the
conclusion follows.

\bigskip
\noindent
\textbf{Use of AI tools declaration:}
AI tools were used for language editing and for correcting typos, and, in the numerical section, to assist in writing some auxiliary scripts and in running additional checks. The authors have verified all the material and take full responsibility for it.

\bigskip 

\noindent
\textbf{Acknowledgments:}
P.~C. and V.~D. were partially supported by the MUR Excellence Department Project awarded to the Department of Mathematics, University of Rome Tor Vergata, CUP E83C23000330006, by the PRIN 2022 PNRR-Project P20225SP98 “Some mathematical approaches to climate change and its impacts” (funded by the European Community-Next Generation EU, CUP E53D2301791 0001), by Progetto di Ricerca di Ateneo 2024 Tor Vergata \textquotedblleft Control and Optimization for Multilayered Artificial Neural Networks (COMANN)\textquotedblright, CUP E83C25000610005, and by the INdAM - GNAMPA Project \textquotedblleft Partial differential equations methods for control and inverse problems\textquotedblright, CUP E53C25002010001.
V.~D. was also supported by the PRIN Project 2022FPZEES “Stability in Hamiltonian Dynamics and Beyond”.
A.~D. was supported by the project PID2024-11158206NB-100, the IMUS - María de Maeztu grant CEX2024-001517-M and the Project of Consolidación Investigadora CNS2024-154725, funded by MI-13
CIU/AEI/10.13039/501100011033.

\end{document}